\documentclass[reqno]{amsart}
\usepackage[margin=1in]{geometry}
\usepackage[expansion=false]{microtype}
\usepackage{amsmath,amssymb,amsthm,mathtools}
\usepackage{stmaryrd}
\usepackage[dvipsnames]{xcolor}
\usepackage{tocvsec2}
\usepackage{tikz-cd}
\usetikzlibrary{arrows.meta,calc,positioning,decorations.markings}
\usepackage[colorlinks,linkcolor=blue,citecolor=blue,urlcolor=blue]{hyperref}

\definecolor{mtone}{RGB}{0,114,178}
\definecolor{mtdeep}{RGB}{0,90,145}
\definecolor{linkblue}{RGB}{0,70,140}
\colorlet{tocblue}{blue}
\definecolor{mttwo}{RGB}{213,94,0}
\definecolor{mtstab}{RGB}{120,50,120}
\definecolor{intr}{RGB}{110,110,110}
\tikzset{
  qd/.style={circle,fill=#1,inner sep=0pt,minimum size=5.5pt},
  qd/.default=intr,
  qn/.style={font=\small,text=#1},
  qn/.default=black,
  qlab/.style={font=\small,black!60},
  mid/.style={line width=0.8pt,black,postaction={decorate},decoration={markings,mark=at position 0.56 with {\arrow{Stealth[length=6pt,width=5pt]}}}}
}

\newcommand{\R}{\mathbb{R}}
\newcommand{\CC}{\mathbb{C}}
\newcommand{\Z}{\mathbb{Z}}
\newcommand{\N}{\mathbb{N}}
\newcommand{\Q}{\mathbb{Q}}
\newcommand{\g}{\mathfrak{g}}
\newcommand{\h}{\mathfrak{h}}
\newcommand{\G}{\mathcal{G}}
\newcommand{\C}{\mathcal{C}}
\newcommand{\cO}{\mathcal{O}}
\newcommand{\cM}{\mathcal{M}}
\newcommand{\fa}{\mathfrak{a}}
\newcommand{\fL}{\mathfrak{L}}
\newcommand{\gl}{\mathfrak{gl}}
\newcommand{\fsl}{\mathfrak{sl}}
\newcommand{\tto}{\rightrightarrows}
\newcommand{\sss}{\mathsf{s}}
\newcommand{\ccc}{\mathsf{c}}
\newcommand{\ttt}{\mathsf{t}}
\newcommand{\too}{\longrightarrow}
\newcommand{\mtoo}{\longmapsto}
\newcommand{\Pinf}{P_\infty}
\newcommand{\Linf}{L_\infty}
\newcommand{\Rep}{\operatorname{Rep}}
\newcommand{\defn}[1]{\emph{\textbf{#1}}}
\DeclareMathOperator{\Ad}{Ad}
\DeclareMathOperator{\ad}{ad}
\DeclareMathOperator{\tr}{tr}
\DeclareMathOperator{\im}{im}
\DeclareMathOperator{\rk}{rk}
\DeclareMathOperator{\Hilb}{Hilb}
\DeclareMathOperator{\supp}{supp}
\DeclareMathOperator{\GL}{GL}
\DeclareMathOperator{\PGL}{PGL}
\DeclareMathOperator{\SL}{SL}
\DeclareMathOperator{\U}{U}
\DeclareMathOperator{\Hom}{Hom}
\DeclareMathOperator{\pr}{pr}
\DeclareMathOperator{\id}{id}

\theoremstyle{plain}
\newtheorem{introtheorem}{Theorem}

\newtheorem{theorem}{Theorem}[section]
\newtheorem{proposition}[theorem]{Proposition}
\newtheorem{lemma}[theorem]{Lemma}
\newtheorem{corollary}[theorem]{Corollary}
\theoremstyle{definition}
\newtheorem{definition}[theorem]{Definition}
\newtheorem{example}[theorem]{Example}
\theoremstyle{remark}
\newtheorem{remark}[theorem]{Remark}
\numberwithin{equation}{section}

\title[Decorated quiver varieties]{Integrability and quantization of decorated quiver varieties}

\author[Yassine Ait Mohamed]{Yassine Ait Mohamed}
\address{D\'epartement de math\'ematiques, Universit\'e de Sherbrooke, 2500 Bd de l'Universit\'e, Sherbrooke, QC, J1K 2R1, Canada}
\email{yassine.ait.mohamed@usherbrooke.ca}

\begin{document}

\begin{abstract}
We introduce decorated quiver varieties as holomorphic Poisson manifolds obtained by reducing stable representations of doubled quivers along invariant embedded complex submanifolds, and describe their underlying real Poisson structures via reduction along $1$-shifted coisotropics. We determine the monodromy groups of all decorated quiver varieties in terms of coadjoint stabilizers and the boundary maps of principal bundles over their symplectic leaves, and exhibit a non-integrable decorated quiver variety of type $D_4$ arising from a determinantal decoration. For affine families of central levels, we express the monodromy groups through tautological Chern classes and show that integrability is equivalent to their pointwise discreteness, a condition that is not sufficient for general Poisson manifolds. In particular, the universal Poisson deformation of the minimal resolution of a Kleinian singularity is integrable, although its restriction to a line of levels is integrable only under an arithmetic condition on the line. Varying the line gives a smooth algebraic family of holomorphic Poisson manifolds whose set of integrable parameters is not constructible. We also construct regular Poisson structures on the spaces of closures of the characteristic leaves of the coisotropic constraints and show that their integrability is equivalent to that of the reduced families when the latter are locally trivial fibrations over convex bases. Finally, reducing by the centre of the projective gauge group yields shifted presentations with vanishing Lie algebroid cohomology in degrees one and two, from which we construct formal star products on the underlying real Poisson manifolds.
\end{abstract}

\maketitle

\raggedbottom
\setcounter{tocdepth}{1}
\settocdepth{section}
{\hypersetup{linkcolor=tocblue}\tt \tableofcontents}
\enlargethispage{5pt}

\section{Introduction}\label{YAMsIn0q}

Nakajima introduced quiver varieties as hyperk\"ahler quotients of representation spaces of doubled quivers \cite{Nakajima1994,Nakajima1998}, following Kronheimer's construction of ALE spaces \cite{Kronheimer1989}. They include the minimal resolutions of Kleinian singularities, Hilbert schemes of points on $\CC^2$, Calogero--Moser spaces and hypertoric varieties associated with quivers \cite{Kronheimer1989,Nakajima1994,Nakajima1999,Wilson1998,HauselSturmfels2002}. Nakajima used them to give a geometric construction of the irreducible integrable highest weight representations of symmetric Kac--Moody algebras \cite{Nakajima1994,Nakajima1998}. In the algebraic formulation of Crawley-Boevey \cite{CrawleyBoevey2001}, a quiver variety is the reduction of the stable representations at a fixed central value of the moment map, called the level.

Several classical constructions relax this constraint. Letting the level vary over the space of central values gives the simultaneous resolution of the semi-universal deformation of a Kleinian singularity \cite{Kronheimer1989,CassensSlodowy1998} and, more generally, Poisson deformations of quiver varieties \cite{McGertyNevins2018,BradenProudfootWebster2016,BezrukavnikovLosev2021}. Replacing the central value by a coadjoint orbit gives the Calogero--Moser spaces of Kazhdan, Kostant and Sternberg \cite{KazhdanKostantSternberg1978}. For star-shaped quivers, prescribing conjugacy classes at the vertices leads to the additive Deligne--Simpson problem \cite{CrawleyBoevey2003}. In all these cases, the constraint is an invariant submanifold of the dual of the gauge Lie algebra.

A quiver variety is symplectic, whereas a family of quiver varieties is Poisson and, in general, not symplectic. A basic question about a Poisson manifold is whether it is \emph{integrable}, i.e.\ whether it is the base of a symplectic groupoid \cite{Weinstein1987,CosteDazordWeinstein1987}. Symplectic groupoids integrate Poisson manifolds as Lie groups integrate Lie algebras, and were introduced as a geometric framework for their quantization \cite{Weinstein1987}. For a family of quiver varieties, such a groupoid is a symplectic manifold of twice the dimension that contains the whole family as its space of units. Unlike a Lie algebra, a Poisson manifold need not be integrable. By Crainic and Fernandes \cite{CrainicFernandes2003,CrainicFernandes2004}, a Poisson manifold is integrable if and only if its monodromy groups are locally uniformly discrete. For a family of quiver varieties with varying central level, every symplectic leaf is integrable, and the obstruction lies in the variation of the symplectic areas of spheres from one leaf to the next. The Poisson quotient of the space of all stable representations is integrable by \cite[Corollary 4.7]{FernandesOrtegaRatiu2009} and \cite[Theorem 3.22 and Proposition 2.6]{LaurentGengouxStienonXu2009}. However, its Poisson submanifolds need not be integrable, so the integrability of a family depends on the space of levels over which it is defined. For related results on integrability and reduction, see \cite{Alvarez2021,BrahicFernandes2014}.

Reductions along invariant submanifolds have a natural interpretation in shifted symplectic geometry \cite{PTVV2013}. A Hamiltonian $G$-space $X$ with moment map $\mu\colon X\to\g^*$ determines a Lagrangian morphism $[X/G]\to[\g^*/G]$ to a $1$-shifted symplectic stack, and symplectic reduction is the intersection of two such Lagrangians \cite{Calaque2015,Safronov2017}. Replacing one of the Lagrangians by a coisotropic gives an intersection with a $0$-shifted Poisson structure \cite{Safronov2017,MelaniSafronov2018I,MelaniSafronov2018II}. In differential geometry, $1$-shifted symplectic stacks are presented by quasi-symplectic groupoids \cite{BCWZ2004,Xu2004}, and the corresponding $1$-shifted coisotropics were introduced by Mayrand \cite{Mayrand2025}. An invariant embedded submanifold $N$ of $\g^*$ inherits the Lie--Poisson structure, and the coadjoint action on $N$ is Hamiltonian with moment map the inclusion. It therefore determines a $1$-shifted coisotropic in the cotangent groupoid of $G$ by \cite[Proposition 9.3]{Mayrand2025}, and reduction along it is covered by Mayrand's reduction theorem \cite[Theorem 9.4]{Mayrand2025}.

This presentation carries more information than the reduced Poisson manifold. Integrability is a property of the Poisson manifold, whereas the closedness of the characteristic leaves and the Lie algebroid cohomology governing quantization \cite{AitMohamedMayrand2026} depend on the presentation. These properties of $1$-shifted coisotropics are studied in joint work with Mayrand \cite{AitMohamedMayrand2026,AitMohamedMayrand2026b}. For the reductions of quiver representations along invariant submanifolds, they lead to the following three questions.
\begin{enumerate}
\item How does the integrability of a family of quiver varieties depend on the space of levels?
\item How is integrability related to the closedness of the characteristic leaves of the defining coisotropic, and what is the Poisson geometry of the space of their closures?
\item Can the reduced Poisson structure be quantized through a shifted presentation, even when the original presentation has nonvanishing Lie algebroid cohomology in degrees one or two?
\end{enumerate}
The goal of this paper is to address these three questions for \emph{decorated quiver varieties}, the reductions of stable quiver representations along invariant embedded complex submanifolds. This notion encompasses the constructions above and allows the orbits of the constraint to vary in families. The three questions then ask how the Poisson geometry of the reduction depends on the decoration. Since the Poisson quotient of all stable representations is integrable, any failure of integrability is caused by the decoration. For the first question, we compute the monodromy groups of all decorated quiver varieties and determine the integrable affine families of central levels. The second question is treated for a general Hamiltonian action, which includes these families.

Quiver varieties are well suited to these questions because the invariants involved can be computed. A family of quiver varieties over an affine space of levels is algebraic, and one might expect its integrability to be an algebraic condition on this space. We show that it is an arithmetic condition. For example, the universal Poisson deformation of the minimal resolution of a Kleinian singularity is integrable, whereas its restriction to a line of levels is integrable if and only if the root lattice restricts to a discrete group on this line. In type $A_2$, these lines give a smooth algebraic family of holomorphic Poisson manifolds for which the set of integrable parameters is not constructible. For these Kleinian families, the characteristic leaves of the constraint are closed exactly when the family is integrable, which relates the first question to the second.

We now explain the results, beginning with the construction. Let $Q$ be a finite quiver, let $v\in\N^{Q_0}$ be a nonzero dimension vector, and write $X=\Rep(\bar Q,v)$ for the representation space of the double quiver. It carries a holomorphic symplectic form $\Omega$ and a Hamiltonian action of the gauge group $G_v=\prod_{i\in Q_0}\GL_{v_i}(\CC)$, which factors through $PG_v=G_v/\Delta$, where $\Delta\cong\CC^\times$ is the subgroup of diagonal scalars. Since $\Delta$ acts trivially, the quotient of a $G_v$-invariant subset of $X$ by $G_v$ is canonically identified with its quotient by $PG_v$. The moment map $\mu$ takes values in the dual $\g_v^0$ of the Lie algebra $\mathfrak{pg}_v$ of $PG_v$. For $\theta\in\Z^{Q_0}$ with $\theta\cdot v=0$, let $X^{\theta\text{-s}}$ denote the locus of $\theta$-stable representations in the sense of King \cite{King1994}. For $S\subset\g_v^0$, put $\mu^{-1}(S)^{\theta\text{-s}}=\mu^{-1}(S)\cap X^{\theta\text{-s}}$. We call $\theta$ \emph{generic} for $v$ if $\theta\cdot\beta\ne0$ for every $\beta\in\N^{Q_0}$ with $0<\beta<v$.

For a $G_v$-orbit $\cO\subset\g_v^0$, the quotient $\mu^{-1}(\cO)^{\theta\text{-s}}/PG_v$ is the \emph{quiver variety} at $\cO$. Replacing the orbit by an arbitrary invariant embedded complex submanifold leads to the following definition.

\begin{definition}\label{YAMdDq1v}
A \defn{decoration} $N$ of $(Q,v)$ is a $G_v$-invariant embedded complex submanifold $N^0\subset\g_v^0$. For $\theta\in\Z^{Q_0}$ with $\theta\cdot v=0$, the associated \defn{decorated quiver variety} is
\begin{align*}
\cM_\theta(v,N)=Z^\circ/PG_v,\qquad Z^\circ=\mu^{-1}(N^0)^{\theta\text{-s}}.
\end{align*}
\end{definition}

A decoration is often specified by invariant submanifolds $N_i\subset\gl_{v_i}$ at the vertices, with $N^0=(\prod_iN_i)\cap\g_v^0$ an embedded submanifold. We write $N$ for the decoration in either case. Write $p(v)=1-q(v)$, where $q$ is the Tits form of $Q$. For a holomorphic Poisson bivector $\Pi$, we call $4\operatorname{Re}\Pi$ the \emph{underlying real Poisson structure}.

\begin{introtheorem}[Decorated quiver varieties]\label{YAMtBq2y}
Let $N$ be a decoration of $(Q,v)$ and let $\theta\in\Z^{Q_0}$ with $\theta\cdot v=0$ be such that $Z^\circ$ is nonempty. Then $\cM_\theta(v,N)$ is a holomorphic Poisson manifold of complex dimension $2p(v)+\dim N^0$, computed on each connected component of $N^0$. Its underlying real Poisson manifold is the reduced space of the intersection of the $1$-shifted coisotropic $PG_v\ltimes N^0$ with the $1$-shifted Lagrangian $PG_v\ltimes X^{\theta\text{-s}}$ of the cotangent groupoid $T^*PG_v$. The symplectic leaves of $\cM_\theta(v,N)$ are the connected components of the quiver varieties $\mu^{-1}(\cO)^{\theta\text{-s}}/PG_v$, for the $G_v$-orbits $\cO\subset N^0$.
\end{introtheorem}

We thus think of decorations as generalizations of the level in Nakajima's construction. The most basic examples are single orbits, which give the quiver varieties themselves. At the other extreme, the decoration $\g_v^0$ gives the Poisson quotient $X^{\theta\text{-s}}/PG_v$, and every decorated quiver variety of $(Q,v)$ at $\theta$ is a Poisson submanifold of this quotient and a union of its symplectic leaves. Between these extremes, families of central levels give, for example, the universal Poisson deformations of minimal resolutions of Kleinian singularities. Decorations need not be central. Decorating some vertices by the diagonalizable matrices with prescribed eigenvalue multiplicities, and the others by scalar matrices, gives a family of quiver varieties at noncentral orbits with varying eigenvalues. It is finitely covered by a central family of the quiver obtained by attaching a leg at each of these vertices (\S\ref{YAMsUf1c}), a family version of the construction of Crawley-Boevey \cite[\S3]{CrawleyBoevey2003}. For the Jordan quiver, a decoration of this kind gives the Calogero--Moser family of Kazhdan, Kostant and Sternberg (\S\ref{YAMsCm2f}). A vertex may also be left unconstrained, and different vertices may carry different decorations (\S\ref{YAMsDc2y}).

The Poisson structure in Theorem \ref{YAMtBq2y} is an instance of known reduction procedures \cite{MarsdenRatiu1986,ArmsCushmanGotay1991,BalibanuMayrand2026} (compare \cite[\S4.2, Corollary 4.3 and Remark 4.4]{Bielawski2011}). On trace functions, its bracket is the necklace bracket \cite{Ginzburg2001,BocklandtLeBruyn2002}. For multiplicative analogues, see Boalch's work on character varieties and quivers \cite{Boalch2014,Boalch2015}. In the setting of quivers, Theorem \ref{YAMtBq2y} identifies the Poisson structure of Mayrand's reduction with the underlying real structure of a holomorphic Poisson bivector, and describes the dimension and symplectic leaves of the quotient.

We next turn to the first question. Let $x$ be a point of a Poisson manifold, with symplectic leaf $S_x$. The conormal space $\nu_x^*$ of $S_x$ at $x$ is the isotropy Lie algebra of the cotangent Lie algebroid. The monodromy group $\mathcal N_x\subset\nu_x^*$ consists of the central elements whose exponential lies in a central subgroup $\widetilde{\mathcal N}_x$ of the simply connected Lie group with Lie algebra $\nu_x^*$, and $\widetilde{\mathcal N}_x$ is the image of a boundary map defined on $\pi_2(S_x,x)$ \cite[\S3]{CrainicFernandes2003}. By \cite[Theorem 3.22 and Proposition 2.6]{LaurentGengouxStienonXu2009}, a holomorphic Poisson manifold is integrable if and only if its underlying real Poisson manifold is integrable. Throughout, $\nu_x^*$, $\mathcal N_x$ and $\widetilde{\mathcal N}_x$ refer to the underlying real Poisson manifold. For a decoration $N$ and $\xi\in N^0$, let $G_\xi\subset PG_v$ be the stabilizer of $\xi$, with Lie algebra $\g_\xi$, let $\widetilde G_\xi$ be its universal cover, and let $\mathfrak k_\xi\subset\mathfrak{pg}_v$ be the annihilator of $T_\xi N^0$.

\begin{introtheorem}[Monodromy of decorated quiver varieties]\label{YAMtGq8n}
Let $N$ be a decoration of $(Q,v)$, let $z\in Z^\circ$ with image $x\in\cM_\theta(v,N)$, and let $\xi=\mu(z)$. The group $G_\xi$ is connected, and $\mathfrak k_\xi$ is an ideal of $\g_\xi$. The isotropy Lie algebra $\nu_x^*$ of the underlying real Poisson manifold of $\cM_\theta(v,N)$ is isomorphic to $\g_\xi/\mathfrak k_\xi$, and
\begin{align*}
\widetilde{\mathcal N}_x=\Theta\big(\partial\,\pi_2(S_x,x)\big),
\end{align*}
where $\partial\colon\pi_2(S_x,x)\to\pi_1(G_\xi)\subset\widetilde G_\xi$ is the boundary map at $z$ of the principal $G_\xi$-bundle $\mu^{-1}(\xi)^{\theta\text{-s}}\to\mu^{-1}(\xi)^{\theta\text{-s}}/G_\xi$, and $\Theta$ is the quotient map of $\widetilde G_\xi$ by its connected subgroup with Lie algebra $\mathfrak k_\xi$. If the connected subgroup of $G_\xi$ with Lie algebra $\mathfrak k_\xi$ is closed, then $\mathcal N_x$ is discrete.
\end{introtheorem}

Theorem \ref{YAMtGq8n} reduces the monodromy of an arbitrary decorated quiver variety to the topology of its symplectic leaves and to the position of $N^0$ relative to the stabilizers. For a single orbit, $\mathfrak k_\xi=\g_\xi$ and the monodromy groups are trivial. For the decoration $\g_v^0$, $\mathfrak k_\xi=0$ and $\widetilde{\mathcal N}_x$ is contained in the discrete group $\pi_1(G_\xi)$. In general, the group $\Theta(\pi_1(G_\xi))$ need not be discrete, and $\cM_\theta(v,N)$ is integrable if and only if the groups $\mathcal N_x$ are locally uniformly discrete. For instance, decorating the central vertex of the quiver of type $D_4$, of dimension two, by the matrices of determinant $c\neq0$ gives a decorated quiver variety whose monodromy groups involve the group generated by the two eigenvalues of the moment map at this vertex. It is not integrable (\S\ref{YAMsDt1a}). The proof identifies the cotangent Lie algebroid of $\cM_\theta(v,N)$ with a quotient of the Lie algebroid of invariant vector fields tangent to the fibres of $\mu$, and computes the boundary map of \cite[Proposition 3.5]{CrainicFernandes2003} by lifting spheres to these fibres.

For a family of central levels, every stabilizer is $PG_v$, the groups $\widetilde G_\xi/\ker\Theta$ are vector spaces, and the monodromy groups are governed by the Chern classes of tautological line bundles, through the Duistermaat--Heckman formula \cite{DuistermaatHeckman1982,Losev2012} (see also \cite{Nagaoka2021,Kotani2026}). The problem is thus to understand how the pairings of these Chern classes with spherical classes restrict to the space of levels, and to decide whether pointwise discreteness of the monodromy groups implies their local uniform discreteness. Assume that $v_i>0$ for every $i$, and write
\begin{align*}
\fL_v=\{\lambda\in\CC^{Q_0}:\lambda\cdot v=0\},\qquad \Lambda=\fL_v\cap\Z^{Q_0}.
\end{align*}
We identify $\fL_v$ with the central elements $(\lambda_i\id_{v_i})_i$ of $\g_v^0$. The characters $\chi_m(g)=\prod_i\det(g_i)^{m_i}$, for $m\in\Lambda$, descend to $PG_v$ and define \emph{tautological line bundles} $\mathcal L_m$ on quotients of invariant submanifolds of stable representations. A connected embedded complex submanifold $L\subset \fL_v$ is called a \emph{central decoration}. Its decorated quiver variety
\begin{align*}
\cM_\theta(L)=\mu^{-1}(L)^{\theta\text{-s}}/PG_v
\end{align*}
is called a \emph{central family}, with Poisson bivector $\Pi$. For $\lambda\in \fL_v$, write $\cM_{\theta,\lambda}=\mu^{-1}(\lambda)^{\theta\text{-s}}/PG_v$. For $x\in\cM_\theta(L)$, let $H_x\subset H_2(S_x;\Z)$ be the image of the Hurewicz map $\pi_2(S_x,x)\to H_2(S_x;\Z)$. The tautological Chern classes give a homomorphism
\begin{align*}
\Phi\colon H_x\too\Lambda^*=\Hom(\Lambda,\Z),\qquad
\Phi(\sigma)(m)=\langle c_1(\mathcal L_m),\sigma\rangle.
\end{align*}
By complex-linear extension, we regard $\Lambda^*$ as a subgroup of $\Hom_\CC(\fL_v,\CC)$, and for $\mathcal P\subset\Lambda^*$ we write $\mathcal P|_{\vec L}$ for its restriction to a complex subspace $\vec L\subset \fL_v$.

\begin{introtheorem}[Integrability of central families]\label{YAMtEq5v}
Let $L$ be a connected open subset of a complex affine subspace of $\fL_v$ with direction $\vec L$, and assume that $\cM_\theta(L)$ is nonempty. Then $\cM_\theta(L)$ is a regular holomorphic Poisson manifold whose symplectic leaves are the connected components of the quiver varieties $\cM_{\theta,\lambda}$, for $\lambda\in L$. The map $\cM_\theta(L)\to L$ induced by $\mu$ identifies the conormal space of the leaf through $x$ with $\Hom_\R(\vec L,\R)$, and the monodromy group of $4\operatorname{Re}\Pi$ at $x$ is
\begin{align*}
\mathcal N_x=\big\{\operatorname{Re}\big(2\pi i\,\Phi(\sigma)|_{\vec L}\big):\sigma\in H_x\big\}.
\end{align*}
The family $\cM_\theta(L)$ is integrable if and only if $\Phi(H_x)|_{\vec L}$ is discrete in $\Hom_\CC(\vec L,\CC)$ for every $x$. This holds if $\Lambda^*|_{\vec L}$ is discrete, for instance if $\vec L$ is defined over $\Q$, and then $\cM_\theta(L)$ is integrated by a Hausdorff holomorphic symplectic groupoid obtained by reducing a pair groupoid by an abelian complex Lie group.
\end{introtheorem}

In Theorem \ref{YAMtEq5v}, pointwise discreteness suffices. For a general regular Poisson manifold, it does not imply local uniform discreteness, even when the leaves are compact. Here it does, because the groups $\Phi(H_x)$ take only finitely many values. This finiteness follows from Hardt's semialgebraic triviality theorem \cite{Hardt1980}, applied to the algebraic family over the affine space containing $L$. A period variation formula of the same form holds for regular Poisson manifolds of s-proper type with simply connected leaves \cite[Theorem 1.0.2]{CrainicFernandesMartinezTorres2019}. When the group $\Hom_\CC(\vec L,\CC)/2\pi i\,\Lambda^*|_{\vec L}$ is compact and the quiver varieties are connected, the underlying real Poisson manifold of $\cM_\theta(L)$ is of proper type in the sense of \cite{CrainicFernandesMartinezTorres2019} (\S\ref{YAMsIq5f}). Through the finite coverings above, the criterion also applies to the decorations by diagonalizable matrices, with eigenvalues varying in open subsets of affine spaces (\S\ref{YAMsSs7d}).

The failure of discreteness already occurs for McKay quivers, whose tautological Chern classes are given by the root lattice. Let $\Gamma\subset\SL_2(\CC)$ be a nontrivial finite subgroup, and let $Q$ be an extended Dynkin quiver whose double is the McKay quiver of $\Gamma$, with vertices $0,\dots,r$, where $0$ corresponds to the trivial representation. Let $\delta$ be the minimal positive imaginary root. For $\theta$ generic for $\delta$, the family over $\h=\fL_\delta$ is the universal Poisson deformation of the minimal resolution of $\CC^2/\Gamma$ \cite[Examples 2.2 and 2.9]{BradenProudfootWebster2016} (Proposition \ref{YAMvFourUniversal}). It has dimension $r+2$, and its leaves are Kronheimer's ALE spaces. On $\h$, the coordinates $e_i\colon\lambda\mapsto\lambda_i$, $1\le i\le r$, are the simple roots of the finite root system, and $\Lambda^*$ is the root lattice $Q_{\mathrm{fin}}=\Z e_1\oplus\dots\oplus\Z e_r$.

\begin{introtheorem}[Integrability of Kleinian families]\label{YAMtFq6w}
Let $\theta\in\Z^{Q_0}$ be generic for $\delta$, and let $L$ be a connected open subset of a complex affine subspace of $\h$ with direction $\vec L$. Then $\cM_\theta(L)$ is integrable if and only if $Q_{\mathrm{fin}}|_{\vec L}$ is discrete in $\Hom_\CC(\vec L,\CC)$. In particular, let $\Gamma=\Z/3$, let $a\in\CC\setminus\{0,-1\}$ and let $L=\{(-(1+a)t,t,at):t\in\CC^\times\}$. Then $\cM_\theta(L)$ is isomorphic to the holomorphic Poisson manifold
\begin{align*}
X_a=\big\{(x,y,z,t)\in\CC^3\times\CC^\times:xy=z(z-t)(z-(1+a)t)\big\},
\end{align*}
with the brackets
\begin{align*}
&\{z,x\}=-x,\qquad\{z,y\}=y,\qquad\{t,\cdot\}=0,\\
&\{x,y\}=\frac{\partial}{\partial z}\big(z(z-t)(z-(1+a)t)\big),
\end{align*}
and $X_a$ is integrable if and only if $a$ is rational or nonreal.
\end{introtheorem}

Theorem \ref{YAMtFq6w} follows from Theorem \ref{YAMtEq5v} once the groups $\Phi(H_x)$ are shown to be the full root lattice at every point of the universal deformation. On the minimal resolution, the tautological Chern classes pair perfectly with the exceptional curves, by the surjectivity of the Kirwan map of McGerty and Nevins \cite[Theorem 1.2]{McGertyNevins2018}. The computation extends to all levels by a semicontinuity property of the groups $\Phi(H_x)$ and the dilation action. Since the integrability of $X_a$ depends on whether the slope $a$ is a real irrational number, the set of parameters $a$ for which $X_a$ is integrable is not constructible, although the $X_a$ form a smooth algebraic family. The arithmetic obstruction is analogous to the one found by Crainic and Fernandes for the Lie algebroid associated with a closed $2$-form on $S^2\times S^2$ whose spherical periods have an irrational ratio \cite[Example 3.1]{CrainicFernandes2011}.

We now turn to the second question. For the real irrational slopes in Theorem \ref{YAMtFq6w}, the constraint $\mu^{-1}(L)^{\theta\text{-s}}$ is coisotropic for $\operatorname{Re}\Omega$, but its characteristic leaves are not closed. The space of characteristic leaves is then not Hausdorff, whereas the reduced family $\cM_\theta(L)$ is a Poisson manifold. Between these two quotients lies the space of characteristic leaf closures, an object familiar from Molino's theory of Riemannian foliations \cite{Molino1988}.

We work with a general Hamiltonian action. Let $(X,\omega_X,\mu)$ be a Hamiltonian $G$-space, where $G$ is connected and acts freely and properly, and let $\chi\colon G\to\mathbb T$ be a surjective homomorphism onto a connected abelian Lie group with connected kernel. Write $\mathfrak t$ for its Lie algebra, $\Lambda_{\mathfrak t}=\ker(\exp)$ and $\Lambda_{\mathfrak t}^\vee=\{\alpha\in\mathfrak t^*: \alpha(\Lambda_{\mathfrak t})\subset\Z\}$. For an affine subspace $\mathcal A\subset\mathfrak t^*$ with direction $\vec{\mathcal A}$, assume that
\begin{align*}
Z=\mu^{-1}((d\chi)^*\mathcal A)
\end{align*}
is nonempty. It is coisotropic, and $Z/G$ is a regular Poisson manifold, the \emph{reduced family}, whose leaves are connected components of reduced spaces. Each leaf $S$ carries a principal $\mathbb T$-bundle with Chern homomorphism $c_S\colon\pi_2(S)\to\Lambda_{\mathfrak t}$. Define the \emph{irrationality} of $\mathcal A$ by
\begin{align*}
\operatorname{irr}(\mathcal A)=\dim\vec{\mathcal A}-\dim\operatorname{span}_\R(\vec{\mathcal A}\cap\Lambda_{\mathfrak t}^\vee).
\end{align*}

\begin{introtheorem}[Closures of characteristic leaves]\label{YAMtLc6F}
The space $W$ of closures of the characteristic leaves of $Z$ is a regular Poisson manifold of corank $\operatorname{irr}(\mathcal A)$. Its symplectic leaves are connected components of coisotropic reductions with closed characteristic leaves, and the projection $W\to Z/G$ is a Poisson submersion. If $W$ is integrable, then so is $Z/G$. If $c_S(\pi_2(S))$ has finite index in $\Lambda_{\mathfrak t}$ for some leaf $S$, then $W$ is integrable if and only if $Z/G$ is integrable, if and only if the characteristic leaves of $Z$ are closed, if and only if $\operatorname{irr}(\mathcal A)=0$. If the map $Z/G\to\mathcal A$ induced by $\mu$ is a locally trivial fibration onto a convex open subset of $\mathcal A$, then $W$ is integrable if and only if $Z/G$ is integrable.
\end{introtheorem}

The characteristic leaves of $Z$ are the orbits of a connected subgroup of $G$, and their closures are the orbits of its closure, which makes $W$ a smooth quotient of $Z$. The monodromy groups of $Z/G$ and of $W$ are both computed from the Chern homomorphisms of principal bundles over their leaves. Under the finite-index hypothesis, which holds for McKay quivers, the closedness of the characteristic leaves is equivalent to the integrability of the reduced family. Without this hypothesis, the two properties can differ, even for central families of quiver varieties, and further examples arise from generalized Gelfand--Cetlin data \cite{CrooksPound2026}. Some hypothesis is also needed in the last assertion: we give a torus reduction whose reduced family has zero Poisson structure, while its space of characteristic leaf closures is not integrable. The characteristic foliation thus carries information that is not determined by the reduced Poisson structure.

Finally, we turn to the third question. Besides algebraic quantum Hamiltonian reduction \cite{CrawleyBoeveyHolland1998,Losev2012}, we consider a quantization of decorated quiver varieties through shifted coisotropic presentations. In joint work with Mayrand \cite[Theorems C and D]{AitMohamedMayrand2026}, extending the relative quantization of Cattaneo and Felder \cite{CattaneoFelder2007}, we constructed a homotopy Poisson structure and a curved $A_\infty$-quantization on the Chevalley--Eilenberg algebra of a regular infinitesimal $1$-shifted coisotropic with Lie algebroid $B_\ccc$. Vanishing of $H^2(B_\ccc)$ allows one to remove the curvature, and vanishing of $H^1(B_\ccc)$ then yields a star product on the invariant functions. In the setting of Theorem \ref{YAMtBq2y}, the Lie algebroid is $B_\ccc=\mathfrak{pg}_v\ltimes Z^\circ$, where $PG_v$ is regarded as a real Lie group, and its cohomology in degrees one and two need not vanish. Since the reduced Poisson manifold does not determine its presentation, one may instead look for another presentation of the same Poisson manifold for which these groups vanish. Let $\supp v=\{i\in Q_0:v_i>0\}$ and let $T$ be the centre of $PG_v$.

\begin{introtheorem}[Lie algebroid cohomology and quantization]\label{YAMtDq4u}
In the setting of Theorem \ref{YAMtBq2y}, for every $k$,
\begin{align*}
H^k(\mathfrak{pg}_v\ltimes Z^\circ)\cong C^\infty(\cM_\theta(v,N))\otimes H^k(PG_v;\R).
\end{align*}
In particular, $H^1=0$ if and only if $\lvert\supp v\rvert=1$, and $H^2=0$ if and only if $\lvert\supp v\rvert\le2$. For every $v$, the underlying real Poisson manifold of $\cM_\theta(v,N)$ is the reduced space of a regular $0$-shifted Poisson structure on the action groupoid $(PG_v/T)\ltimes(Z^\circ/T)$, whose Lie algebroid has vanishing $H^1$ and $H^2$. The quantization of \cite{AitMohamedMayrand2026} of this structure is a star product on $C^\infty(\cM_\theta(v,N))\llbracket\epsilon\rrbracket$ quantizing the underlying real Poisson structure.
\end{introtheorem}

Formal star products on the underlying real Poisson manifold exist by Kontsevich's theorem \cite{Kontsevich2003}. The star product of Theorem \ref{YAMtDq4u} is obtained differently, as the degree zero cohomology of an $A_\infty$-algebra quantizing the Chevalley--Eilenberg algebra of a shifted presentation. For the presentation by $PG_v$, the group $H^1$ is nonzero as soon as $v$ is supported on more than one vertex, for instance for McKay quivers, whereas reduction by the centre gives a presentation of the same Poisson manifold for which $H^1$ and $H^2$ vanish. The vanishing conditions of \cite{AitMohamedMayrand2026} thus depend on the presentation, and not only on the reduced Poisson manifold. Nonvanishing of these groups for the original presentation does not imply that an obstruction is nonzero.

These results bring us back to the level in Nakajima's construction. Replacing it by a decoration gives holomorphic Poisson manifolds whose symplectic leaves are connected components of quiver varieties, and whose monodromy groups are determined by the coadjoint stabilizers and the boundary maps of principal bundles over the leaves. For a nonempty central family over an affine space of levels with direction $\vec L$, integrability is the discreteness of the groups $\Phi(H_x)|_{\vec L}$, whereas the characteristic leaves are closed if and only if $\Lambda^*|_{\vec L}$ is discrete (\S\ref{YAMsQi3t}). The two conditions agree for Kleinian families and differ in general. Thus the closedness of the characteristic leaves is not an invariant of the reduced Poisson manifold, and neither are the cohomology groups governing its quantization through a shifted presentation.

\subsection*{Organization of the paper}

In \S\ref{YAMsQk8b}, we review basic notions on quiver varieties, McKay quivers, tautological line bundles and shifted coisotropics. In \S\ref{YAMsQv3c}, we construct decorated quiver varieties, prove Theorem \ref{YAMtBq2y} and describe the main classes of decorations. In \S\ref{YAMsIt5a}, we compute the monodromy groups of reductions along invariant submanifolds and prove Theorem \ref{YAMtGq8n}. We then compute the symplectic periods and monodromy groups of central families and prove Theorem \ref{YAMtEq5v}. Then \S\ref{YAMsKl4e} treats Kleinian families, proves Theorem \ref{YAMtFq6w}, and gives a noncentral decoration that is not integrable. In \S\ref{YAMsIr6k}, we study spaces of characteristic leaf closures and prove Theorem \ref{YAMtLc6F}. Finally, \S\ref{YAMsQn3g} computes the Lie algebroid cohomology and proves Theorem \ref{YAMtDq4u}.

\subsection*{Acknowledgments}
I thank Maxence Mayrand for many useful discussions. I am also grateful to the Institut des sciences math\'ematiques (ISM) for financial support.

\section{Background and notation}\label{YAMsQk8b}

In this section, we fix notation and conventions. For quiver varieties, see e.g. \cite{Nakajima1998,CrawleyBoevey2001}, and for $1$-shifted coisotropics, see \cite{Mayrand2025,AitMohamedMayrand2026}.

\subsection{Quiver varieties}\label{YAMsRp1x}

We keep the notation of the introduction. We denote by $Q_0$ and $Q_1$ the vertex and arrow sets of $Q$, respectively. An arrow $a\in Q_1$ goes from $t(a)$ to $h(a)$, and loops are allowed. The double $\bar Q$ has an additional arrow $a^*\colon h(a)\to t(a)$ for each $a\in Q_1$. Let $\N=\{0,1,2,\ldots\}$. For $\alpha,\beta\in\Z^{Q_0}$ we write $\alpha\cdot\beta=\sum_{i\in Q_0}\alpha_i\beta_i$, and $\alpha\le\beta$ if $\alpha_i\le\beta_i$ for every $i$, and $\alpha<\beta$ if $\alpha\le\beta$ and $\alpha\neq\beta$. We denote by $e_i\in\Z^{Q_0}$ the coordinate vectors. Denoting arrows and their matrices by the same symbol, we have $\Omega=\sum_{a\in Q_1}\tr(da\wedge da^*)$, and $G_v$ acts on $X$ by
\begin{align*}
g\cdot(a,a^*)=\big(g_{h(a)}\,a\,g_{t(a)}^{-1},\ g_{t(a)}\,a^*g_{h(a)}^{-1}\big)_{a\in Q_1}.
\end{align*}
We identify $\g_v=\bigoplus_i\gl_{v_i}$ with its dual by $\langle\xi,\eta\rangle=\sum_i\tr(\xi_i\eta_i)$. The fundamental vector field of $\xi\in\g_v$ is $\xi_X(a)=\xi_{h(a)}a-a\,\xi_{t(a)}$, $\xi_X(a^*)=\xi_{t(a)}a^*-a^*\xi_{h(a)}$. The map $\mu=(\mu_i)_{i\in Q_0}$ given by
\begin{align}\label{YAMeMq1y}
\mu_i=\sum_{a\in Q_1,\,h(a)=i}aa^*-\sum_{a\in Q_1,\,t(a)=i}a^*a\ \in\gl_{v_i}
\end{align}
is an equivariant moment map, i.e. $\iota_{\xi_X}\Omega=d\langle\mu,\xi\rangle$ for every $\xi\in\g_v$. Equivalently,
\begin{align}\label{YAMeDu7r}
\langle d\mu_x(u),\xi\rangle=\Omega\big(\xi_X(x),u\big),\qquad\xi\in\g_v,\ u\in T_xX.
\end{align}
Since $\Delta$ acts trivially, $\mathfrak{pg}_v=\g_v/\CC(\id_{v_i})_i$, the pairing identifies its dual with $\g_v^0=\{\xi\in\g_v:\sum_i\tr\xi_i=0\}$, and $\mu\colon X\to\g_v^0$ is a moment map for $PG_v$. If $\mu^{-1}(\lambda)$ is nonempty for some $\lambda\in\CC^{Q_0}$, then taking traces in \eqref{YAMeMq1y} shows that $\lambda\in \fL_v$. For an oriented cycle $w=b_k\cdots b_1$ of $\bar Q$, the function $\tr(w)\colon(a,a^*)\mapsto\tr(b_k\cdots b_1)$ is $G_v$-invariant, and these functions generate $\CC[X]^{G_v}$ \cite[Theorem 1]{LeBruynProcesi1990}.

\label{YAMsTt6c}The Tits form of $Q$ is $q(v)=\sum_iv_i^2-\sum_{a\in Q_1}v_{t(a)}v_{h(a)}$, with symmetric bilinear form $(\alpha,\beta)=q(\alpha+\beta)-q(\alpha)-q(\beta)$. The roots of $Q$ are those of Kac \cite{Kac1980}, see \cite[\S2]{CrawleyBoevey2001}, and $R^+$ is the set of positive roots. Real roots satisfy $q(\alpha)=1$, and imaginary roots satisfy $q(\alpha)\le0$. If $v\neq0$, then
\begin{align}\label{YAMeDp5c}
\dim\Rep(\bar Q,v)-2\dim PG_v=2\sum_{a\in Q_1}v_{t(a)}v_{h(a)}-2\Big(\sum_{i\in Q_0}v_i^2-1\Big)=2p(v).
\end{align}
For $\lambda\in\CC^{Q_0}$, Crawley-Boevey defines $R^+_\lambda$ as the set of positive roots $\alpha$ with $\lambda\cdot\alpha=0$, and $\Sigma_\lambda$ as the set of $\alpha\in R^+_\lambda$ such that $p(\alpha)>p(\beta_1)+\dots+p(\beta_k)$ for every decomposition $\alpha=\beta_1+\dots+\beta_k$ with $k\ge2$ and $\beta_1,\dots,\beta_k\in R^+_\lambda$. By \cite[Theorem 1.2]{CrawleyBoevey2001}, the fibre $\mu^{-1}(\lambda)$ contains a simple representation if and only if $v\in\Sigma_\lambda$.

\label{YAMsKs3j}A representation is $\theta$-(semi)stable if $\theta\cdot\dim x'>0$ (respectively $\geq0$) for every nonzero proper subrepresentation $x'$. For generic $\theta$, the two notions agree, and $0$-stability is simplicity. By King's criterion \cite[Proposition 3.1]{King1994}, these are the GIT notions for $\chi_\theta$. Stable representations have scalar endomorphisms, hence $PG_v$ acts freely on $X^{\theta\text{-s}}$, and the geometric quotient is a separated quasi-projective variety, with quotient map an analytically locally trivial principal bundle by Luna's slice theorem \cite[\S III.1, Corollaire 1]{Luna1973}. In particular the action is proper. Equation \eqref{YAMeDu7r} and freeness imply that $\mu|_{X^{\theta\text{-s}}}$ is a submersion.

\label{YAMsNq7v}Let $\lambda\in \fL_v$. When $\cM_{\theta,\lambda}$ is nonempty, holomorphic Marsden--Weinstein reduction makes it a holomorphic symplectic manifold of dimension $2p(v)$, with a symplectic form $\Omega_\lambda$ whose pullback to $\mu^{-1}(\lambda)^{\theta\text{-s}}$ is the restriction of $\Omega$. These are Nakajima's quiver varieties \cite{Nakajima1994,Nakajima1998}, in the unframed form of \cite{CrawleyBoevey2001}. The space $\cM_{\theta,\lambda}$ is the set of stable points of the GIT quotient $\mu^{-1}(\lambda)/\!\!/_{\chi_\theta}G_v$, which is projective over the affine quotient $\mu^{-1}(\lambda)/\!\!/G_v$ \cite[\S2]{King1994}. For $s\in\CC^\times$, the dilation
\begin{align}\label{YAMeDl3k}
\phi_s\colon\Rep(\bar Q,v)\too\Rep(\bar Q,v),\qquad\phi_s(a,a^*)=(sa,sa^*),
\end{align}
commutes with $G_v$, preserves $\theta$-stability, and satisfies $\phi_s^*\Omega=s^2\Omega$ and $\mu\circ\phi_s=s^2\mu$. It induces biholomorphisms $\cM_{\theta,\lambda}\to\cM_{\theta,s^2\lambda}$ that pull $\Omega_{s^2\lambda}$ back to $s^2\Omega_\lambda$. The weights of the dilations on the nonconstant homogeneous elements of $\CC[X]^{G_v}$ are positive.

\label{YAMsFr2u}A framing $w\in\N^{Q_0}$ is encoded by adjoining a vertex $\infty$ of dimension one with $w_i$ arrows $\infty\to i$ \cite{CrawleyBoevey2001}. Normalizing $g_\infty=1$ identifies $PG_{(v,1)}$ with $G_v$. For $\theta_i>0$ at the original vertices and $\theta_\infty=-\sum_{i\ne\infty}\theta_iv_i$, stability is equivalent to generation by the framing vertex: a proper nonzero subrepresentation has positive $\theta$-weight exactly when its framing component is zero. Such $\theta$ is generic.

\subsection{McKay quivers}\label{YAMsMc6t}

Let $\Gamma$ be as in the introduction, with irreducible representations $\rho_0,\dots,\rho_r$, where $\rho_0$ is trivial. The McKay quiver has $n_{ij}$ arrows from $i$ to $j$, the multiplicity of $\rho_j$ in $\CC^2\otimes\rho_i$. Since $\CC^2$ is self-dual, the McKay quiver is the double $\bar Q$ of a quiver $Q$ whose underlying graph is an extended Dynkin diagram of type $\widetilde A_r$, $\widetilde D_r$ or $\widetilde E_r$ \cite{CassensSlodowy1998}. The form $q$ is positive semidefinite with radical $\Z\delta$, the real roots are the vectors $\alpha$ with $q(\alpha)=1$, and the imaginary roots are the nonzero multiples of $\delta$ \cite{Kac1980}. Taking dimensions in $\CC^2\otimes\rho_i\cong\bigoplus_jn_{ij}\rho_j$ shows that $\delta_i=\dim\rho_i$, and $p(\delta)=1$.

Since $\delta_0=1$, the vertex $0$ is a framing vertex. Replacing $(a,a^*)$ by $(a^*,-a)$ for the arrows $a$ with head $0$ preserves $\Omega$ and $\mu$, so we may assume that every arrow between $0$ and another vertex starts at $0$. Normalizing $g_0=1$ identifies $PG_\delta$ with $\prod_{i\ge1}\GL_{\delta_i}$. The space $\h=\fL_\delta$ projects isomorphically onto $\CC^{\{1,\dots,r\}}$, which gives the coordinates $e_1,\dots,e_r$ of the introduction.

Every real root is congruent modulo $\Z\delta$ to $\pm\gamma$ for some $0<\gamma<\delta$, so for generic $\theta$ and every $\lambda\in\h$ we have $(\theta\cdot\alpha,\lambda\cdot\alpha)\neq(0,0)$ for every real root $\alpha$, which is Kronheimer's genericity condition. By Kronheimer's theorem \cite{Kronheimer1989}, with the identification of the quotients of stable points with hyperk\"ahler quotients \cite[\S6]{King1994}, \cite{Nakajima1994}, every $\cM_{\theta,\lambda}$ with $\lambda\in\h$ is a connected complex surface diffeomorphic to the minimal resolution of $\CC^2/\Gamma$. The affine quotient $\mu^{-1}(0)/\!\!/G_\delta$ is $\CC^2/\Gamma$, and $\cM_{\theta,0}\to\mu^{-1}(0)/\!\!/G_\delta$ is the minimal resolution \cite{Kronheimer1989,CassensSlodowy1998}. Its exceptional divisor is a tree of $r$ smooth rational curves with dual graph the finite Dynkin diagram \cite{Slodowy1980}, onto which the resolution retracts. In particular, $\cM_{\theta,0}$ is simply connected, and $H_2(\cM_{\theta,0};\Z)\cong\Z^r$ is spanned by the classes of these spherical curves.

Let $\lambda\in\h$ with $\lambda\cdot\alpha\neq0$ for every real root $\alpha$. Then every point $x$ of $\mu^{-1}(\lambda)$ is simple. Indeed, a nonzero subrepresentation of $x$ of minimal dimension $\gamma$ is simple, so $\gamma\in\Sigma_\lambda$ by \cite[Theorem 1.2]{CrawleyBoevey2001}. Since $\lambda\cdot\gamma=0$, the root $\gamma$ is imaginary with $\gamma\le\delta$, hence $\gamma=\delta$. In particular, $\cM_{\theta,\lambda}=\cM_{0,\lambda}$ is the affine quotient $\mu^{-1}(\lambda)/\!\!/G_\delta$.

\subsection{Poisson structures and tautological line bundles}\label{YAMsRh8e}

For a real symplectic form $\omega$, the Hamiltonian vector field $X_g$ of a function $g$ and the Poisson bracket are given by $\iota_{X_g}\omega=dg$ and $\{f,g\}=df(X_g)=\omega(X_f,X_g)$. A Poisson bivector $\pi$ is related to its bracket by $\{f,g\}=\pi(df,dg)$. We use the same conventions for holomorphic symplectic forms and holomorphic functions. For a holomorphic symplectic form $\Omega$ with Poisson bivector $\Pi$, the Poisson bivector of $\operatorname{Re}\Omega$ is $4\operatorname{Re}\Pi=2(\Pi+\bar\Pi)$ \cite[Proposition 2.10]{LaurentGengouxStienonXu2008}. More generally, for a holomorphic Poisson bivector $\Pi$, the real bivector $4\operatorname{Re}\Pi$ is Poisson because $[\Pi,\bar\Pi]=0$. Since $\Pi$ vanishes on covectors of type $(0,1)$, its bracket satisfies
\begin{align}\label{YAMeRh2z}
\{\operatorname{Re}F_1,\operatorname{Re}F_2\}=\operatorname{Re}\{F_1,F_2\},\qquad\{\operatorname{Re}F_1,\operatorname{Im}F_2\}=\operatorname{Im}\{F_1,F_2\}
\end{align}
for local holomorphic functions $F_1,F_2$. Hence $\Pi$ and $4\operatorname{Re}\Pi$ have the same symplectic leaves, and the leafwise symplectic form of $4\operatorname{Re}\Pi$ is the real part of that of $\Pi$. We regard $G_v$ and $PG_v$ as real Lie groups, and we identify the real dual of $\g_v$ with $\g_v$ by $\xi\mapsto\operatorname{Re}\langle\xi,\cdot\rangle$. Since $\iota_{\xi_X}\operatorname{Re}\Omega=d\operatorname{Re}\langle\mu,\xi\rangle$, the real symplectic manifold $(X,\operatorname{Re}\Omega)$ is a Hamiltonian space for the real Lie group $PG_v$, with moment map $\mu\colon X\to\g_v^0$.

\label{YAMsTb4n}Assume that $v_i>0$ for every $i\in Q_0$. The lattice $\Lambda$ is free of rank $|Q_0|-1$, and a $\Z$-basis of $\Lambda$ is a $\CC$-basis of $\fL_v$. Every holomorphic character of $G_v$ is of the form $\chi_m$ with $m\in\Z^{Q_0}$, and $\chi_m$ is trivial on $\Delta$ if and only if $m\cdot v=0$. The characters of $PG_v$ are therefore parametrized by $\Lambda$, with differential $d\chi_m(\xi)=\langle m,\xi\rangle$. The exact sequence $1\to\Delta\to G_v\to PG_v\to1$ gives $\pi_1(PG_v)\cong\Z^{Q_0}/\Z v$. Since $BPG_v$ is simply connected with $\pi_2(BPG_v)\cong\pi_1(PG_v)$, we get $H^2(BPG_v;\Z)\cong\Hom(\pi_1(PG_v),\Z)=\Lambda$. Let $Z\subset X^{\theta\text{-s}}$ be a $PG_v$-invariant embedded complex submanifold, so that $Z\to Z/PG_v$ is a holomorphic principal $PG_v$-bundle. For $m\in\Lambda$, the local sections over an open set $U\subset Z/PG_v$ of the tautological line bundle $\mathcal L_m$ of the introduction are the holomorphic functions $s$ on the preimage of $U$ in $Z$ with $s(g\cdot z)=\chi_m(g)\,s(z)$. Then $\mathcal L_m\otimes\mathcal L_{m'}\cong\mathcal L_{m+m'}$, and $\mathcal L_m$ is compatible with restriction to invariant submanifolds of $Z$. We normalize the first Chern class by $c_1=\big[\frac{i}{2\pi}R_\nabla\big]$ for a connection $\nabla$ with curvature $R_\nabla$. With the opposite convention for associated bundles, $\mathcal L_m$ is replaced by its dual, which changes the signs of its Chern classes. For a quiver variety $\cM_{\theta,\lambda}$, the map
\begin{align*}
\kappa\colon\Lambda\too H^2(\cM_{\theta,\lambda};\Z),\qquad m\longmapsto c_1(\mathcal L_m),
\end{align*}
is the degree two part of the Kirwan map $H^*_{PG_v}(\mathrm{pt};\Z)\to H^*(\cM_{\theta,\lambda};\Z)$.

For the McKay quivers and generic $\theta$, the Kirwan map $\kappa\colon\Lambda\to H^2(\cM_{\theta,0};\Z)$ is an isomorphism. Indeed, with the vertex $0$ in the role of the vertex $\infty$ of McGerty and Nevins \cite[\S3.2]{McGertyNevins2018}, the genericity of $\theta$ is their nondegeneracy condition \cite[Definition 3.1]{McGertyNevins2018}, and their theorem \cite[Theorem 1.2 and Convention 1.1]{McGertyNevins2018} gives the surjectivity of $H^*(BPG_\delta;\Z)\to H^*(\cM_{\theta,0};\Z)$. It follows that $\kappa$ is a surjective homomorphism between free abelian groups of rank $r$, hence an isomorphism.

\subsection{Shifted coisotropics}\label{YAMsCv1e}

We use the conventions of \cite{AitMohamedMayrand2026} for Dirac structures in $\mathbb TM=TM\oplus T^*M$, with the Dorfman bracket $[(u,\alpha),(v,\beta)]=\big([u,v],\mathcal L_u\beta-\iota_vd\alpha\big)$. We write $\Gamma_\gamma=\{(v,\iota_v\gamma)\}$ and $\Gamma_\pi=\{(\pi^\sharp\alpha,\alpha)\}$ for the graphs of a $2$-form and of a bivector, $L+\Gamma_B=\{(v,\alpha+\iota_vB):(v,\alpha)\in L\}$ and $L-L'=\{(v,\alpha-\alpha'):(v,\alpha)\in L,\ (v,\alpha')\in L'\}$. For a smooth map $\varphi\colon M'\to M$, the backward and forward images are $\varphi^*L=\{(v,\varphi^*\beta):(\varphi_*v,\beta)\in L\}$ and $\varphi_*L'=\{(\varphi_*u,\beta):(u,\varphi^*\beta)\in L'\}$. If $\pi$ is the Poisson bivector of a symplectic form $\omega$, then $\Gamma_\pi=\Gamma_\omega$.

Let $G$ be a Lie group with Lie algebra $\g$, acting on the left on a manifold $M$. The fundamental vector field of $x\in\g$ is $x_M(p)=\frac{d}{dt}\big|_{t=0}\exp(tx)\cdot p$, so that $[x_M,y_M]=-[x,y]_M$. The action Lie algebroid $\g\ltimes M$ is the trivial bundle $M\times\g$ with anchor $x\mapsto x_M$ and the bracket that equals $-[x,y]$ on constant sections. The coadjoint action satisfies $\langle\ad^*_x\xi,y\rangle=\langle\xi,[y,x]\rangle$, and the Lie--Poisson structure on $\g^*$ is $\pi^\sharp_\xi(x)=\ad^*_x\xi$. A Hamiltonian $G$-space is a symplectic manifold $(X,\omega_X)$ with an action of $G$ by symplectomorphisms and a $G$-equivariant map $\mu\colon X\to\g^*$ such that $\iota_{x_X}\omega_X=d\langle\mu,x\rangle$ for every $x\in\g$. Then
\begin{align}\label{YAMeMm1c}
d\mu_p(x_X)=\ad^*_x\mu(p),\qquad\langle d\mu_p(u),x\rangle=\omega_X(x_X,u),\qquad u\in T_pX.
\end{align}
In particular, the annihilator of $\im d\mu_p$ is the stabilizer algebra $\g_p$, and the symplectic orthogonal of $\g\cdot p=\{x_X(p):x\in\g\}$ is $\ker d\mu_p$.

\label{YAMsCt7q}We identify $T^*G$ with $G\times\g^*$ by left translations. The groupoid $T^*G\tto\g^*$ has source $\sss(g,\xi)=\xi$, target $\ttt(g,\xi)=\Ad^*_g\xi$ and multiplication $(g,\Ad^*_h\eta)\cdot(h,\eta)=(gh,\eta)$, and with the symplectic form $\omega=-d\vartheta$, where $\vartheta$ is the Liouville form, it is a symplectic groupoid \cite{CosteDazordWeinstein1987,Weinstein1987}. Its Lie algebroid is the trivial bundle $\g^*\times\g$ with anchor $a\mapsto\ad^*_a\xi$, and the infinitesimal form $\sigma_\omega\colon\g^*\times\g\to T^*\g^*$ of $\omega$ is $\sigma_\omega(a)=a$.

We use the $1$-shifted coisotropics of Mayrand \cite[Definition 3.4]{Mayrand2025} only over symplectic groupoids $(\G,\omega)\tto M$. Let $\ccc\colon\C\to\G$ be a Lie groupoid morphism over $\ccc\colon N\to M$, and let $\rho$ and $\rho_\G$ be the anchors of the Lie algebroids $A_\C$ and $A_\G$. A \defn{$1$-shifted coisotropic structure} on $\ccc$ is a Dirac structure $L_N$ on $N$ such that
\begin{align}\label{YAMeCp4h}
\ttt^*L_N=\sss^*L_N+\Gamma_{\ccc^*\omega},
\end{align}
and such that the map
\begin{align}\label{YAMeNd5j}
A_\C\too L_N\times_\ccc A_\G,\qquad a\mtoo\big((\rho(a),\ccc^*\sigma_\omega(\ccc_*a)),\ccc_*a\big),
\end{align}
is fibrewise surjective. Here $L_N\times_\ccc A_\G$ is the set of pairs $((v,\alpha),b)\in L_N\oplus\ccc^*A_\G$ with $\ccc_*v=\rho_\G(b)$ and $\alpha=\ccc^*\sigma_\omega(b)$. The structure is \defn{strong} when \eqref{YAMeNd5j} is a fibrewise bijection. Strong structures given by graphs of $2$-forms are the $1$-shifted Lagrangians \cite[\S\S3.1--3.2 and Lemma 3.3]{Mayrand2025}. Over the trivial groupoid, a $1$-shifted coisotropic structure is a \defn{$0$-shifted Poisson structure} on $\C$, i.e. a Dirac structure $L$ on $N$ with $\sss^*L=\ttt^*L$ and $\rho(A_\C)=L\cap TN$ \cite[Definition 3.10 and Proposition 3.11]{Mayrand2025}. It is strong if and only if the isotropy groups of $\C$ are discrete. The invariant functions of a $1$-shifted coisotropic form a Poisson algebra \cite[Theorem 3.14]{AitMohamedMayrand2026}. For a $0$-shifted Poisson structure $L$ on $\C$, the bracket of $f,g\in C^\infty(N)^\C$ is $\{f,g\}=df(v_g)$, where $v_g$ is any vector field with $(v_g,dg)\in L$. When $\C=G\ltimes N$ is the action groupoid of a free and proper action, $C^\infty(N)^\C=C^\infty(N/G)$, and we call $N/G$ with this Poisson structure the \defn{reduced space} of $(G\ltimes N,L)$.

The infinitesimal counterpart of a $1$-shifted coisotropic is a smooth map $\ccc\colon(N,L_N)\to(M,L_M)$ between Dirac manifolds such that
\begin{align*}
B_\ccc=\big\{\big((u,\alpha),(v,\beta)\big)\in L_N\times L_M:\ccc_*u=v,\ \alpha=\ccc^*\beta\big\}
\end{align*}
has constant rank \cite[Definition 2.2]{AitMohamedMayrand2026}. It is \defn{regular} if $L_N\cap TN$ and $L_M\cap TM$ have constant rank \cite[\S4.6]{AitMohamedMayrand2026}, and a $0$-shifted Poisson structure $L$ on $\C$ is regular if $L\cap TN$ has constant rank. Then $B_\ccc$ is a Lie algebroid over $N$ with anchor $((u,\alpha),(v,\beta))\mapsto u$ \cite[Theorem 2.3(1) and its proof]{AitMohamedMayrand2026}. If $\ccc$ is a strong Dirac map, i.e. $\ccc_*L_N=L_M$ and $\ker d\ccc\cap(L_N\cap TN)=0$, then $B_\ccc\cong\ccc^*L_M$ \cite[Example 2.4(3)]{AitMohamedMayrand2026}.

For the cotangent groupoid, let $(P,\pi_P)$ be a Poisson manifold with an action of $G$ by Poisson diffeomorphisms and a $G$-equivariant map $J\colon P\to\g^*$ such that $\pi_P^\sharp d\langle J,x\rangle=x_P$ for every $x\in\g$. Then the groupoid morphism $G\ltimes P\to T^*G$, $(g,p)\mapsto(g,J(p))$, with the Dirac structure $\Gamma_{\pi_P}$, is a $1$-shifted coisotropic by \cite[Proposition 9.3]{Mayrand2025}, since the action is Hamiltonian in the sense of \cite[Definition 9.1]{Mayrand2025}. Indeed, \eqref{YAMeCp4h} follows from the equivariance of $J$, the identity $\pi_P^\sharp d\langle J,x\rangle=x_P$ and the $G$-invariance of $\pi_P$, and the non-degeneracy condition of \cite[Definition 9.1]{Mayrand2025} holds since $\Gamma_{\pi_P}\cap TP=0$. It is strong, because an element $((v,\alpha),b)$ of $\Gamma_{\pi_P}\times_\ccc(\g^*\times\g)$ satisfies $\alpha=d\langle J,b\rangle$, hence $v=b_P$, so that \eqref{YAMeNd5j} becomes the identity of $\g$. For a Hamiltonian $G$-space $(X,\omega_X,\mu)$, condition \eqref{YAMeCp4h} becomes $\ccc^*\omega=\ttt^*\omega_X-\sss^*\omega_X$, and $G\ltimes X\to T^*G$, $(g,p)\mapsto(g,\mu(p))$, is a $1$-shifted Lagrangian.

\section{Decorated quiver varieties}\label{YAMsQv3c}

In this section, we establish the Poisson geometry of decorated quiver varieties and their shifted coisotropic presentation, and we prove Theorem \ref{YAMtBq2y}. We then describe the brackets of trace functions, and we study several classes of decorations and their relation to ordinary quiver varieties.

\subsection{Reduction along invariant submanifolds}\label{YAMsIv2m}

Let $N\subset\g^*$ be a $G$-invariant embedded submanifold, and let $\ccc\colon N\hookrightarrow\g^*$ be the inclusion. Since $N$ is invariant and embedded, the orbit maps $G\to N$ are smooth, so $\ad^*_x\xi\in T_\xi N$ for $\xi\in N$ and $x\in\g$. If $x\in(T_\xi N)^\circ$, then $\langle\ad^*_x\xi,y\rangle=-\langle\ad^*_y\xi,x\rangle=0$ for every $y\in\g$, so $\ad^*_x\xi=0$. Hence $\ad^*_x\xi$ only depends on $\ccc^*x$, and $N$ is a Poisson submanifold of $\g^*$, with Poisson structure
\begin{align}\label{YAMePn7m}
\pi_N^\sharp(\ccc^*x)=\ad^*_x\xi,\qquad\xi\in N,\ x\in\g.
\end{align}
Its symplectic leaves are the orbits of the identity component of $G$ contained in $N$, with their Kirillov--Kostant--Souriau forms $\omega_\cO(\ad^*_x\xi,\ad^*_y\xi)=\langle\xi,[x,y]\rangle$.

\begin{proposition}\label{YAMpIv1n}
Let $N\subset\g^*$ be a $G$-invariant embedded submanifold. The inclusion $\ccc\colon(N,\Gamma_{\pi_N})\to(\g^*,\Gamma_\pi)$ is an infinitesimal $1$-shifted coisotropic with $B_\ccc\cong\g\ltimes N$. The groupoid morphism
\begin{align*}
\ccc\colon G\ltimes N\too T^*G,\qquad(g,\xi)\mtoo(g,\xi),
\end{align*}
equipped with the Dirac structure $\Gamma_{\pi_N}$, is a strong $1$-shifted coisotropic.
\end{proposition}

\begin{proof}
By \eqref{YAMePn7m}, $\ccc_*\Gamma_{\pi_N}=\{(\ad^*_x\xi,x):x\in\g\}=\Gamma_\pi$, and $\ker d\ccc=0$. Hence $\ccc$ is a strong Dirac map, and $B_\ccc$ is the action Lie algebroid of $\Gamma_\pi$ on $N$ \cite[Example 2.4(3)]{AitMohamedMayrand2026}. Under the identification $x\mapsto(\ad^*_x\xi,x)$, the Lie algebroid $\Gamma_\pi$ is $\g^*\times\g$ with anchor $x\mapsto\ad^*_x\xi$ and bracket $-[x,y]$ on constant sections (\S\ref{YAMsCv1e}), i.e. $\g\ltimes\g^*$. It follows that $B_\ccc\cong\g\ltimes N$, which has constant rank $\dim\g$. The coadjoint action preserves $\pi_N$, and \eqref{YAMePn7m} says that $\pi_N^\sharp d\langle\ccc,x\rangle=x_N$. The second assertion follows from the construction of \S\ref{YAMsCt7q}, with $P=N$ and $J=\ccc$.
\end{proof}

\begin{remark}\label{YAMrEx2p}
For $N=\g^*$, the morphism $\ccc$ is the identity of $T^*G$. For every coadjoint orbit $\cO\subset N$, the backward image of $\Gamma_{\pi_N}$ along $\cO\hookrightarrow N$ is the graph of the Kirillov--Kostant--Souriau form, and the $1$-shifted Lagrangian $G\ltimes\cO=T^*G|_\cO$ of \cite[Proposition 3.7]{Mayrand2025} factors through $G\ltimes N$.
\end{remark}

\begin{remark}\label{YAMrCv9t}
Let $N\subset\g^*$ consist of fixed points of $G$. Then $B_\ccc\cong\g\ltimes N$ is the trivial bundle of Lie algebras $N\times\g$, with zero anchor, and $H^\bullet(B_\ccc)\cong C^\infty(N)\otimes H^\bullet(\g;\R)$. This cohomology can differ from the de Rham cohomology of $G$. For a connected real Lie group $G$ with a character $\chi\colon G\to\CC^\times$, the left-invariant $1$-form $d\log|\chi|$ is exact on $G$, but it defines a nonzero class in $H^1(\g;\R)$ when $\chi$ is not unitary. On the other hand, $\frac1{2\pi}d\arg\chi$ is closed and not exact on $G$ when $\chi$ is nontrivial on a maximal compact subgroup.
\end{remark}

For quivers, the gauge group acts through a quotient, and we use the following observation. If a closed normal subgroup $C\subset G$ acts trivially on a Hamiltonian $G$-space and $\mu$ takes values in $\mathfrak c^\circ=(\g/\mathfrak c)^*$, the action is Hamiltonian for $G/C$. For an invariant $N\subset\g^*$, one has $\mu^{-1}(N)=\mu^{-1}(N\cap\mathfrak c^\circ)$. If the intersection is embedded, it is an invariant submanifold of $(\g/\mathfrak c)^*$.

Let $(X,\omega_X,\mu)$ be a Hamiltonian $G$-space and let $N\subset\g^*$ be a $G$-invariant embedded submanifold transverse to $\mu$. Then $Z=\mu^{-1}(N)$ is a $G$-invariant embedded submanifold of $X$ of codimension $\dim\g-\dim N$, and $T_zZ=d\mu_z^{-1}(T_\xi N)$, where $\xi=\mu(z)$. In particular $\ker d\mu_z\subset T_zZ$. If $\g$ acts locally freely on $Z$, then $\mu$ is a submersion along $Z$ by \eqref{YAMeMm1c}, and the transversality of $\mu$ and $N$ is automatic. Since $(\ker d\mu_z)^{\omega_X}=\g\cdot z$, the space $(T_zZ)^{\omega_X}$ is contained in $\g\cdot z$. By \eqref{YAMeMm1c}, a vector $x_X(z)$ lies in $(T_zZ)^{\omega_X}$ if and only if $x$ annihilates $d\mu_z(T_zZ)=\im d\mu_z\cap T_\xi N$, whose annihilator is $\g_z+(T_\xi N)^\circ$. Hence
\begin{align}\label{YAMeOr8q}
(T_zZ)^{\omega_X}=\{x_X(z):x\in(T_\xi N)^\circ\}\subset\g\cdot z.
\end{align}

For $\alpha\in T_z^*X$, let $\omega_X^{-1}\alpha$ be the vector $u$ with $\iota_u\omega_X=\alpha$. A covector $\alpha$ annihilates a subspace $W\subset T_zX$ if and only if $\omega_X^{-1}\alpha\in W^{\omega_X}$. Taking $W=\g\cdot z$ gives
\begin{align}\label{YAMeKr9s}
\omega_X^{-1}\big((\g\cdot z)^\circ\big)=\ker d\mu_z\subset T_zZ.
\end{align}
For $z\in Z$, let
\begin{align}\label{YAMeLz1t}
L_Z|_z=\big\{\big(\omega_X^{-1}\alpha+x_X(z),\ \alpha|_{T_zZ}\big):\alpha\in(\g\cdot z)^\circ,\ x\in\g\big\},
\end{align}
which is a subspace of $\mathbb T_zZ$ by \eqref{YAMeKr9s}. For $\xi\in N$, let $G_\xi$ be the coadjoint stabilizer of $\xi$. When $G$ acts freely and properly on $Z$, we write $q\colon Z\to Z/G$ for the quotient map and
\begin{align*}
Z_\xi=\mu^{-1}(\xi),\qquad P_\xi=Z_\xi/G_\xi,\qquad j_\xi\colon P_\xi\too Z/G,\quad[z]_{G_\xi}\mtoo[z]_G.
\end{align*}
As a set, $P_\xi$ is identified with $\mu^{-1}(\cO)/G$, where $\cO=G\cdot\xi$.

When $G$ acts freely and properly on $Z$, the quotient $Z/G$ is the reduction of $X$ along the $1$-shifted coisotropic $G\ltimes N\to T^*G$ of Proposition \ref{YAMpIv1n}. Since $N\times_{\g^*}X=Z$ is a transverse fibre product and the quotient map is a submersion, $Z/G$ is a Poisson manifold by \cite[Theorem 9.4 and Remark 9.2]{Mayrand2025}, applied with the trivial groupoid as the second groupoid. The following proposition describes the reduced Poisson bracket in terms of local extensions and determines the symplectic leaves.

\begin{proposition}\label{YAMtAq1x}
Let $(X,\omega_X,\mu)$ be a Hamiltonian $G$-space, let $N\subset\g^*$ be a $G$-invariant embedded submanifold transverse to $\mu$, and let $Z=\mu^{-1}(N)$.
\begin{enumerate}
\item Let $f,g\in C^\infty(Z)^G$. For every $z\in Z$ and all extensions $F_1,F_2$ of $f,g$ to a neighbourhood of $z$ in $X$, the number
\begin{align}\label{YAMeBr1k}
\{f,g\}(z)=\{F_1,F_2\}_X(z)
\end{align}
depends only on $f$ and $g$. This bracket makes $C^\infty(Z)^G$ a Poisson algebra, in which $\mu^*C^\infty(N)^G$ is central.
\item Assume that $\g$ acts locally freely on $Z$. The strong fibre product over $T^*G$ of the $1$-shifted coisotropic $G\ltimes N\to T^*G$ of Proposition \ref{YAMpIv1n} and the $1$-shifted Lagrangian $G\ltimes X\to T^*G$ is $G\ltimes Z$. The hypotheses of \cite[Corollary 4.3]{Mayrand2025} hold, and the induced $0$-shifted Poisson structure is $L_Z$.
\item Assume that $\g$ acts locally freely on $Z$. Then $L_Z$ is a strong $0$-shifted Poisson structure on the action groupoid $G\ltimes Z$, whose bracket of invariant functions is \eqref{YAMeBr1k}. If $G$ acts freely and properly on $Z$, then the reduced space $Z/G$ is a Poisson manifold, with Poisson structure determined by $q^*\{k_1,k_2\}=\{q^*k_1,q^*k_2\}$, and $L_Z=q^*\Gamma_{\pi_{Z/G}}$. For every $\xi\in N$, the map $j_\xi$ is an injective immersion, and the symplectic leaves of $Z/G$ are the images under $j_\xi$ of the connected components of the manifolds $P_\xi$, $\xi\in N$. The restriction of $j_\xi$ to each connected component of $P_\xi$ is a diffeomorphism onto a leaf.
\end{enumerate}
\end{proposition}

\begin{proof}
(1) For local extensions $F$ of an invariant function on $Z$, equation \eqref{YAMeMm1c} gives
\begin{align*}
\langle d\mu(X_F),x\rangle=-dF(x_X)=0\quad\text{on }Z.
\end{align*}
Hence $X_F|_Z\in\ker d\mu\subset TZ$. The identity $\{F_1,F_2\}_X=dF_1(X_{F_2})=-dF_2(X_{F_1})$ on $Z$ gives independence of both extensions. Smoothness, invariance, the Leibniz rule and Jacobi follow from the ambient bracket, since the bracket of extensions extends the reduced bracket. For an extension $U$ of $u\in C^\infty(N)^G$, $X_{U\circ\mu}(z)=(dU_{\mu(z)})_X(z)$, hence $\{f,\mu^*u\}=0$.

(2) Under local freeness the map defining \eqref{YAMeLz1t} has kernel parametrized by $(T_zZ)^\circ$: by \eqref{YAMeOr8q}, for each $\alpha\in(T_zZ)^\circ$ there is a unique $x$ with $x_X=-\omega_X^{-1}\alpha$. The map therefore has rank $\dim X-(\dim\g-\dim N)=\dim Z$, and $L_Z$ is smooth.

The arrow maps $\id\times\ccc$ and $\id\times\mu$ are transverse, and their Lie algebroid maps are transverse (both are the identity on the $\g$-fibres). The strong fibre product is $G\ltimes Z$. With $p_1=\mu|_Z$ and $p_2$ the inclusion, the Dirac structure of \cite[Corollary 4.3]{Mayrand2025} is
\begin{align*}
p_2^*\Gamma_{\omega_X}-p_1^*\Gamma_{\pi_N}
=\{(v,\iota_{v-x_X}\omega_X|_{TZ}):d\mu(v)=\ad_x^*\mu(z)\}=L_Z,
\end{align*}
where the last equality follows from $d\mu(v-x_X)=0$ and \eqref{YAMeKr9s}.

(3) The structure is strong since the isotropy groups are discrete. If $(v_g,dg)\in L_Z$, choose an extension $F_2$ of $g$. Its differential annihilates $\g\cdot z$, and \eqref{YAMeOr8q} and \eqref{YAMeLz1t} give $v_g(z)-X_{F_2}(z)\in\g\cdot z$. It follows that $df(v_g)=\{F_1,F_2\}_X|_Z$.

For a free and proper action, \cite[Corollary 5.11]{Mayrand2025} gives a unique Poisson structure $\pi_{Z/G}$ on $Z/G$ with $L_Z=q^*\Gamma_{\pi_{Z/G}}$. By the preceding computation and the formula $\{f,g\}=df(v_g)$ of \S\ref{YAMsCv1e}, its bracket satisfies $q^*\{k_1,k_2\}=\{q^*k_1,q^*k_2\}$, where the right-hand side is \eqref{YAMeBr1k}. By \eqref{YAMeLz1t} and \eqref{YAMeKr9s}, the vector components of $L_Z|_z$ are the vectors $u+x_X(z)$ with $u\in\ker d\mu_z$ and $x\in\g$. Hence
\begin{align*}
\im\pi_{Z/G}^\sharp|_{q(z)}=dq(\ker d\mu_z).
\end{align*}
The map $\mu|_Z$ is a submersion, and the closed group $G_\xi$ acts freely and properly on $Z_\xi$. Equivariance gives injectivity of $j_\xi$ and
\begin{align*}
\ker d\mu_z\cap(\g\cdot z)=\g_\xi\cdot z,
\end{align*}
so $j_\xi$ is an immersion tangent to the characteristic distribution, with image tangent space $dq(\ker d\mu_z)$. Let $k$ be a local function on $Z/G$ and let $F$ be a local extension of $q^*k$. Then $(X_F,dF|_{TZ})\in L_Z=q^*\Gamma_{\pi_{Z/G}}$ by \eqref{YAMeLz1t}, so $dq(X_F)$ is the Hamiltonian vector field of $k$. By (1), $X_F$ is tangent to $Z$ and $\mu$ is constant along its trajectories in $Z$. Translating these local lifts by constant group elements into $Z_\xi$, and using the injectivity of $j_\xi$, we see that a piecewise Hamiltonian path starting in $j_\xi(P)$, for a connected component $P$ of $P_\xi$, stays in $j_\xi(P)$. Since Hamiltonian trajectories generate the leaves \cite[\S4.1]{CrainicFernandesMarcut2021}, the leaf through a point of $j_\xi(P)$ is contained in $j_\xi(P)$. Conversely, $j_\xi|_P$ is an immersion of a connected manifold whose tangent spaces $dq(\ker d\mu_z)$ are tangent to the leaves, so $j_\xi(P)$ is contained in a single leaf. Hence $j_\xi(P)$ is a leaf, and $j_\xi|_P$ is a bijective immersion onto it between manifolds of the same dimension. Since leaves are initial submanifolds, $j_\xi|_P$ is a diffeomorphism onto this leaf.
\end{proof}

Part (1) and its proof hold without change for a holomorphic symplectic manifold with a holomorphic Hamiltonian action of a complex Lie group, for holomorphic invariant functions and local holomorphic extensions.

The $0$-shifted Poisson structure of \cite[Corollary 4.3]{Mayrand2025} depends on the order of the two factors. Exchanging them gives $p_1^*L_1-p_2^*L_2$, which defines the opposite Poisson structure on $Z/G$. The order of Proposition \ref{YAMtAq1x}(2) is the one for which the bracket of invariant functions is the restriction \eqref{YAMeBr1k} of the bracket of $X$.

When $N$ consists of fixed points of $G$, and $G$ acts freely and properly on $Z$, we have $G_\xi=G$ for every $\xi\in N$. Hence $\mu$ descends to a submersion $Z/G\to N$, and the symplectic leaves of $Z/G$ are the connected components of its fibres $\mu^{-1}(\xi)/G$. The functions on $N$ pulled back by $\mu$ are Casimir functions. The central decorations of the introduction are of this type, and so is every submanifold $N$ when $G$ is abelian.

\subsection{Decorations}\label{YAMsDc2y}

We now apply Proposition \ref{YAMtAq1x} to the representation spaces of quivers. Throughout, $Q$ is a quiver, $v\in\N^{Q_0}$ is a nonzero dimension vector, $X=\Rep(\bar Q,v)$, and $\mu\colon X\to\g_v^0$ is the moment map \eqref{YAMeMq1y}.

Decorations, decorated quiver varieties and the notation $Z^\circ$ are those of the introduction. The same name is used in \cite{HalpernLeistnerKemboi2022} for an unrelated notion, with linear GIT quotients and no moment map.

For vertexwise decorations, $N^0=(\prod_iN_i)\cap\g_v^0$ is embedded in each of the following cases.
\begin{enumerate}
\item Some $N_j$ with $v_j>0$ is invariant under scalar translations. Then the total trace is a submersion on $\prod_iN_i$.
\item All $N_i$ lie in $\fsl_{v_i}$.
\item All $N_i$ are single orbits. Then $N^0$ is empty or a locally closed orbit.
\end{enumerate}

We use four kinds of vertex decorations.
\begin{itemize}
\item[{\tikz[baseline=-2.6pt]\node[qd=black]{};}] A \defn{fixed} vertex is decorated by a single orbit $\cO_i\subset\gl_{v_i}$, for instance a scalar $\lambda_i\id_{v_i}$. The scalars are the levels of Nakajima's construction, and a product of orbits in $\g_v^0$ gives the $1$-shifted Lagrangian of Remark \ref{YAMrEx2p}.
\item[{\tikz[baseline=-2.6pt]\node[qd=mtone]{};}] A \defn{scalar} vertex is decorated by the line $\CC\id_{v_i}$. Its points are fixed by $\GL_{v_i}$, and its Poisson structure is zero.
\item[{\tikz[baseline=-2.6pt]\node[qd=mtstab]{};}] A \defn{semisimple} vertex is decorated by a class $D_{\mathbf m}\subset\gl_{v_i}$, where $\mathbf m=(m_1,\dots,m_s)$ is a composition of $v_i$ with $s\ge2$. It consists of the diagonalizable matrices with $s$ pairwise distinct eigenvalues of multiplicities $m_1,\dots,m_s$ in some order. Its orbits have dimension $v_i^2-\sum_km_k^2$, and the eigenvalues give $s$ further parameters.
\item[{\tikz[baseline=-2.6pt]\node[qd=mttwo]{};}] A \defn{free} vertex is decorated by $\gl_{v_i}$. The level at $i$ is then not constrained, although $\GL_{v_i}$ is still divided out, and $\mu_i$ is unconstrained. At a vertex of dimension one, free and scalar decorations coincide.
\end{itemize}
The figures use the same colours for scalar, semisimple and free vertices.

\begin{lemma}[Semisimple decorations]\label{YAMvFourSemi}
Let $\mathbf m=(m_1,\dots,m_s)$ be a composition of $n$ with $s\ge2$. The class $D_{\mathbf m}$ is an embedded complex submanifold of $\gl_n$ of dimension $n^2-\sum_km_k^2+s$. Locally its eigenvalues can be labelled by holomorphic functions invariant under conjugation.
\end{lemma}

\begin{proof}
Let $\mathrm{Fl}_{\mathbf m}=\GL_n/\prod_k\GL_{m_k}$ be the manifold of ordered decompositions $\CC^n=V_1\oplus\dots\oplus V_s$ with $\dim V_k=m_k$, and let $F\colon\mathrm{Fl}_{\mathbf m}\times\CC^s\to\gl_n$ be the map $((V_k)_k,c)\mapsto\sum_kc_k\,\pr_{V_k}$.

Let $A_0\in D_{\mathbf m}$, choose pairwise disjoint open discs $O_1,\dots,O_s$ centred at its eigenvalues, where $O_k$ is centred at an eigenvalue of multiplicity $m_k$, and let $U$ be the connected component of $A_0$ in the open set of matrices with no eigenvalue on $\bigcup_k\partial O_k$. It is $\GL_n$-invariant.

On $U$, the Riesz projections
\begin{align*}
P_k(B)=\frac{1}{2\pi i}\oint_{\partial O_k}(z-B)^{-1}\,dz
\end{align*}
are holomorphic of rank $m_k$. It follows that $c_k(B)=\tr(BP_k(B))/m_k$ and $R(B)=((\im P_k(B))_k,(c_k(B))_k)$ are holomorphic.

Since $R\circ F=\id$ on $F^{-1}(U)\cap(\mathrm{Fl}_{\mathbf m}\times\prod_kO_k)$, the map $F$ is an embedding there, with image the closed subset $D_{\mathbf m}\cap U=\{B\in U:F(R(B))=B\}$ of $U$. The domain of this embedding is open in $\mathrm{Fl}_{\mathbf m}\times\CC^s$, so its dimension is $n^2-\sum_km_k^2+s$. This proves that $D_{\mathbf m}$ is embedded, with holomorphic functions $c_k$ on $D_{\mathbf m}\cap U$ that are invariant under conjugation.
\end{proof}

Scalar, semisimple and free decorations satisfy $N_i+\CC\id_{v_i}=N_i$. It follows that every family of vertex decorations of these four kinds is a decoration, by case (1) above, or by case (3) if every vertex of positive dimension is fixed. We call a quiver with a dimension vector and a family of vertex decorations a \defn{decorated quiver}.

Decorated quiver varieties contain the classical constructions. When each vertex has the fixed scalar value $\lambda_i\id_{v_i}$, $\cM_\theta(v,N)$ is Nakajima's quiver variety $\cM_{\theta,\lambda}$, which is symplectic. If every vertex is scalar and $v_i>0$ for every $i$, then $N^0=\fL_v$, and $\cM_\theta(v,N)$ is the family of the quiver varieties over all central levels. More generally, every connected embedded complex submanifold of $\fL_v$ is a decoration, which gives the central families of the introduction.

As in \S\ref{YAMsRh8e}, we regard $PG_v$ as a real Lie group with dual $\g_v^0$. The cotangent groupoid $T^*PG_v\tto\g_v^0$ is a symplectic groupoid, which we identify with $PG_v\times\g_v^0$ by left translations (\S\ref{YAMsCt7q}). The action groupoids of $PG_v$ on $N^0$ and on $X^{\theta\text{-s}}$ map to it by
\begin{align*}
PG_v\ltimes N^0\too T^*PG_v,\quad(g,\xi)\mtoo(g,\xi),\qquad PG_v\ltimes X^{\theta\text{-s}}\too T^*PG_v,\quad(g,x)\mtoo(g,\mu(x)).
\end{align*}
The intersection in Theorem \ref{YAMtBq2y} is the fibre product $PG_v\ltimes Z^\circ$, with reduced space $\cM_\theta(v,N)$, as in the following diagram.

\[
\begin{tikzcd}[column sep=3.2em,row sep=2.6em]
\cM_\theta(v,N) & PG_v\ltimes Z^\circ \arrow[l,"/PG_v"'] \arrow[r,hook] \arrow[d] \arrow[dr,phantom,"\lrcorner",very near start] & PG_v\ltimes\Rep(\bar Q,v)^{\theta\text{-s}} \arrow[d,"\id\times\mu"] \\
& PG_v\ltimes N^0 \arrow[r,hook] & T^*PG_v \arrow[r,shift left=0.6ex] \arrow[r,shift right=0.6ex] &[-1.2em] \g_v^0
\end{tikzcd}
\]

\begin{proof}[\normalfont\bfseries Proof of Theorem \ref{YAMtBq2y}]
By \S\ref{YAMsKs3j}, the action of $PG_v$ on $X^{\theta\text{-s}}$ is free and proper and $\mu$ is a submersion. Thus $Z^\circ$ is an invariant complex submanifold of codimension $\dim\mathfrak{pg}_v-\dim N^0$, and $q\colon Z^\circ\to\cM_\theta(v,N)$ is a holomorphic principal bundle. Equation \eqref{YAMeDp5c} gives
\begin{align*}
\dim\cM_\theta(v,N)=\dim X-2\dim\mathfrak{pg}_v+\dim N^0=2p(v)+\dim N^0.
\end{align*}
The holomorphic version of Proposition \ref{YAMtAq1x}(1) defines the holomorphic Poisson bivector $\Pi$ on the quotient by the bracket of local holomorphic extensions. Applied to $(X^{\theta\text{-s}},\operatorname{Re}\Omega)$, parts (2) and (3) give the asserted shifted intersection and its real reduced Poisson bivector $\pi$. Equation \eqref{YAMeRh2z}, applied to holomorphic extensions, gives $\pi=4\operatorname{Re}\Pi$.

For $\xi\in\cO\subset N^0$, Proposition \ref{YAMtAq1x}(3) identifies the leaves with the images of the connected components of $P_\xi=\mu^{-1}(\xi)^{\theta\text{-s}}/G_\xi$. As $\cO$ is an orbit of an algebraic action, it is locally closed, hence embedded. Since $\mu$ is a submersion, $S=\mu^{-1}(\cO)^{\theta\text{-s}}$ is an invariant embedded submanifold. Its quotient is embedded (locally it is the inverse image of $S$ by a section of $q$). The injective immersion $j_\xi\colon P_\xi\to q(S)$ is a bijection between manifolds of dimension $2p(v)+\dim\cO$, hence a diffeomorphism. This proves the leaf assertion.
\end{proof}

As in Proposition \ref{YAMtAq1x}(1), the functions $\mu^*u$, for $u$ a $G_v$-invariant holomorphic function on an invariant open subset of $N^0$, are Casimir functions of $\cM_\theta(v,N)$. They include the levels $\lambda_i$ at the scalar vertices. At a semisimple vertex, they include the eigenvalue functions $c_k$, defined on invariant open subsets by the charts above.

\subsection{Trace functions and necklace brackets}\label{YAMsTr5d}

We now describe the bracket on the trace functions of oriented cycles. We first give an algebraic version of the bracket \eqref{YAMeBr1k}, which needs neither transversality nor smoothness. Let $G$ be a complex reductive group, not necessarily connected, acting on an affine Poisson variety $X$ by Poisson automorphisms, with a $G$-equivariant comoment map $\mu^*\colon\CC[\g^*]\to\CC[X]$ such that the Hamiltonian vector field of $\mu^x=\mu^*(x)$ is $x_X$ for every $x\in\g$.

\begin{proposition}\label{YAMpAl3m}
Let $J\subset\CC[\g^*]$ be a $G$-stable ideal and let $I=\CC[X]\,\mu^*(J)$. Then $I^G=I\cap\CC[X]^G$ is a Poisson ideal of $\CC[X]^G$, and
\begin{align*}
\CC[\mu^{-1}(V(J))]^G=(\CC[X]/I)^G=\CC[X]^G/I^G
\end{align*}
is a Poisson algebra, where $\mu^{-1}(V(J))=\operatorname{Spec}(\CC[X]/I)$ is the scheme-theoretic preimage of the closed subscheme of $\g^*$ defined by $J$. The image of $\mu^*\CC[\g^*]^G$ is central in it.
\end{proposition}

\begin{proof}
Let $f\in\CC[X]^G$. For $x\in\g$, we have $\{f,\mu^x\}=x_X(f)=0$, since $f$ is annihilated by $\g$. Since $\mu^*$ is an algebra map, the Leibniz rule gives $\{f,\mu^*u\}=0$ for every $u\in\CC[\g^*]$. If $h=\sum_ka_k\,\mu^*(u_k)\in I$, then $\{f,h\}=\sum_k\{f,a_k\}\mu^*(u_k)\in I$. If $h$ is also invariant, then so is $\{f,h\}$, because $G$ acts by Poisson automorphisms. Hence $I^G$ is a Poisson ideal of $\CC[X]^G$. The ideal $I$ is $G$-stable because $J$ is $G$-stable and $\mu^*$ is equivariant. Since $G$ is reductive, the functor of invariants is exact on rational $G$-modules, so $(\CC[X]/I)^G=\CC[X]^G/I^G$. The last assertion follows from $\{f,\mu^*u\}=0$.
\end{proof}

For $J$ the ideal of the origin, Proposition \ref{YAMpAl3m} is the reduction of \'Sniatycki and Weinstein \cite{SniatyckiWeinstein1983}. Suppose that $X$ is smooth and symplectic, and that $\bar N\subset\g^*$ is a smooth closed $G$-stable subvariety transverse to $\mu$. Then $\mu^{-1}(\bar N)$ is smooth as a scheme and, in particular, reduced, and the bracket of Proposition \ref{YAMpAl3m} is the restriction of the holomorphic version of \eqref{YAMeBr1k}, since both are restrictions of brackets of extensions.

For quivers, let $\bar N$ be a closed $G_v$-stable subvariety of $\g_v^0$ with ideal $I_{\bar N}$. Then $\CC[\mu^{-1}(\bar N)]^{G_v}=\CC[X]^{G_v}/I^{G_v}$ with $I=\CC[X]\mu^*(I_{\bar N})$, by Proposition \ref{YAMpAl3m}. This Poisson algebra is therefore generated by the restrictions of the traces of oriented cycles of $\bar Q$ (\S\ref{YAMsRp1x}), and their brackets are computed in $X$.

In terms of the matrix entries, $\Omega=\sum_{a\in Q_1}\sum_{p,q}da_{pq}\wedge da^*_{qp}$. Hence $\{a_{pq},a^*_{qp}\}=1$ and all other brackets of coordinates vanish, with the conventions of \S\ref{YAMsRh8e}.

The bracket of the traces of two oriented cycles of $\bar Q$ is the trace of their necklace bracket, since the trace map from the necklace Lie algebra of $\bar Q$ to $\CC[X]^{G_v}$ is a Lie algebra morphism \cite[Proposition 3.5]{Ginzburg2001}, \cite{BocklandtLeBruyn2002}. For the Jordan quiver, with loop matrix $B$ and dual loop matrix $B^*$, this gives
\begin{align}\label{YAMeJx4f}
\{\tr B^k,\tr(B^*)^l\}=kl\,\tr\big(B^{k-1}(B^*)^{l-1}\big),\qquad\{\tr B^k,\tr B^l\}=\{\tr(B^*)^k,\tr(B^*)^l\}=0.
\end{align}

By Theorem \ref{YAMtBq2y}, these brackets compute the bracket of $\cM_\theta(v,N)$ on the pulled-back trace functions, for every decoration.

\subsection{Hamiltonian decorations and legs}\label{YAMsUf1c}

Hamiltonian decorations allow moment maps that are not inclusions, for instance coverings of decorations. We identify $\g_v^0$ with the dual of $\mathfrak{pg}_v$ by the trace pairing, with its holomorphic Lie--Poisson structure.

\begin{definition}\label{YAMdHp2k}
A \defn{Hamiltonian decoration} of $(Q,v)$ is a holomorphic Poisson manifold $(P,\pi_P)$ with a holomorphic action of $G_v$ by Poisson automorphisms and a $G_v$-equivariant holomorphic map $J\colon P\to\g_v^0$ such that, for every $\eta\in\g_v$, the holomorphic Hamiltonian vector field $\pi_P^\sharp\,d\langle J,\eta\rangle$ is the fundamental vector field $\eta_P$. The Lie algebra of $\Delta$ is spanned by $(\id_{v_i})_i$, which acts on $P$ by the Hamiltonian vector field of $\langle J,(\id_{v_i})_i\rangle=\sum_i\tr J_i=0$. The connected group $\Delta$ therefore acts trivially, and $PG_v$ acts on $P$. For $\theta\in\Z^{Q_0}$ with $\theta\cdot v=0$, we put
\begin{align*}
Z_P=\{(x,p)\in X^{\theta\text{-s}}\times P:\mu(x)=J(p)\},\qquad\cM_\theta(v,P)=Z_P/PG_v.
\end{align*}
\end{definition}

Every decoration $N^0$ is a Hamiltonian decoration, with $J$ the inclusion and the Poisson structure of \eqref{YAMePn7m}. We write $X\times\bar P$ for the product of $(X,\Omega)$ with $(P,-\pi_P)$.

\begin{proposition}\label{YAMpGd5r}
Let $(P,\pi_P,J)$ be a Hamiltonian decoration of $(Q,v)$, and let $\theta\in\Z^{Q_0}$ with $\theta\cdot v=0$.
\begin{enumerate}
\item The set $Z_P$ is a $G_v$-invariant embedded complex submanifold of $X^{\theta\text{-s}}\times P$, on which $PG_v$ acts freely and properly. If $Z_P$ is nonempty, then $\cM_\theta(v,P)$ is a complex manifold of dimension $2p(v)+\dim P$, with a unique holomorphic Poisson structure such that
\begin{align*}
\{f,g\}=\{F_1,F_2\}_{X\times\bar P}\big|_{Z_P}
\end{align*}
for all $G_v$-invariant local holomorphic functions $f,g$ on $Z_P$ and all local holomorphic extensions $F_1,F_2$ of $f,g$ to $X\times P$.
\item If $P=N^0$ is a decoration, with $J$ the inclusion, then $(x,\zeta)\mapsto x$ induces an isomorphism of holomorphic Poisson manifolds from $\cM_\theta(v,P)$ onto $\cM_\theta(v,N)$.
\item Let $(P',\pi_{P'},J')$ be another Hamiltonian decoration and $\varphi\colon P'\to P$ a $G_v$-equivariant holomorphic Poisson map with $J\circ\varphi=J'$. Then $\id\times\varphi$ induces a holomorphic Poisson map $\bar\varphi\colon\cM_\theta(v,P')\to\cM_\theta(v,P)$. If $\varphi$ is a covering map, then so is $\bar\varphi$. If $\varphi$ is the inclusion of a $G_v$-invariant embedded Poisson submanifold, then $\bar\varphi$ is the inclusion of an embedded Poisson submanifold.
\end{enumerate}
\end{proposition}

\begin{proof}
The map $\mu-J$ on $X^{\theta\text{-s}}\times P$ is a submersion and a moment map for the diagonal action on $X^{\theta\text{-s}}\times\bar P$. Its zero set $Z_P$ is invariant, with free and proper $PG_v$-action inherited from the first factor. The dimension formula follows from \eqref{YAMeDp5c}. For an extension $F$ of an invariant function on $Z_P$, $d\langle\mu-J,\eta\rangle(X_F)=-dF(\eta_{X\times P})=0$ on $Z_P$. Hence $X_F$ is tangent to $Z_P$, and the bracket descends independently of extensions, as in Theorem \ref{YAMtBq2y}. This proves (1).

For (2), $Z_P$ is the graph of $\mu|_{Z^\circ}$, and extensions pulled back from $X$ identify the two brackets. For (3), $\id\times\varphi$ is equivariant and Poisson, so the bracket formula gives the induced Poisson map. The map $Z_{P'}\to Z_P$ is the pullback of $\varphi$ along the second projection. If $\varphi$ is a covering, lift a local section of $Z_P\to Z_P/PG_v$ over a contractible open set to its sheets and extend equivariantly by $PG_v$. These sheets descend to disjoint open sheets of $\bar\varphi$. If $\varphi$ is an embedding, the pullback is an invariant embedded submanifold (the second projection is a submersion), and local principal-bundle charts show that the quotient is embedded.
\end{proof}

Part (3) applied to inclusions shows that $\cM_\theta(v,N)$ is an embedded Poisson submanifold of $\cM_\theta(v,N')$ when $N^0\subset N'^0$. In particular, every decorated quiver variety is a Poisson submanifold of $\cM_\theta(v,\g_v^0)=X^{\theta\text{-s}}/PG_v$, and a union of its symplectic leaves.

Up to a finite covering, a semisimple vertex can be replaced by a leg of scalar vertices. The construction is a family version of the leg construction that Crawley-Boevey used for the additive Deligne--Simpson problem at fixed eigenvalues \cite[\S3]{CrawleyBoevey2003}, with the opposite sign convention for the levels of the leg. It reduces semisimple decorations to central ones.

Fix a vertex $j\in Q_0$ with $v_j=n\geq2$, and a composition $\mathbf m=(m_1,\dots,m_s)$ of $n$ with $s\geq2$. Put
\begin{align*}
r_0=n,\qquad r_k=m_{k+1}+\dots+m_s\quad(1\leq k\leq s-1),\qquad r_s=0,
\end{align*}
so that $m_k=r_{k-1}-r_k$. Let $Q'$ be the quiver obtained from $Q$ by adding vertices $[1],\dots,[s-1]$ and arrows $b_k\colon[k]\to[k-1]$ for $k=1,\dots,s-1$, where $[0]=j$. Let $v'=(v,r_1,\dots,r_{s-1})$ and $H=\prod_{k=1}^{s-1}\GL_{r_k}$, so that $G_{v'}=G_v\times H$ and $\Rep(\bar Q',v')=X\times R$, where $R$ is the space of leg data $w=(b_k,b_k^*)_k$. By \eqref{YAMeMq1y}, the moment map $\mu'$ of $Q'$ is
\begin{align*}
\mu'_i=\mu_i\quad(i\neq j),\qquad\mu'_j=\mu_j+b_1b_1^*,\qquad\mu'_{[k]}=b_{k+1}b_{k+1}^*-b_k^*b_k\quad(1\leq k\leq s-1),
\end{align*}
with $b_s=0$.

\begin{center}
\begin{tikzpicture}
\begin{scope}
\draw[black!35,line width=0.4pt,fill=black!3] (-1.0,0) ellipse (0.9 and 0.7);
\node[qlab] at (-1.35,0.32) {$Q$};
\node[qd=intr] (p) at (-0.85,-0.12) {};
\node[qd=mtstab] (j) at (0.9,0) {};
\node[qn=mtstab,above=3pt] at (j) {$n$};
\node[qlab,below=3pt] at (j) {$j$};
\draw[mid] (p) to[bend left=20] (j);
\draw[mid] (j) to[bend left=20] (p);
\node[font=\small] at (-0.1,-1.25) {$N_j=D_{\mathbf m}$};
\end{scope}
\begin{scope}[xshift=4.6cm]
\draw[black!35,line width=0.4pt,fill=black!3] (-1.0,0) ellipse (0.9 and 0.7);
\node[qlab] at (-1.35,0.32) {$Q$};
\node[qd=intr] (p) at (-0.85,-0.12) {};
\node[qd=mtone] (j) at (0.9,0) {};
\node[qd=mtone] (l1) at (2.5,0) {};
\node[qd=mtone] (l2) at (4.1,0) {};
\node[qd=mtone] (ls) at (5.8,0) {};
\node[qn=mtone,above=3pt] at (j) {$n$};
\node[qn=mtone,above=3pt] at (l1) {$r_1$};
\node[qn=mtone,above=3pt] at (l2) {$r_2$};
\node[qn=mtone,above=3pt] at (ls) {$r_{s-1}$};
\node[qlab,below=3pt] at (j) {$j$};
\node[qlab,below=3pt] at (l1) {$[1]$};
\node[qlab,below=3pt] at (l2) {$[2]$};
\node[qlab,below=3pt] at (ls) {$[s-1]$};
\draw[mid] (p) to[bend left=20] (j);
\draw[mid] (j) to[bend left=20] (p);
\draw[mid] (l1) to[bend left=22] node[below,font=\scriptsize]{$b_1$} (j);
\draw[mid] (j) to[bend left=22] node[above,font=\scriptsize]{$b_1^*$} (l1);
\draw[mid] (l2) to[bend left=22] node[below,font=\scriptsize]{$b_2$} (l1);
\draw[mid] (l1) to[bend left=22] node[above,font=\scriptsize]{$b_2^*$} (l2);
\draw[black!55,line width=0.6pt,densely dotted] (4.35,0) -- (5.55,0);
\node[font=\small] at (2.4,-1.25) {$N'_j=\CC\id_n$, $N'_{[k]}=\CC\id_{r_k}$};
\end{scope}
\end{tikzpicture}
\end{center}

Let $(N_i)_{i\neq j}$ be $\GL_{v_i}$-invariant embedded complex submanifolds, and consider the two decorations
\begin{align*}
N=\big((N_i)_{i\neq j},\ N_j=D_{\mathbf m}\big),\qquad N'=\big((N_i)_{i\neq j},\ N'_j=\CC\id_n,\ N'_{[k]}=\CC\id_{r_k}\big).
\end{align*}
Both are decorations by the first case of \S\ref{YAMsDc2y}. On $N'^0$, the components at $j$ and at the leg vertices are scalars $\lambda_j\id_n$ and $\lambda_{[k]}\id_{r_k}$. Let $N'^0_U\subset N'^0$ be the $G_{v'}$-invariant open subset where
\begin{align*}
\lambda_{[k]}+\lambda_{[k+1]}+\dots+\lambda_{[l]}\neq0\qquad\text{for }1\leq k\leq l\leq s-1.
\end{align*}
It is again a decoration, which we denote by $N'_U$.

A \defn{labelling} of $A\in D_{\mathbf m}$ is a tuple $\xi\in\CC^s$ of pairwise distinct numbers with $\dim\ker(A-\xi_k)=m_k$ for every $k$. The labellings of $A$ form a torsor under the group
\begin{align*}
S_{\mathbf m}=\{\sigma\in S_s:m_{\sigma(k)}=m_k\text{ for all }k\},
\end{align*}
acting by $(\sigma\xi)_k=\xi_{\sigma^{-1}(k)}$. Finally, let $\theta\in\Z^{Q_0}$ with $\theta\cdot v=0$, and $\theta'=(\theta,0,\dots,0)\in\Z^{Q'_0}$, so that $\theta'\cdot v'=0$.

\begin{proposition}\label{YAMpUf3w}
In this setting, every point $(x,w)\in\mu'^{-1}(N'^0_U)$ has $b_k$ injective and $b_k^*$ surjective for all $k$, and $\mu_j(x)$ lies in $D_{\mathbf m}$ with the labelling
\begin{align}\label{YAMeUf4x}
\xi_1=\lambda_j,\qquad\xi_{l+1}=\lambda_j+\lambda_{[1]}+\dots+\lambda_{[l]}\quad(1\leq l\leq s-1).
\end{align}
The map $[(x,w)]\mapsto[x]$ is a holomorphic Poisson principal $S_{\mathbf m}$-covering
\begin{align*}
\cM_{\theta'}(v',N'_U)\too\cM_\theta(v,N).
\end{align*}
Let $\cO'\subset N'^0_U$ be the product of orbits $\cO_i\subset N_i$, for $i\neq j$, and of the scalars $\lambda_j\id_n$ and $\lambda_{[k]}\id_{r_k}$, and let $\cO$ be the product of the orbits $\cO_i$ and of the orbit of $\operatorname{diag}(\xi_1\id_{m_1},\dots,\xi_s\id_{m_s})$, with $\xi$ given by \eqref{YAMeUf4x}. Then the covering maps $\mu'^{-1}(\cO')^{\theta'\text{-s}}/PG_{v'}$ biholomorphically onto $\mu^{-1}(\cO)^{\theta\text{-s}}/PG_v$, and it maps every symplectic leaf symplectomorphically onto a symplectic leaf. In particular, it is an isomorphism of holomorphic Poisson manifolds if the multiplicities $m_1,\dots,m_s$ are pairwise distinct.
\end{proposition}

Inverting \eqref{YAMeUf4x} gives $\lambda_j=\xi_1$ and $\lambda_{[k]}=\xi_{k+1}-\xi_k$. In other words, the central levels of the leg are the differences of consecutive eigenvalues. The open condition defining $N'^0_U$ says that the eigenvalues are pairwise distinct.

\begin{proof}
Write $\lambda_k=\lambda_{[k]}$. The moment equations are
\begin{align*}
b_k^*b_k=b_{k+1}b_{k+1}^*-\lambda_k\id_{r_k},\qquad \mu_j(x)=\lambda_j\id_n-b_1b_1^*.
\end{align*}
Descending induction from $k=s-1$ shows that $b_k^*b_k$ is diagonalizable with eigenvalues $-\sum_{h=k}^l\lambda_h$ of multiplicity $m_{l+1}$ ($k\le l\le s-1$). Indeed, these eigenvalues are nonzero, so $b_k$ is injective, $b_k^*$ is surjective and $b_kb_k^*$ is conjugate to $b_k^*b_k\oplus0_{m_k}$. This proves the induction and, at $k=1$, gives \eqref{YAMeUf4x}.

Conversely, for a labelled $A\in D_{\mathbf m}$, put $B_0=\xi_1\id_n-A$. Recursively choose an isomorphism $b_k\colon\CC^{r_k}\to\im B_{k-1}$, put $b_k^*=b_k^{-1}B_{k-1}$ and set
\begin{align*}
B_k=b_k^*b_k+(\xi_{k+1}-\xi_k)\id_{r_k}.
\end{align*}
Inductively, $B_k$ is diagonalizable with eigenvalues $\xi_{k+1}-\xi_l$ with multiplicity $m_l$ ($l\ge k+1$), so $\rk B_k=r_{k+1}$ and $B_{s-1}=0$. This constructs all leg data satisfying the moment equations. The choices of bases of the images form a single free $H$-orbit, since each $b_k$ is injective and $b_k^*$ is uniquely determined by $b_k$ and $B_{k-1}$.

A subrepresentation $(S,T)$ of $(x,w)$ has $\theta'$-weight $\theta\cdot\dim S$. Injectivity of the $b_k$ and surjectivity of the $b_k^*$ imply that $S=0$ forces $T=0$, and $S=x$ forces $T$ to be full. Conversely, any subrepresentation $S$ of $x$ extends by $T_0=S_j$, $T_k=b_k^*(T_{k-1})$: the inclusions $b_k(T_k)\subset T_{k-1}$ follow inductively from $b_1b_1^*=\lambda_j-\mu_j(x)$ and the leg moment equations. It follows that $\theta'$-stability is equivalent to $\theta$-stability.

The space $\widetilde D_{\mathbf m}$ of labelled matrices is a holomorphic $S_{\mathbf m}$-covering of $D_{\mathbf m}$ by the local eigenvalue charts of \S\ref{YAMsDc2y}. Its pullback $\widetilde N\to N^0$ is a Hamiltonian decoration with the pulled-back Poisson structure. Proposition \ref{YAMpGd5r} gives a Poisson covering $\cM_\theta(v,\widetilde N)\to\cM_\theta(v,N)$, principal under $S_{\mathbf m}$ since the action on labellings is free and transitive and $G_v$ preserves each labelling.

The map $Z'^\circ=\mu'^{-1}(N'^0_U)^{\theta'\text{-s}}\to Z_{\widetilde N}$, $(x,w)\mapsto(x,\xi)$, is holomorphic and $G_v$-equivariant, with fibres the $H$-orbits by the preceding construction. Writing $\Delta'$ for the diagonal scalars of $G_{v'}$, the image of $H$ in $PG_{v'}$ is closed (its inverse image is $H\Delta'$), so its action is free and proper. Local holomorphic frames of the constant-rank images $\im B_k$ give local sections of this map by the recursive construction. Thus $Z'^\circ/H\cong Z_{\widetilde N}$ biholomorphically. Taking the remaining quotient identifies $\cM_{\theta'}(v',N'_U)$ with $\cM_\theta(v,\widetilde N)$.

The covering is Poisson by the bracket formula of Theorem \ref{YAMtBq2y}: extensions pulled back from $X$ have the same bracket on $X\times R$ as on $X$. Fixing $\cO'$ fixes the labelling $\xi$, so the restriction to the indicated orbit reductions is bijective and a local biholomorphism, hence biholomorphic. The leaf statement follows from Theorem \ref{YAMtBq2y}.
\end{proof}

If $v_i>0$ for every $i\in Q_0$ and every $N_i$, $i\neq j$, is a connected embedded submanifold of $\CC\id_{v_i}$, then $N'_U$ is a central decoration of $Q'$. Here Proposition \ref{YAMpUf3w} presents $\cM_\theta(v,N)$ as the quotient of the central family $\cM_{\theta'}(v',N'_U)$ by the free action of $S_{\mathbf m}$. Since the construction only changes the quiver near the chosen vertex, it can be applied at several semisimple vertices in turn.

\subsection{Universal deformations of Kleinian singularities}\label{YAMsMk1e}

Let $\Gamma\subset\SL_2(\CC)$ be a nontrivial finite subgroup, and let $Q$, $\delta$, $r=|Q_0|-1$ and $\h=\fL_\delta$ be as in \S\ref{YAMsMc6t}. We take every vertex to be a scalar vertex, with $N_i=\CC\id_{\delta_i}$. On scalars, the condition $\sum_i\tr\xi_i=0$ defining $\g_\delta^0$ reads $\sum_i\delta_i\lambda_i=0$. Hence the decoration is
\begin{align*}
N^0=\{(\lambda_i\id_{\delta_i})_{i\in Q_0}:\lambda\in\h\},
\end{align*}
and we identify $N^0$ with $\h$. Every point of $N^0$ is fixed by $G_\delta$. For $\theta\in\Z^{Q_0}$ generic for $\delta$, we write
\begin{align*}
\cM_\theta=\cM_\theta(\h),\qquad\bar\mu\colon\cM_\theta\too\h,
\end{align*}
where $\bar\mu$ is induced by the moment map.

\begin{center}
\begin{tikzpicture}[e/.style={mid}]
\begin{scope}
\node[qd=mtone] (a0) at (0,1.9) {};
\node[qd=mtone] (a1) at (1.9,1.9) {};
\node[qd=mtone] (a2) at (1.9,0) {};
\node[qd=mtone] (a3) at (0,0) {};
\node[qn=mtone,above=3pt] at (a0) {$1$};
\node[qn=mtone,above=3pt] at (a1) {$1$};
\node[qn=mtone,below=3pt] at (a2) {$1$};
\node[qn=mtone,below=3pt] at (a3) {$1$};
\node[qlab,left=3pt] at (a0) {$0$};
\node[qlab,right=3pt] at (a1) {$1$};
\node[qlab,right=3pt] at (a2) {$2$};
\node[qlab,left=3pt] at (a3) {$3$};
\foreach \u/\w in {a0/a1,a1/a2,a2/a3,a3/a0}{\draw[e] (\u) to[bend left=20] (\w); \draw[e] (\w) to[bend left=20] (\u);}
\node[font=\small] at (0.95,-1.05) {$\widetilde A_3$, $\Gamma=\Z/4$};
\end{scope}
\begin{scope}[shift={(5.2,0.95)}]
\node[qd=mtone] (r) at (0,0) {};
\node[qd=mtone] (e) at (-1.45,1.15) {};
\node[qd=mtone] (x1) at (1.45,1.15) {};
\node[qd=mtone] (x2) at (-1.45,-1.15) {};
\node[qd=mtone] (x3) at (1.45,-1.15) {};
\node[qn=mtone,above=3pt] at (r) {$2$};
\node[qlab,below=3pt] at (r) {$\star$};
\node[qn=mtone,above=3pt] at (e) {$1$};
\node[qn=mtone,above=3pt] at (x1) {$1$};
\node[qn=mtone,below=3pt] at (x2) {$1$};
\node[qn=mtone,below=3pt] at (x3) {$1$};
\node[qlab,left=3pt] at (e) {$0$};
\node[qlab,right=3pt] at (x1) {$1$};
\node[qlab,left=3pt] at (x2) {$2$};
\node[qlab,right=3pt] at (x3) {$3$};
\foreach \u in {e,x1,x2,x3}{\draw[e] (r) to[bend left=20] (\u); \draw[e] (\u) to[bend left=20] (r);}
\node[font=\small] at (0,-2.0) {$\widetilde D_4$, $\Gamma$ quaternion};
\end{scope}
\begin{scope}[shift={(10.7,0.75)}]
\node[qd=mtone] (c) at (0,0) {};
\node[qd=mtone] (m1) at (90:1.5) {};
\node[qd=mtone] (m2) at (210:1.5) {};
\node[qd=mtone] (m3) at (330:1.5) {};
\node[qd=mtone] (o1) at (90:3.0) {};
\node[qd=mtone] (o2) at (210:3.0) {};
\node[qd=mtone] (o3) at (330:3.0) {};
\node[qn=mtone,below=3pt] at (c) {$3$};
\node[qn=mtone,left=3pt] at (m1) {$2$};
\node[qn=mtone,left=3pt] at (o1) {$1$};
\node[qn=mtone,above=3pt] at (m2) {$2$};
\node[qn=mtone,above=3pt] at (o2) {$1$};
\node[qn=mtone,above=3pt] at (m3) {$2$};
\node[qn=mtone,above=3pt] at (o3) {$1$};
\node[qlab,right=3pt] at (m1) {$1$};
\node[qlab,right=3pt] at (o1) {$0$};
\node[qlab,below=3pt] at (m2) {$2$};
\node[qlab,below=3pt] at (o2) {$3$};
\node[qlab,below=3pt] at (m3) {$4$};
\node[qlab,below=3pt] at (o3) {$5$};
\node[qlab] at ($(c)+(150:0.42)$) {$6$};
\foreach \u/\w in {c/m1,c/m2,c/m3,m1/o1,m2/o2,m3/o3}{\draw[e] (\u) to[bend left=20] (\w); \draw[e] (\w) to[bend left=20] (\u);}
\node[font=\small] at (0,-2.2) {$\widetilde E_6$, $\Gamma$ binary tetrahedral};
\end{scope}
\end{tikzpicture}
\end{center}

\begin{proposition}\label{YAMtCq3z}
Let $\theta$ be generic. Then $\cM_\theta$ is a holomorphic Poisson manifold of complex dimension $r+2$. The level map $\bar\mu\colon\cM_\theta\to\h$ is a surjective holomorphic submersion whose fibres are the symplectic leaves of $\cM_\theta$. The fibre over $\lambda\in\h$ is the quiver variety $\cM_{\theta,\lambda}$, which underlies an ALE space, and the fibre over $0$ is the minimal resolution of $\CC^2/\Gamma$.
\end{proposition}

\begin{proof}
By \S\ref{YAMsMc6t}, all fibres $\cM_{\theta,\lambda}$ are nonempty connected ALE surfaces and the zero fibre is the minimal resolution. The assertion now follows from Theorem \ref{YAMtBq2y}, $p(\delta)=1$, and the submersion property of $\mu$ on the stable locus.
\end{proof}

Being a submersion, $\bar\mu$ is flat, and $\bar\mu\colon\cM_\theta\to\h$ is therefore a Poisson deformation of $\cM_{\theta,0}$ over $(\h,0)$ in the sense of \cite{Namikawa2008,Namikawa2011}.

\begin{proposition}[Universal deformation]\label{YAMvFourUniversal}
For $\theta$ generic for $\delta$, the level map $\bar\mu\colon\cM_\theta\to\h$ realizes the universal Poisson deformation of $\cM_{\theta,0}$, with the base identified linearly with $H^2(\cM_{\theta,0};\CC)$ by the Kirwan map.
\end{proposition}

\begin{proof}
We check the hypotheses of \cite[Examples 2.2 and 2.9]{BradenProudfootWebster2016}, where the universal Poisson deformation is that of \cite[Proposition 2.7]{BradenProudfootWebster2016}. If $g\in G_\delta$ acts trivially on $\Rep(Q,\delta)$, then $g_{h(a)}\,a\,g_{t(a)}^{-1}=a$ for every arrow $a$ and every matrix $a$, so $g_{h(a)}$ and $g_{t(a)}$ are the same scalar. Since $Q$ is connected, $PG_\delta$ acts faithfully on $\Rep(Q,\delta)$. Since $\theta$ is generic, every $\theta$-semistable representation of $\bar Q$ is stable, and $PG_\delta$ acts freely on these representations (\S\ref{YAMsKs3j}). The dilations \eqref{YAMeDl3k} make $\cM_{\theta,0}\to\CC^2/\Gamma$ a conical symplectic resolution of the normal affine variety $\CC^2/\Gamma$. Finally, $\kappa\otimes\CC\colon\h\to H^2(\cM_{\theta,0};\CC)$ is an isomorphism by \S\ref{YAMsRh8e}. Universality follows.
\end{proof}

For cyclic groups, the quiver varieties are hypertoric \cite{HauselSturmfels2002}, and the Poisson algebra of the family has an explicit presentation. Let $\Gamma=\Z/(r+1)$. Its McKay quiver is the double of the cyclic quiver $Q$ with vertices $0,\dots,r$ and arrows $a_k\colon k\to k+1$, with indices modulo $r+1$, and $\delta=(1,\dots,1)$. We keep this cyclic orientation, in which $a_r$ ends at $0$. It differs from the orientation of \S\ref{YAMsMc6t} by the replacement of $(a_r,a_r^*)$ by $(a_r^*,-a_r)$, which preserves $\Omega$, $\mu$, the action of $G_\delta$ and the subrepresentations. The results of \S\ref{YAMsMc6t} therefore apply. All the maps are scalars, so $\Rep(\bar Q,\delta)=\CC^{2(r+1)}$ and $\Omega=\sum_kda_k\wedge da_k^*$. We write
\begin{align*}
u_k=a_ka_k^*,\qquad x=a_0a_1\cdots a_r,\qquad y=a_0^*a_1^*\cdots a_r^*,\qquad z=u_0.
\end{align*}
The group $G_\delta=(\CC^\times)^{r+1}$ acts on $a_k$ by $g_{k+1}g_k^{-1}$. Hence the map $g\mapsto(g_{k+1}g_k^{-1})_k$ identifies $PG_\delta$ with the subtorus $\{h\in(\CC^\times)^{r+1}:\prod_kh_k=1\}$ of dimension $r$. Since $G_\delta$ is abelian, $N^0=\g_\delta^0=\h$. In particular, every representation lies in $\mu^{-1}(N^0)$, and the levels are functions on $\Rep(\bar Q,\delta)$.

By \eqref{YAMeMq1y}, the level at the vertex $k$ is $\lambda_k=u_{k-1}-u_k$, with indices modulo $r+1$. For $\lambda\in\h$, let $s_k(\lambda)=\lambda_1+\dots+\lambda_k$, with $s_0=0$, and
\begin{align*}
P_\lambda(z)=\prod_{k=0}^r\big(z-s_k(\lambda)\big).
\end{align*}
On $\mu^{-1}(\lambda)$, we then have $u_k=z-s_k(\lambda)$ for every $k$, so $xy=P_\lambda(z)$.

\begin{center}
\begin{tikzpicture}
\foreach \k/\ang/\lab in {0/90/0,1/30/1,2/-30/2,3/-90/3,5/150/r}{
  \node[qd=mtone] (c\k) at (\ang:1.9) {};
}
\node[qd=mtone] (c4) at (-150:1.9) {};
\foreach \k/\ang/\lab in {0/90/0,1/30/1,2/-30/2,3/-90/3,4/-150/{r-1},5/150/r}{
  \node[qn=mtone] at (\ang:2.42) {$1$};
}
\foreach \ang/\lab in {90/0,30/1,-30/2,-90/3,150/r}{
  \node[qlab] at (\ang:1.3) {$\lab$};
}
\node[qlab] at ($(-150:1.3)+(0.15,0.02)$) {$r-1$};
\foreach \u/\w/\lab in {c0/c1/a_0,c1/c2/a_1,c2/c3/a_2,c4/c5/a_{r-1},c5/c0/a_r}{
  \draw[mid] (\u) to[bend left=20] node[font=\scriptsize,auto]{$\lab$} (\w);
  \draw[mid] (\w) to[bend left=20] (\u);
}
\draw[black!55,line width=0.6pt,densely dotted] (c3) to[bend left=20] (c4);
\end{tikzpicture}
\end{center}

\begin{proposition}\label{YAMpCy6k}
For $\Gamma=\Z/(r+1)$ and the central decoration, the Poisson algebra of Proposition \ref{YAMpAl3m} is
\begin{align*}
\CC[\mu^{-1}(N^0)]^{G_\delta}=\CC[x,y,z,\lambda_1,\dots,\lambda_r]/\big(xy-P_\lambda(z)\big),
\end{align*}
with the brackets
\begin{align}\label{YAMeCy7m}
\{z,x\}=-x,\qquad\{z,y\}=y,\qquad\{x,y\}=\frac{\partial P_\lambda}{\partial z}(z),
\end{align}
and the functions $\lambda_1,\dots,\lambda_r$ are Casimir functions. For each $\lambda\in\h$, the fibre of its spectrum over $\lambda$ is the surface $xy=P_\lambda(z)$ in $\CC^3$. It is smooth if and only if the numbers $s_0(\lambda),\dots,s_r(\lambda)$ are pairwise distinct, i.e. if and only if $\lambda\cdot\alpha\neq0$ for every positive root $\alpha$ of type $A_r$. The quotient map $\cM_\theta\to\operatorname{Spec}\CC[\mu^{-1}(N^0)]^{G_\delta}$ is a Poisson morphism.
\end{proposition}

\begin{proof}
On the monomial $\prod_ka_k^{d_k}(a_k^*)^{e_k}$, the torus $G_\delta$ acts through the character $g\mapsto\prod_k(g_{k+1}g_k^{-1})^{d_k-e_k}$, which is trivial if and only if $d_k-e_k$ does not depend on $k$. Such a monomial is a product of a power of $x$ or of $y$ and of a monomial in the $u_k$. Thus the invariant ring is generated by $x$, $y$ and $u_0,\dots,u_r$, which satisfy $xy=\prod_ku_k$. We claim that this is the only relation. The polynomial $xy-\prod_ku_k$ is irreducible, since it has degree one in $x$ and its coefficients $y$ and $\prod_ku_k$ have no common factor. It follows that $\CC[x,y,u_0,\dots,u_r]/(xy-\prod_ku_k)$ is a domain of dimension $r+2$, and it surjects onto the invariant ring, which is a domain. The points with all coordinates nonzero have closed $PG_\delta$-orbits, because the weights of the nonzero coordinates are opposite in pairs, and $PG_\delta$ acts freely on them. Hence the invariant ring has dimension $2(r+1)-r=r+2$, and the kernel of the surjection is a prime ideal of height zero in a domain, hence zero. Since $u_k=z-s_k(\lambda)$, we can replace $u_1,\dots,u_r$ by $\lambda_1,\dots,\lambda_r$ as generators, and the relation becomes $xy=P_\lambda(z)$. Since $\mu^{-1}(N^0)=\Rep(\bar Q,\delta)$, this gives the presentation.

The coordinates satisfy $\{a_k,a_k^*\}=1$, and all other brackets of coordinates vanish (\S\ref{YAMsTr5d}). It follows that $\{u_k,a_k\}=-a_k$, $\{u_k,a_k^*\}=a_k^*$, and $u_k$ commutes with the other coordinates. Hence $\{u_k,x\}=-x$ and $\{u_k,y\}=y$ for every $k$. This yields $\{z,x\}=-x$ and $\{z,y\}=y$. The function $\lambda_k=u_{k-1}-u_k$ commutes with $x$, $y$ and every $u_l$, so it is a Casimir function. Finally,
\begin{align*}
\{x,y\}=\sum_{k=0}^r\prod_{l\neq k}a_la_l^*\,\{a_k,a_k^*\}=\sum_{k=0}^r\prod_{l\neq k}\big(z-s_l(\lambda)\big)=\frac{\partial P_\lambda}{\partial z}(z).
\end{align*}
The surface $xy=P_\lambda(z)$ is singular exactly at the points with $x=y=0$ and $P_\lambda(z)=\frac{\partial P_\lambda}{\partial z}(z)=0$. Hence it is smooth if and only if $P_\lambda$ has simple roots. For $0\le k<l\le r$, the difference $s_l(\lambda)-s_k(\lambda)=\lambda_{k+1}+\dots+\lambda_l$ is the pairing of $\lambda$ with the positive root $e_{k+1}+\dots+e_l$ of type $A_r$, and every positive root is of this form. The quotient map is Poisson because both brackets are restrictions of the bracket of $\Rep(\bar Q,\delta)$, by Theorem \ref{YAMtBq2y} and Proposition \ref{YAMpAl3m}.
\end{proof}

At $\lambda=0$, the fibre of the spectrum is the singularity $xy=z^{r+1}$, and $\cM_{\theta,0}$ is its minimal resolution.

\subsection{Calogero--Moser spaces}\label{YAMsCm2f}

The Calogero--Moser spaces appear as symplectic leaves of two decorated quivers, the framed Jordan quiver and the Jordan quiver alone.

\begin{center}
\begin{tikzpicture}
\begin{scope}
\node[qd=mtone] (o) at (0,0) {};
\node[qd=mttwo] (f) at (2.8,0) {};
\node[qn=mtone] at ($(o)+(-0.42,0.12)$) {$n$};
\node[qn=mttwo,right=3pt] at (f) {$1$};
\node[qlab] at ($(o)+(-0.42,-0.32)$) {$0$};
\node[qlab,below=3pt] at (f) {$\infty$};
\draw[mid] (o) .. controls +(130:1.6) and +(50:1.6) .. node[above=2pt,font=\scriptsize]{$B$} (o);
\draw[mid] (o) .. controls +(310:1.6) and +(230:1.6) .. node[below=2pt,font=\scriptsize]{$B^*$} (o);
\draw[mid] (f) to[bend left=22] node[below,font=\scriptsize]{$i$} (o);
\draw[mid] (o) to[bend left=22] node[above,font=\scriptsize]{$j$} (f);
\node[font=\small] at (1.4,-1.75) {framed Jordan quiver};
\end{scope}
\begin{scope}[shift={(6.8,0)}]
\node[qd=mtstab] (o) at (0,0) {};
\node[qn=mtstab] at ($(o)+(-0.42,0.12)$) {$n$};
\node[qlab] at ($(o)+(0.42,0.12)$) {$0$};
\draw[mid] (o) .. controls +(130:1.6) and +(50:1.6) .. node[above=2pt,font=\scriptsize]{$B$} (o);
\draw[mid] (o) .. controls +(310:1.6) and +(230:1.6) .. node[below=2pt,font=\scriptsize]{$B^*$} (o);
\node[font=\small] at (0,-1.75) {Kazhdan--Kostant--Sternberg};
\end{scope}
\end{tikzpicture}
\end{center}

The Calogero--Moser space is
\begin{align*}
\mathrm{CM}_n=\big\{(B,B')\in\gl_n^2:\rk([B,B']+\id_n)=1\big\}/\GL_n,
\end{align*}
a smooth connected affine variety of dimension $2n$ \cite[\S1]{Wilson1998}. We write $(B,B')$ for the points of $\mathrm{CM}_n$, to distinguish them from representations $(B,B^*)$ of the Jordan quiver at other levels.

The framed Jordan quiver has a vertex $0$ with one loop and a vertex $\infty$ with one arrow $\infty\to0$, and we take $v=(n,1)$. We write $B$ and $B^*$ for the matrices of the loop and of its dual, and $i\colon\CC\to\CC^n$, $j\colon\CC^n\to\CC$ for the arrow from $\infty$ and its dual. By \eqref{YAMeMq1y},
\begin{align*}
\mu_0=[B,B^*]+ij,\qquad\mu_\infty=-ji,
\end{align*}
and $q(v)=1-n$, so $p(v)=n$. We make $0$ a scalar vertex and $\infty$ a free vertex. Intersecting with $\g_v^0$ gives
\begin{align*}
N^0=\{(\lambda\id_n,-n\lambda):\lambda\in\CC\}\cong\CC.
\end{align*}

\begin{proposition}\label{YAMpAd5h}
Let $\theta=(\theta_0,\theta_\infty)=(1,-n)$. Then $\cM_\theta(v,N)$ is a holomorphic Poisson manifold of dimension $2n+1$, with a surjective holomorphic submersion $\cM_\theta(v,N)\to\CC$ given by $\lambda$, whose fibres are its symplectic leaves. The fibre over $0$ is $\Hilb^n(\CC^2)$, and the fibre over $\lambda\neq0$ is biholomorphic to $\mathrm{CM}_n$. At a level $\lambda\neq0$, every representation in $\mu^{-1}(\lambda\id_n,-n\lambda)$ is simple.
\end{proposition}

\begin{proof}
For $\lambda\ne0$, the trace of $[B,B^*]+ij=\lambda\id_n$ on a subrepresentation with zero framing, or on the quotient by one with full framing, forces simplicity. Since $ji=n\lambda\ne0$, the map $(B,B^*,i,j)\mapsto(B,-\lambda^{-1}B^*)$ identifies the quotient with $\mathrm{CM}_n$: its inverse factors the rank-one matrix $\lambda([B,B']+\id_n)$ as $ij$, uniquely up to $\GL_1$. Local rank-one factorizations are holomorphic. At zero, the stable quotient is $\Hilb^n(\CC^2)$ by \cite[Proposition 2.8 and Theorem 1.9]{Nakajima1999}. The other assertions follow from Theorem \ref{YAMtBq2y} and connectedness \cite{Fogarty1968,Wilson1998}.
\end{proof}

We recover the classical deformation of $\Hilb^n(\CC^2)$ into the Calogero--Moser spaces \cite{Wilson1998,Nakajima1999}. The parameter $\theta=(1,-n)$ is nondegenerate in the sense of \cite[Definition 3.1]{McGertyNevins2018} and the framing is nonzero. The family is therefore a versal Poisson deformation of $\Hilb^n(\CC^2)$ by \cite[Corollary 1.7]{McGertyNevins2018}.

Without the framing vertex, the Calogero--Moser spaces appear through the construction of Kazhdan, Kostant and Sternberg \cite{KazhdanKostantSternberg1978}, with a semisimple decoration. Let $Q$ be the Jordan quiver, with one vertex $0$ and one loop, and let $v=n\ge2$. Then $\Rep(\bar Q,n)=\gl_n^2$, $\mu=[B,B^*]$ and $q(n)=0$, so $p(n)=1$. The only $\theta$ with $\theta\cdot v=0$ is $\theta=0$, so the stable representations are the simple ones.

For $c\neq0$, let $\cO_c\subset\fsl_n$ be the orbit of $\operatorname{diag}\big((n-1)c,-c,\dots,-c\big)$, and let
\begin{align*}
D=\bigcup_{c\neq0}\cO_c=D_{(1,n-1)}\cap\fsl_n.
\end{align*}
The equality holds because a traceless diagonalizable matrix with eigenvalues $a$ and $b$ of multiplicities $1$ and $n-1$ satisfies $a+(n-1)b=0$, and then $a\neq b$ if and only if $b\neq0$. Since $D_{(1,n-1)}+\CC\id_n=D_{(1,n-1)}$, the set $D$ is a decoration given vertex by vertex (\S\ref{YAMsDc2y}), of dimension $\dim D_{(1,n-1)}-1=2n-1$. A matrix $A\in\fsl_n$ lies in $\cO_c$ if and only if $A+c\id_n$ has rank one. For $n\ge3$, the number $c$ is a holomorphic function of $A\in D$, namely
\begin{align*}
c(A)=\frac{\tr A^3}{(n-2)\tr A^2},
\end{align*}
since $\tr A^2=n(n-1)c^2$ and $\tr A^3=n(n-1)(n-2)c^3$ on $\cO_c$. For $n=2$, the set $D$ is the open subset of $\fsl_2$ where $\det\neq0$, and $\cO_c=\cO_{-c}$.

\begin{proposition}\label{YAMpKk6r}
Let $\cM=\mu^{-1}(D)/\PGL_n$. Then $\PGL_n$ acts freely and properly on $\mu^{-1}(D)$, and $\cM$ is a holomorphic Poisson manifold of dimension $2n+1$ whose symplectic leaves are the spaces $\mu^{-1}(\cO_c)/\PGL_n\cong\mathrm{CM}_n$. For $n\ge3$, the map
\begin{align*}
\cM\too\mathrm{CM}_n\times\CC^\times,\qquad[(B,B^*)]\longmapsto\big([(B,c^{-1}B^*)],c\big),\qquad c=c([B,B^*]),
\end{align*}
is a biholomorphism, under which the Poisson structure of $\cM$ restricts to $c^{-1}\pi_{\mathrm{CM}_n}$ on $\mathrm{CM}_n\times\{c\}$, where $\pi_{\mathrm{CM}_n}$ is the Poisson structure of the leaf $\mu^{-1}(\cO_1)/\PGL_n=\mathrm{CM}_n$.
\end{proposition}

\begin{proof}
If $S$ is a common invariant subspace of $(B,B^*)$ with $[B,B^*]\in\cO_c$, the rank-one operator $M=[B,B^*]+c\id_n$ preserves $S$. Either $M|_S=0$ or $M$ induces zero on $\CC^n/S$. Taking traces gives $c\dim S=0$ or $c(n-\dim S)=0$, respectively. Hence $(B,B^*)$ is simple, and Theorem \ref{YAMtBq2y} gives the quotient and its dimension. The equivariant map $F_c(B,B')=(B,cB')$ identifies the orbit reductions at $1$ and $c$, with $F_c^*\Omega=c\Omega$. The bracket formula \eqref{YAMeBr1k} therefore gives the factor $c^{-1}$ in the leafwise bivector. For $n\ge3$, the holomorphic function $c$ gives the stated product trivialization, with inverse $([(B,B')],c)\mapsto[(B,cB')]$.
\end{proof}

For $n=2$, the function $c$ is not defined on $\cM$, but $c^2=\frac12\tr[B,B^*]^2$ is. The map
\begin{align*}
\mathrm{CM}_2\times\CC^\times\too\cM,\qquad([(B,B')],c)\longmapsto[(B,cB')],
\end{align*}
is a double covering. It identifies $\cM$ with the quotient of $\mathrm{CM}_2\times\CC^\times$ by the free involution $([(B,B')],c)\mapsto([(B,-B')],-c)$.

The functions $\tr B,\dots,\tr B^n$ Poisson commute on $\cM$ by \eqref{YAMeJx4f}. For $n\ge3$, $c$ is a Casimir function, and the leaves carry the rational Calogero--Moser system \cite{KazhdanKostantSternberg1978}, whose coupling constant is determined by $c$.

\begin{example}\label{YAMxKs3m}
For the Jordan quiver with $\mathbf m=(n-1,1)$, Proposition \ref{YAMpUf3w} adds a single vertex of dimension one, giving precisely the framed Jordan quiver. The leg levels are $(\lambda,-n\lambda)$, with $\lambda\ne0$. The eigenvalues are $\lambda$ and $-(n-1)\lambda$, hence $c=-\lambda$. By simplicity at nonzero levels (Proposition \ref{YAMpAd5h}), the stability parameters $(0,0)$ and $(1,-n)$ give the same quotient there. Forgetting $(i,j)$ thus gives a Poisson isomorphism from the punctured framed family onto the family of Proposition \ref{YAMpKk6r} for $n\ge3$, and the double covering above for $n=2$. The framed family adds the fibre $\Hilb^n(\CC^2)$ at zero.
\end{example}

\section{Periods, monodromy and integrability}\label{YAMsIt5a}

In this section, we prove Theorems \ref{YAMtGq8n} and \ref{YAMtEq5v}. We first compute the monodromy groups of a class of presymplectic quotients in terms of the Chern classes of principal bundles, and those of reductions along arbitrary invariant submanifolds in terms of the stabilizers. We then apply the first computation to central families, construct their symplectic groupoids and extend the integrability criterion to semisimple decorations.

\subsection{Monodromy of central reductions}\label{YAMsCr0a}

Throughout this subsection, $Z$ is a manifold with a closed $2$-form $\omega_Z$, and $H$ is a connected Lie group acting freely and properly on $Z$ and preserving $\omega_Z$, with quotient map $q\colon Z\to Z/H$. Let $\chi\colon H\to\mathbb T$ be a surjective homomorphism onto a connected abelian Lie group, with connected kernel $H_0$. Let $\mathfrak t$ be the Lie algebra of $\mathbb T$ and $\Lambda_{\mathfrak t}\subset\mathfrak t$ the kernel of its exponential map. Let $N\subset\mathfrak t^*$ be an embedded submanifold, let $\Psi\colon Z\to\mathfrak t^*$ be an $H$-invariant map with values in $N$ which is a submersion $Z\to N$, and assume that
\begin{align}\label{YAMeCr1a}
\iota_{x_Z}\omega_Z=d\langle\Psi,d\chi(x)\rangle\quad(x\in\mathfrak h),\qquad\ker(\omega_Z)_z\subset T_z(H\cdot z)\quad(z\in Z).
\end{align}
We call these data a \defn{central reduction}, since the moment map $x\mapsto\langle\Psi,d\chi(x)\rangle$ factors through the abelian quotient $\mathbb T$ of $H$. For $\lambda\in\Psi(Z)$, we write $Z_\lambda=\Psi^{-1}(\lambda)$, and $\bar\Psi\colon Z/H\to N$ for the submersion induced by $\Psi$. The second condition in \eqref{YAMeCr1a} cannot be omitted: for $Z=S^1\times\R^3$ with the form $d\theta\wedge ds$, the circle acting on $\theta$ and $\Psi=s$, the first condition holds, but the forms induced on the quotients $Z_\lambda/S^1\cong\R^2$ vanish.

\begin{lemma}\label{YAMlCr1b}
For every $\lambda\in\Psi(Z)$, the fibre $Z_\lambda$ is an $H$-invariant closed submanifold, and $Z_\lambda/H$ carries a unique symplectic form $\omega_\lambda$ with $q^*\omega_\lambda=\omega_Z|_{Z_\lambda}$.
\end{lemma}

\begin{proof}
Let $z\in Z_\lambda$ and $D=T_z(H\cdot z)$. Since $\chi$ is onto, $d\chi$ is onto, so the first condition in \eqref{YAMeCr1a} shows that a vector $u\in T_zZ$ is $\omega_Z$-orthogonal to $D$ if and only if $d\Psi_z(u)=0$. Thus
\begin{align*}
D^{\omega_Z}&=T_zZ_\lambda, & D&\subset D^{\omega_Z},\\
(D^{\omega_Z})^{\omega_Z}&=D+\ker(\omega_Z)_z=D,
\end{align*}
where the last equality uses the second condition in \eqref{YAMeCr1a}. Hence $\ker(\omega_Z|_{T_zZ_\lambda})=D$.

The group $H$ acts freely and properly on the closed invariant submanifold $Z_\lambda$, and $\omega_Z|_{Z_\lambda}$ is closed, $H$-invariant and has kernel the tangent spaces of the orbits. As $H$ is connected, it is basic, and it descends to a closed nondegenerate form $\omega_\lambda$ on $Z_\lambda/H$.
\end{proof}

The manifolds $Z_\lambda/H$ are the fibres of $\bar\Psi$. We say that a Poisson structure on $Z/H$ is \defn{adapted} if its symplectic leaves are the connected components of these fibres, with the forms $\omega_\lambda$ of Lemma \ref{YAMlCr1b}. An adapted Poisson structure is regular, and its corank is $\dim N$.

The quotient $P=Z/H_0\to Z/H$ is a principal $H/H_0\cong\mathbb T$-bundle. Its Chern classes are integrals of curvature, as follows.

\begin{lemma}\label{YAMlCh1i}
Let $P\to S$ be a principal $\mathbb T$-bundle with a connection, and let $F_P$ be its curvature, a closed $\mathfrak t$-valued $2$-form on $S$. For every smooth map $\sigma\colon S^2\to S$, the integral
\begin{align*}
c_P(\sigma)=\int_{S^2}\sigma^*F_P
\end{align*}
lies in $\Lambda_{\mathfrak t}$ and only depends on the homotopy class of $\sigma$ and on the isomorphism class of $P$. Up to a universal sign, it is the image of $\sigma$ under the boundary map $\pi_2(S)\to\pi_1(\mathbb T)=\Lambda_{\mathfrak t}$ of $P$. For a homomorphism $\phi\colon\mathbb T\to\mathbb T'$ of connected abelian Lie groups, the bundle $P\times_\phi\mathbb T'$ has Chern homomorphism $d\phi\circ c_P$.
\end{lemma}

\begin{proof}
The pullback $\sigma^*P$ is trivial over the two closed hemispheres. With respect to two trivializations, the connection forms are $\mathfrak t$-valued $1$-forms $\alpha_\pm$ with $d\alpha_\pm=\sigma^*F_P$, and $\alpha_+-\alpha_-=h^*\vartheta$ on the equator, where $h$ is the transition function and $\vartheta$ is the Maurer--Cartan form of $\mathbb T$. By the Stokes theorem, $c_P(\sigma)$ is, up to a universal sign, $\int_{S^1}h^*\vartheta$, which is the class of the loop $h$ in $\pi_1(\mathbb T)=\Lambda_{\mathfrak t}$, i.e. the image of $\sigma$ under the boundary map. Since $F_P$ is closed, the integral is a homotopy invariant, and it does not depend on the connection, because two curvatures differ by an exact form. A connection on $P$ induces one on $P\times_\phi\mathbb T'$ with curvature $d\phi\circ F_P$, which gives the last assertion.
\end{proof}

We call $c_P$ the \defn{Chern homomorphism} of $P$, viewed on $\pi_2(S,s)$. For a leaf $S$ of an adapted Poisson structure on $Z/H$, we write $c_S$ for the Chern homomorphism of the restriction of $Z/H_0$ to $S$. The following lemma is a version of the theorem of Duistermaat and Heckman \cite{DuistermaatHeckman1982}.

\begin{lemma}\label{YAMlDh2j}
There is a closed $2$-form $\beta$ on $Z/H$ such that, for every $\lambda\in\Psi(Z)$,
\begin{align*}
\omega_\lambda=\big(\beta-\langle\lambda,F\rangle\big)\big|_{Z_\lambda/H},
\end{align*}
where $F$ is the curvature of a connection on $Z/H_0\to Z/H$. If $\omega_Z=d\vartheta_Z$ for an $H$-invariant $1$-form $\vartheta_Z$ with $\vartheta_Z(x_Z)=-\langle\Psi,d\chi(x)\rangle$ for $x\in\mathfrak h$, then $\beta$ can be chosen exact.
\end{lemma}

\begin{proof}
Let $\Theta$ be a connection on the principal $H$-bundle $q$, i.e. an $\mathfrak h$-valued $1$-form with $\Theta(x_Z)=x$ and $g^*\Theta=\Ad_g\Theta$ for $g\in H$. Since $\mathbb T$ is abelian, $d\chi\circ\Ad_g=d\chi$, so the $\mathfrak t$-valued form $d\chi\circ\Theta$ is $H$-invariant and vanishes on the fundamental vector fields of $\ker d\chi$. It descends to a connection on $Z/H_0\to Z/H$, whose curvature $F$ satisfies $q^*F=d(d\chi\circ\Theta)$. The form
\begin{align*}
\tilde\omega=\omega_Z+d\langle\Psi,d\chi\circ\Theta\rangle
\end{align*}
is closed and $H$-invariant. For $x\in\mathfrak h$, the Cartan formula and \eqref{YAMeCr1a} give $\iota_{x_Z}\tilde\omega=d\langle\Psi,d\chi(x)\rangle-d\langle\Psi,d\chi(x)\rangle=0$. As $H$ is connected, $\tilde\omega=q^*\beta$ for a closed form $\beta$ on $Z/H$. On $Z_\lambda$, the map $\Psi$ is constant, so $\tilde\omega|_{Z_\lambda}=\omega_Z|_{Z_\lambda}+q^*\langle\lambda,F\rangle$, and Lemma \ref{YAMlCr1b} gives the formula. In the exact case, the $1$-form $\vartheta_Z+\langle\Psi,d\chi\circ\Theta\rangle$ is $H$-invariant and vanishes on the fundamental vector fields, so it is $q^*\gamma$ for a $1$-form $\gamma$, and $\beta=d\gamma$.
\end{proof}

Spheres in the leaves can be moved to nearby leaves.

\begin{lemma}\label{YAMlTr3c}
Let $f\colon M\to N$ be a submersion, let $\lambda\in N$, and let $K\subset f^{-1}(\lambda)$ be compact. Identify a neighbourhood of $\lambda$ with an open subset of a vector space by a chart. There are a neighbourhood $V$ of $\lambda$, a neighbourhood $U$ of $K$ and a smooth map $\Upsilon\colon V\times U\to M$ such that $\Upsilon(\lambda,\cdot)$ is the inclusion, each $\Upsilon(\lambda',\cdot)$ is homotopic to the inclusion, and $f(\Upsilon(\lambda',p))=f(p)+\lambda'-\lambda$.
\end{lemma}

\begin{proof}
Choose a subbundle of $TM$ complementary to $\ker df$ near $K$, and let $X_u$ be the horizontal lift of the constant vector field $u$ of the chart. It depends linearly on $u$. The domain of the flow of the family $(X_u)_u$ is open and contains $\{0\}\times[0,1]\times K$, so the time-one maps $\Upsilon(\lambda',\cdot)$ of $X_{\lambda'-\lambda}$ are defined on a neighbourhood of $K$ for $\lambda'$ near $\lambda$. The flows at times $t\in[0,1]$ give the homotopies, and $f$ intertwines the flow of $X_u$ with the translations by $tu$.
\end{proof}

We recall the obstructions of Crainic and Fernandes \cite{CrainicFernandes2003,CrainicFernandes2004}, see also \cite{CrainicFernandesMarcut2021}. By \cite[Theorem 2]{CrainicFernandes2004}, a Poisson manifold $(M,\pi)$ is integrable if and only if its cotangent Lie algebroid $T^*M$ integrates to a Lie groupoid. For $x\in M$ with leaf $S_x$, the monodromy group $\mathcal N_x$ is a subgroup of the conormal space $\nu_x^*=(T_xS_x)^\circ\subset T_x^*M$. Fix a metric on $T^*M$, and let $r_{\mathcal N}(x)$ be the distance from $0$ to $\mathcal N_x\setminus\{0\}$, with $r_{\mathcal N}(x)=\infty$ if $\mathcal N_x=0$. By \cite[Theorem 2 and Remark 5]{CrainicFernandes2004}, $M$ is integrable if and only if the groups $\mathcal N_x$ are locally uniformly discrete, i.e. $r_{\mathcal N}(x)>0$ and $\liminf_{y\to x}r_{\mathcal N}(y)>0$ for every $x\in M$. This condition does not depend on the metric.

For regular Poisson manifolds, the monodromy groups are variations of symplectic areas. Let $(M,\pi)$ be regular, with leafwise symplectic form $\omega_{\mathcal F}$. Let $\sigma\colon S^2\to S_x$ represent an element of $\pi_2(S_x,x)$, and let $\sigma_t\colon S^2\to M$ be a smooth deformation of $\sigma=\sigma_0$ such that each $\sigma_t$ takes values in one leaf. The base points $\sigma_t(*)$ define a transversal variation $\operatorname{var}_\nu(\sigma_t)\in\nu_x=T_xM/T_xS_x$, and the areas $\operatorname{area}(\sigma_t)=\int_{S^2}\sigma_t^*\omega_{\mathcal F}$ depend smoothly on $t$. There is a unique $\operatorname{area}'(\sigma)\in\nu_x^*$ such that
\begin{align*}
\big\langle\operatorname{area}'(\sigma),\operatorname{var}_\nu(\sigma_t)\big\rangle=\frac{d}{dt}\Big|_{t=0}\operatorname{area}(\sigma_t)
\end{align*}
for all such deformations, and $\mathcal N_x=\{\operatorname{area}'(\sigma):\sigma\in\pi_2(S_x,x)\}$ by \cite[Proposition 5]{CrainicFernandes2004}. Since $\mathcal N_x$ is a group, the sign convention for the derivative of the area does not matter.

\begin{theorem}\label{YAMtCm4d}
Let $\pi$ be an adapted Poisson structure on $Z/H$, let $y\in Z/H$ with leaf $S$, and let $\lambda=\bar\Psi(y)$. The differential of $\bar\Psi$ identifies the conormal space $\nu_y^*$ with $(T_\lambda N)^*$, and
\begin{align*}
\mathcal N_y=\big\{\langle\cdot,c_S(\sigma)\rangle|_{T_\lambda N}:\sigma\in\pi_2(S,y)\big\},
\end{align*}
where $\langle\cdot,c\rangle$ is the linear form on $\mathfrak t^*$ given by evaluation at $c\in\mathfrak t$.
\end{theorem}

\begin{proof}
The leaves are the connected components of the fibres of the submersion $\bar\Psi$, so $d\bar\Psi_y$ induces an isomorphism $\nu_y\cong T_\lambda N$, whose transpose identifies $(T_\lambda N)^*$ with $\nu_y^*$. Let $\sigma\colon S^2\to S$ represent an element of $\pi_2(S,y)$, let $u\in T_\lambda N$, and let $(n_t)$ be the curve in $N$ whose coordinates in a chart near $\lambda$ are those of $\lambda$ plus $t$ times those of $u$, so that $n_0=\lambda$ and $\dot n_0=u$. Apply Lemma \ref{YAMlTr3c} to $\bar\Psi$ and $K=\sigma(S^2)$ in this chart, and put $\sigma_t=\Upsilon(n_t,\cdot)\circ\sigma$ for small $t$. Each $\sigma_t$ lies in the fibre over $n_t$, hence in one leaf, since $S^2$ is connected. Its transversal variation is $u$, and $\sigma_t$ is homotopic to $\sigma$ in $Z/H$. By Lemmas \ref{YAMlDh2j} and \ref{YAMlCh1i},
\begin{align*}
\int_{S^2}\sigma_t^*\omega_{n_t}=\int_{S^2}\sigma^*\beta-\langle n_t,c_S(\sigma)\rangle,
\end{align*}
so $\langle\operatorname{area}'(\sigma),u\rangle=-\langle u,c_S(\sigma)\rangle$. The formula follows from \cite[Proposition 5]{CrainicFernandes2004}, since $\pi_2(S,y)$ is a group.
\end{proof}

\subsection{Monodromy of reductions along invariant submanifolds}\label{YAMsGm2r}
We now compute the monodromy groups of the reductions of \S\ref{YAMsIv2m} along an arbitrary invariant submanifold. These Poisson manifolds are not regular in general, and we use the boundary map of Crainic and Fernandes \cite[\S3]{CrainicFernandes2003}.

Let $(M,\pi)$ be a Poisson manifold and let $x\in M$, with symplectic leaf $S_x$. The conormal space $\nu_x^*$ is the isotropy Lie algebra at $x$ of the cotangent Lie algebroid $T^*M\cong\Gamma_\pi$. Let $\mathcal G(\nu_x^*)$ be the simply connected Lie group with Lie algebra $\nu_x^*$. By \cite[Definitions 3.1 and 3.2 and Lemma 3.3]{CrainicFernandes2003}, there is a subgroup $\widetilde{\mathcal N}_x$ of the centre of $\mathcal G(\nu_x^*)$ such that $\mathcal N_x$ is the set of central elements $v\in\nu_x^*$ with $\exp(v)\in\widetilde{\mathcal N}_x$. The group $\mathcal N_x$ is discrete if and only if $\widetilde{\mathcal N}_x$ is discrete \cite[Corollary 3.4]{CrainicFernandes2003}. By \cite[Proposition 3.5]{CrainicFernandes2003}, the group $\widetilde{\mathcal N}_x$ is the image of a homomorphism $\partial\colon\pi_2(S_x,x)\to\mathcal G(\nu_x^*)$, defined as follows. Let $\gamma\colon[0,1]^2\to S_x$ be a smooth map sending the boundary to $x$, with coordinates $(\epsilon,t)$ on the square, and let $a\,dt+b\,d\epsilon\colon T[0,1]^2\to T^*M$ be a morphism of Lie algebroids covering $\gamma$ such that $a(0,t)=0$ and $b(\epsilon,0)=b(\epsilon,1)=0$. Then $t\mapsto a(1,t)$ is a path in $\nu_x^*$, and $\partial[\gamma]$ is the endpoint of the path $k$ in $\mathcal G(\nu_x^*)$ starting at the identity with $k^{-1}\dot k=a(1,\cdot)$. In \cite{CrainicFernandes2003}, the Lie algebra of a Lie group is defined by right-invariant vector fields, and paths are integrated by the right logarithmic derivative. Applied to the group with the opposite multiplication, which has the same underlying manifold and the same subgroups, this is the convention above. The cotangent Lie algebroid of \cite{CrainicFernandes2004}, in which $[df,dg]=d\{f,g\}$, is identified with $\Gamma_\pi$ by $\alpha\mapsto-\alpha$, which preserves the groups $\mathcal N_x$.

Let $(X,\omega_X,\mu)$ be a Hamiltonian $G$-space and let $N\subset\g^*$ be a $G$-invariant embedded submanifold such that $G$ acts freely and properly on $Z=\mu^{-1}(N)$. We use the notation of \S\ref{YAMsIv2m}. For $\xi\in N$, let $\g_\xi$ be the Lie algebra of the stabilizer $G_\xi$. The annihilator $\mathfrak k_\xi=(T_\xi N)^\circ$ is contained in $\g_\xi$ (\S\ref{YAMsIv2m}). It is preserved by the adjoint action of $G_\xi$, since $G_\xi$ preserves $T_\xi N$, so it is an ideal of $\g_\xi$. Let $\widetilde G_\xi$ be the universal cover of the identity component of $G_\xi$. We regard the fundamental group $\pi_1(G_\xi)$ at the identity as the kernel of the covering map, which is a discrete central subgroup of $\widetilde G_\xi$. For $z\in Z_\xi$, the quotient map $Z_\xi\to P_\xi$ is a principal $G_\xi$-bundle, and we write
\begin{align*}
\partial_z\colon\pi_2(P_\xi,[z])\too\pi_1(G_\xi)
\end{align*}
for the boundary map of its long exact sequence of homotopy groups, where the fibre through $z$ is identified with $G_\xi$ by $g\mapsto g\cdot z$.

\begin{theorem}\label{YAMtGm7w}
Let $z\in Z$, let $\xi=\mu(z)$ and $y=q(z)$, and let $S$ be the symplectic leaf of $Z/G$ through $y$, identified with a connected component of $P_\xi$ by $j_\xi$.
\begin{enumerate}
\item For every $a\in\g_\xi$, there is a unique $\vartheta_z(a)\in T_y^*(Z/G)$ such that $q^*\vartheta_z(a)=d\langle\mu,a\rangle|_{T_zZ}$. The map $\vartheta_z$ induces an isomorphism of Lie algebras from $\g_\xi/\mathfrak k_\xi$ onto the isotropy Lie algebra $\nu_y^*$.
\item Let $\Theta_z\colon\widetilde G_\xi\to\mathcal G(\nu_y^*)$ be the homomorphism with differential $\vartheta_z$. It is surjective, its kernel is the connected subgroup of $\widetilde G_\xi$ with Lie algebra $\mathfrak k_\xi$, and
\begin{align*}
\widetilde{\mathcal N}_y=\Theta_z\big(\partial_z\,\pi_2(S,y)\big).
\end{align*}
\end{enumerate}
\end{theorem}
\begin{proof}
By \eqref{YAMeKr9s} and since $\mu$ is a submersion along $Z$, the bundle $\ker d\mu|_Z$ is the tangent bundle of the fibres of the submersion $\mu|_Z\colon Z\to N$. It is an involutive $G$-invariant subbundle of $TZ$. Let $E$ be its quotient by $G$, a vector bundle over $Z/G$ whose sections are the $G$-invariant vector fields on $Z$ tangent to the fibres of $\mu$. With the anchor induced by $dq$ and the bracket of vector fields, $E$ is a Lie algebroid.

Let $u\in\ker d\mu_z$. By \eqref{YAMeMm1c}, the covector $\iota_u\omega_X$ annihilates $\g\cdot z=\ker dq_z$, so there is a unique $\varphi(u)\in T_y^*(Z/G)$ with $q^*\varphi(u)=(\iota_u\omega_X)|_{T_zZ}$. Since $\omega_X$ is invariant, $\varphi(dg(u))=\varphi(u)$ for $g\in G$, and $\varphi$ induces a bundle map $\bar\varphi\colon E\to T^*(Z/G)$. By \eqref{YAMeLz1t}, the pair $(u,q^*\varphi(u))$ lies in $L_Z$, and $L_Z=q^*\Gamma_{\pi_{Z/G}}$ by Proposition \ref{YAMtAq1x}(3). Hence $dq(u)=\pi_{Z/G}^\sharp\varphi(u)$, and $\bar\varphi$ commutes with the anchors. Let $V$ and $W$ be sections of $E$, let $\beta_V=\bar\varphi(V)$ and $\beta_W=\bar\varphi(W)$, and let $\omega_Z$ be the restriction of $\omega_X$ to $Z$. Then $\iota_V\omega_Z=q^*\beta_V$ and $\iota_W\omega_Z=q^*\beta_W$. Since $\omega_Z$ is closed, the Dorfman bracket of $(V,\iota_V\omega_Z)$ and $(W,\iota_W\omega_Z)$ is $([V,W],\iota_{[V,W]}\omega_Z)$. Since $V$ and $W$ are $q$-related to $\pi_{Z/G}^\sharp\beta_V$ and $\pi_{Z/G}^\sharp\beta_W$, it is also
\begin{align*}
\big([V,W],\,q^*\big(\mathcal L_{\pi_{Z/G}^\sharp\beta_V}\beta_W-\iota_{\pi_{Z/G}^\sharp\beta_W}d\beta_V\big)\big),
\end{align*}
whose second component is the pullback of the bracket of $\beta_V$ and $\beta_W$ in $\Gamma_{\pi_{Z/G}}$. Hence $\bar\varphi[V,W]=[\bar\varphi V,\bar\varphi W]$, and $\bar\varphi$ is a morphism of Lie algebroids over the identity. Its kernel at $y$ is the image of $(T_zZ)^{\omega_X}$, which is $\mathfrak k_\xi\cdot z$ by \eqref{YAMeOr8q}. The rank of $E$ is $\dim Z-\dim N$ and $\dim\mathfrak k_\xi=\dim\g-\dim N$, so $\bar\varphi$ is surjective.

The isotropy Lie algebra of $E$ at $y$ consists of the classes of the vectors of $\ker d\mu_z\cap\g\cdot z$, which is $\g_\xi\cdot z$ by \eqref{YAMeMm1c}. Let $a,b\in\g_\xi$, and let $V_a$ and $V_b$ be sections of $E$ with $V_a(z)=a_X(z)$ and $V_b(z)=b_X(z)$. By invariance, $V_a(g\cdot z)=\frac{d}{dt}\big|_{t=0}g\exp(ta)\cdot z$ for $g\in G$, so the orbit map $g\mapsto g\cdot z$ relates the left-invariant vector field of $a$ on $G$ to $V_a$, and similarly for $b$. Hence $[V_a,V_b](z)=[a,b]_X(z)$, and $a\mapsto[a_X(z)]$ is an isomorphism from $\g_\xi$ onto the isotropy Lie algebra of $E$ at $y$. Since $\iota_{a_X}\omega_X=d\langle\mu,a\rangle$, the map $\bar\varphi$ sends the class of $a_X(z)$ to $\vartheta_z(a)$. A morphism of Lie algebroids over the identity restricts to homomorphisms of the isotropy Lie algebras, so $\vartheta_z$ is a homomorphism of Lie algebras. Its kernel is $\mathfrak k_\xi$, because the action is free. If $\beta\in\nu_y^*$ and $\beta=\bar\varphi(e)$, then the anchor of $e$ is $\pi_{Z/G}^\sharp\beta=0$, so $e$ lies in the isotropy Lie algebra of $E$. Thus $\vartheta_z$ maps $\g_\xi$ onto $\nu_y^*$, which proves (1).

The homomorphism $\Theta_z$ is surjective, since $\vartheta_z$ is surjective and $\mathcal G(\nu_y^*)$ is connected. Its kernel is a closed normal subgroup with Lie algebra $\mathfrak k_\xi$, and it is connected by the long exact sequence of homotopy groups of the fibration $\Theta_z$, since $\mathcal G(\nu_y^*)$ is simply connected and $\widetilde G_\xi$ is connected.

Every element of $\pi_2(S,y)$ is represented by a smooth map $\gamma\colon[0,1]^2\to S$ that is constant equal to $y$ near the boundary. Let $J$ be the union of the three sides $\epsilon=0$, $t=0$ and $t=1$ of the square. Choose a principal connection on $Z_\xi\to P_\xi$ and, for each $t$, let $\hat\gamma(\cdot,t)$ be the horizontal lift of the path $\epsilon\mapsto j_\xi^{-1}\gamma(\epsilon,t)$ starting at $z$. This defines a smooth lift $\hat\gamma\colon[0,1]^2\to Z_\xi$ of $j_\xi^{-1}\circ\gamma$ that is constant equal to $z$ near $J$. Then $\hat\gamma(1,t)=h(t)\cdot z$ for a smooth loop $h$ in $G_\xi$ based at the identity, and the class of $h$ is $\partial_z[\gamma]$ by the definition of the boundary map. The tangent map of $\hat\gamma$ takes values in $\ker d\mu|_Z$. Its composition with the projection to $E$ and with $\bar\varphi$ is a morphism of Lie algebroids $a\,dt+b\,d\epsilon\colon T[0,1]^2\to T^*(Z/G)$ covering $\gamma$, with
\begin{align*}
a=\varphi\Big(\frac{\partial\hat\gamma}{\partial t}\Big),\qquad b=\varphi\Big(\frac{\partial\hat\gamma}{\partial\epsilon}\Big).
\end{align*}
Since $\hat\gamma$ is constant near $J$, we have $a(0,t)=0$ and $b(\epsilon,0)=b(\epsilon,1)=0$. The vector $\frac{d}{dt}h(t)\cdot z$ is the image of $(h(t)^{-1}\dot h(t))_X(z)$ under the action of $h(t)$, so the invariance of $\varphi$ gives
\begin{align*}
a(1,t)=\vartheta_z\big(h(t)^{-1}\dot h(t)\big).
\end{align*}
Let $\tilde h$ be the lift of $h$ to $\widetilde G_\xi$ starting at the identity, and let $k=\Theta_z\circ\tilde h$. Then $k$ starts at the identity and $k^{-1}\dot k=a(1,\cdot)$, so $\partial[\gamma]=k(1)=\Theta_z(\partial_z[\gamma])$. Assertion (2) now follows from \cite[Proposition 3.5]{CrainicFernandes2003}. With the bracket of \cite{CrainicFernandes2004} and right logarithmic derivatives, the path $a(1,\cdot)$ is replaced by $-a(1,\cdot)$, which is the right logarithmic derivative of $k^{-1}$, and $\partial[\gamma]$ is replaced by its inverse. This does not change the group $\Theta_z(\partial_z\,\pi_2(S,y))$.
\end{proof}

\begin{corollary}\label{YAMcGm3d}
In the setting of Theorem \ref{YAMtGm7w}, the following hold.
\begin{enumerate}
\item The Poisson manifold $Z/G$ is integrable if and only if the groups
\begin{align*}
\mathcal N_y=\big\{v\in\nu_y^*\ \text{central}:\exp(v)\in\Theta_z\big(\partial_z\,\pi_2(S,y)\big)\big\}
\end{align*}
are locally uniformly discrete.
\item If $\Theta_z(\partial_z\,\pi_2(S,y))$ is not discrete for some $z\in Z$, then $Z/G$ is not integrable.
\item If the connected Lie subgroup of $G_\xi$ with Lie algebra $\mathfrak k_\xi$ is closed in $G_\xi$, then $\mathcal N_y$ is discrete.
\end{enumerate}
\end{corollary}
\begin{proof}
Assertion (1) is the criterion of \S\ref{YAMsCr0a}, with the groups given by Theorem \ref{YAMtGm7w}. Assertion (2) follows from (1) and \cite[Corollary 3.4]{CrainicFernandes2003}. For (3), let $K_\xi$ be the connected Lie subgroup of $G_\xi$ with Lie algebra $\mathfrak k_\xi$, and let $p\colon\widetilde G_\xi\to G_\xi$ be the covering map onto the identity component. Since $K_\xi=p(\ker\Theta_z)$, we have $p^{-1}(K_\xi)=\ker\Theta_z\cdot\pi_1(G_\xi)$. If $K_\xi$ is closed, this subgroup is closed and saturated for the open map $\Theta_z$, so its image $\Theta_z(\pi_1(G_\xi))$ is closed in $\mathcal G(\nu_y^*)$. A countable closed subgroup of a Lie group is discrete, so $\widetilde{\mathcal N}_y\subset\Theta_z(\pi_1(G_\xi))$ is discrete, and $\mathcal N_y$ is discrete by \cite[Corollary 3.4]{CrainicFernandes2003}.
\end{proof}

For a single orbit $N=\cO$, we have $\mathfrak k_\xi=\g_\xi$ and $\nu_y^*=0$. For $N=\g^*$, we have $\mathfrak k_\xi=0$, and $\widetilde{\mathcal N}_y=\partial_z\,\pi_2(S,y)$ is contained in the discrete group $\pi_1(G_\xi)$.

Special cases of Theorem \ref{YAMtGm7w} are known. For $N=\g^*$, the isotropy Lie algebras of $X/G$ are identified with the Lie algebras $\g_\xi$ in \cite[\S5.4]{CrainicFernandesMartinezTorres2019a}. For $X=T^*G$ with the lifted action of $G$ by left translations and $N=\g^*$, the quotient is $\g^*$ with its Lie--Poisson structure, up to sign, and $Z_\xi\to P_\xi$ is the quotient of $G$ by $G_\xi$. For $G=\mathrm{SU}(3)$, this is the computation of \cite[Example 3.10]{CrainicFernandes2003}. For a Hamiltonian action of a torus with proper moment map, $N$ a ball of regular values and $Z_\xi$ simply connected, the monodromy map is identified with the Chern class of the principal bundle $Z_\xi\to P_\xi$ in \cite[Example 2.6]{CrainicMarcut2012}.

The Lie algebras $\mathfrak k_\xi$ are the fibres of the stabilizer subalgebroid of $N$ in $T^*G$ of Crooks and Mayrand \cite[Theorem D(ii)]{CrooksMayrand2022}. When the bundle of the connected subgroups of $G$ with these Lie algebras is closed, the reduction of $T^*G$ along $N$ is a symplectic groupoid integrating $N$ \cite[Theorem D(iii),(iv)]{CrooksMayrand2022}. This closedness is not assumed in Theorem \ref{YAMtGm7w}. Closedness conditions of the same kind characterize the saturated submanifolds suited for smooth reduction of a symplectic groupoid \cite[\S3.2 and Lemma 3.19]{CrainicFernandesMartinezTorres2025}. The proof of \cite[Proposition A.1]{ContrerasFernandes2018} uses the compatibility of monodromy maps with surjective morphisms of Lie algebroids over the identity, of which $\bar\varphi$ is an example, and the monodromy map of a core Poisson submanifold factors through that of the ambient Poisson manifold \cite[Theorem 3.20(ii)]{CrainicFernandesMartinezTorres2025}.

We now specialize to quivers.
\begin{proof}[\normalfont\bfseries Proof of Theorem \ref{YAMtGq8n}]
By the proof of Theorem \ref{YAMtBq2y}, the underlying real Poisson manifold of $\cM_\theta(v,N)$ is the reduction of the Hamiltonian $PG_v$-space $(X^{\theta\text{-s}},\operatorname{Re}\Omega)$ along $N^0$, where $PG_v$ is regarded as a real Lie group with dual $\g_v^0$. The action is free and proper, so Theorem \ref{YAMtGm7w} and Corollary \ref{YAMcGm3d} apply. Since $T_\xi N^0$ is a complex subspace, its annihilator for the real pairing is its complex annihilator $\mathfrak k_\xi$. The stabilizer of $\xi=(\xi_i)$ in $G_v$ is the product, over the vertices with $v_i>0$, of the groups of invertible elements of the commutants of the matrices $\xi_i$. Each of them is the complement of a complex hypersurface in a complex vector space, hence connected. The stabilizer $G_\xi$ in $PG_v$ is the image of this product, so it is connected. By Theorem \ref{YAMtBq2y}, the leaf $S_x$ is the image of a connected component of $P_\xi=\mu^{-1}(\xi)^{\theta\text{-s}}/G_\xi$. The assertions are now those of Theorem \ref{YAMtGm7w} and Corollary \ref{YAMcGm3d}(3).
\end{proof}

A noncentral decoration with non-discrete monodromy groups is given in \S\ref{YAMsDt1a}.

\subsection{Central families and periods}\label{YAMsCf1b}

Let $Q$ be a quiver, $v\in\N^{Q_0}$ and $\theta\in\Z^{Q_0}$ with $\theta\cdot v=0$. Throughout this section, we assume that $v_i>0$ for every $i\in Q_0$. We lose no generality, since removing the vertices with $v_i=0$ and the arrows at them changes neither $\Rep(\bar Q,v)$ nor $PG_v$. As in the introduction, we regard $\Lambda^*=\Hom(\Lambda,\Z)$ as a subgroup of $\Hom_\CC(\fL_v,\CC)$ by $\CC$-linear extension. This is possible because a $\Z$-basis of $\Lambda$ is a $\CC$-basis of $\fL_v$ (\S\ref{YAMsTb4n}). Since $\Lambda$ is a direct summand of $\Z^{Q_0}$, every homomorphism $\Lambda\to\Z$ extends to $\Z^{Q_0}$. Hence $\Lambda^*$ is generated by the restrictions of the coordinate functions $\lambda\mapsto\lambda_i$.

Let $L\subset \fL_v$ be a connected embedded complex submanifold, let $\cM_\theta(L)$ be the decorated quiver variety of the introduction, and let
\begin{align*}
Z_L=\mu^{-1}(L)\cap\Rep(\bar Q,v)^{\theta\text{-s}},\qquad\bar\mu\colon\cM_\theta(L)=Z_L/PG_v\too L,
\end{align*}
where $\bar\mu$ is induced by $\mu$. We assume that $Z_L$ is nonempty, and we write $Z_\lambda=\mu^{-1}(\lambda)^{\theta\text{-s}}$ for $\lambda\in L$, so that $\cM_{\theta,\lambda}=Z_\lambda/PG_v$. By Theorem \ref{YAMtBq2y}, $\cM_\theta(L)$ is a holomorphic Poisson manifold with Poisson structure $\Pi$, whose symplectic leaves are the connected components of the quiver varieties $\cM_{\theta,\lambda}$, $\lambda\in L$. They all have dimension $2p(v)$, so $\Pi$ is regular. Since $\mu$ is a submersion on $\Rep(\bar Q,v)^{\theta\text{-s}}$ (\S\ref{YAMsKs3j}), its restriction $Z_L\to L$ and the map $\bar\mu$ are submersions. The leaves are therefore the connected components of the fibres of $\bar\mu$. The real Poisson structure $4\operatorname{Re}\Pi$ has the same leaves (\S\ref{YAMsRh8e}).

Let $q_\lambda\colon Z_\lambda\to\cM_{\theta,\lambda}$ be the quotient map, $\iota_\lambda\colon Z_\lambda\to\Rep(\bar Q,v)$ the inclusion, and $\Omega_\lambda$ the reduced holomorphic symplectic form of \S\ref{YAMsNq7v}, so that
\begin{align}\label{YAMeLf2c}
q_\lambda^*\Omega_\lambda=\iota_\lambda^*\Omega.
\end{align}
The form $\Omega_\lambda$ is the leafwise symplectic form of $\Pi$. To see this, let $g$ be a local invariant holomorphic function on $Z_L$ and $\tilde g$ a local holomorphic extension of $g$ to $\Rep(\bar Q,v)$. As in the proof of Theorem \ref{YAMtBq2y}, the Hamiltonian vector field $X_{\tilde g}$ lies in $\ker d\mu$ along $Z_L$, hence is tangent to $Z_\lambda$. For $u\in TZ_\lambda$, \eqref{YAMeLf2c} then gives $\Omega_\lambda(q_{\lambda*}X_{\tilde g},q_{\lambda*}u)=d\tilde g(u)=dg(q_{\lambda*}u)$. This says that $q_{\lambda*}X_{\tilde g}$ is the Hamiltonian vector field of $g$ for $\Omega_\lambda$, and it is $\Pi^\sharp dg$ by \eqref{YAMeBr1k}. By \S\ref{YAMsRh8e}, the leafwise symplectic form of $4\operatorname{Re}\Pi$ is $\operatorname{Re}\Omega_\lambda$.

For $x\in\cM_\theta(L)$, the group $H_x$ of spherical classes depends only on the leaf $S_x$, since $S_x$ is path connected. For every leaf $S$, the formula of the introduction defines a homomorphism
\begin{align*}
\Phi\colon H_2(S;\Z)\too\Lambda^*,\qquad\Phi(\sigma)(m)=\langle c_1(\mathcal L_m|_S),\sigma\rangle.
\end{align*}
It is the transpose of the Kirwan map $\kappa_S\colon\Lambda\to H^2(S;\Z)$, $m\mapsto c_1(\mathcal L_m|_S)$. When $L$ is open in a complex affine subspace with direction $\vec L$, we write $\Phi(H_x)|_{\vec L}$ for the group of restrictions to $\vec L$ of the elements of $\Phi(H_x)$.

The periods of the leafwise forms are linear in the level and given by the Kirwan map. This is a Duistermaat--Heckman formula \cite{DuistermaatHeckman1982}, and its algebro-geometric version for Hamiltonian reductions is \cite[Proposition 3.2.1]{Losev2012}. For generic $\theta$ and the family over $\fL_v$, it is \cite[Proposition 4.27]{Kotani2026}, under \cite[Assumption 4.5]{Kotani2026}, as in \cite{Nagaoka2021} for hypertoric varieties. We need the periods for every $\theta$ and every leaf, with a fixed normalization and sign, so we include a short proof.

\begin{proposition}\label{YAMpPd3d}
For every $\lambda\in L$, every leaf $S\subset\cM_{\theta,\lambda}$ and every $\sigma\in H_2(S;\Z)$,
\begin{align*}
\int_\sigma\Omega_\lambda=-2\pi i\,\Phi(\sigma)(\lambda).
\end{align*}
\end{proposition}

\begin{proof}
Let $\vartheta=\sum_{a\in Q_1}\tr(a\,da^*)$. It is a $G_v$-invariant $1$-form on $\Rep(\bar Q,v)$ with $d\vartheta=\Omega$. For $\xi\in\g_v$, the formula $\xi_X(a^*)=\xi_{t(a)}a^*-a^*\xi_{h(a)}$ of \S\ref{YAMsRp1x} and \eqref{YAMeMq1y} give
\begin{align*}
\vartheta(\xi_X)=\sum_{a\in Q_1}\big(\tr(\xi_{t(a)}a^*a)-\tr(\xi_{h(a)}aa^*)\big)=-\langle\mu,\xi\rangle.
\end{align*}
The quotient map $q\colon Z_L\to\cM_\theta(L)$ is a principal $PG_v$-bundle (\S\ref{YAMsKs3j}). Choose a smooth equivariant connection $1$-form $\Theta$ on it, with values in $\mathfrak{pg}_v$ and normalized by $\Theta(\xi_Z)=\xi$ for the fundamental vector fields of the left action.

Since $\mu$ and $\Theta$ are equivariant, $\langle\mu,\Theta\rangle$ is an invariant $1$-form on $Z_L$, and so is
\begin{align*}
\vartheta_\Theta=\iota^*\vartheta+\langle\mu,\Theta\rangle,
\end{align*}
where $\iota\colon Z_L\to\Rep(\bar Q,v)$ is the inclusion. The form $\vartheta_\Theta$ vanishes on vertical vectors, since $\vartheta_\Theta(\xi_Z)=-\langle\mu,\xi\rangle+\langle\mu,\xi\rangle=0$. Thus $\vartheta_\Theta=q^*\bar\vartheta$ for a $1$-form $\bar\vartheta$ on $\cM_\theta(L)$.

Fix $\lambda'\in \fL_v$. The linear form $\langle\lambda',\cdot\rangle$ is $\Ad$-invariant, so $\langle\lambda',\Theta\rangle$ is invariant. Its Lie derivative along $\xi_Z$ vanishes, and Cartan's formula gives $\iota_{\xi_Z}d\langle\lambda',\Theta\rangle=-d\langle\lambda',\xi\rangle=0$. Thus $d\langle\lambda',\Theta\rangle$ is invariant and horizontal, and it equals $q^*\bar F_{\lambda'}$ for a closed $2$-form $\bar F_{\lambda'}$ on $\cM_\theta(L)$. This form depends $\CC$-linearly on $\lambda'$. On $Z_\lambda$ we have $\mu=\lambda$, so $d\vartheta_\Theta|_{Z_\lambda}=\iota_\lambda^*\Omega+d\langle\lambda,\Theta\rangle|_{Z_\lambda}$, and \eqref{YAMeLf2c} gives
\begin{align*}
\Omega_\lambda=\big(d\bar\vartheta-\bar F_\lambda\big)\big|_{\cM_{\theta,\lambda}}.
\end{align*}

Let $m\in\Lambda$. The smooth sections of $\mathcal L_m$ are the smooth functions $s$ on $Z_L$ with $s(g\cdot z)=\chi_m(g)s(z)$, so $ds(\xi_Z)=d\chi_m(\xi)\,s$, where $d\chi_m=\langle m,\cdot\rangle$. Hence $\nabla s=ds-d\chi_m(\Theta)\,s$ is horizontal and equivariant, so $\nabla$ is a connection on the complex line bundle $\mathcal L_m$. Its curvature is $-\bar F_m$, since $q^*\bar F_m=d\langle m,\Theta\rangle$. For a connection $\nabla$ on a complex line bundle, the class $\big[\frac{i}{2\pi}R_\nabla\big]\in H^2(\cM_\theta(L);\CC)$ does not depend on $\nabla$, so the normalization of \S\ref{YAMsTb4n} gives
\begin{align*}
c_1(\mathcal L_m)=\Big[\frac{i}{2\pi}\big(-\bar F_m\big)\Big]=\Big[\frac{1}{2\pi i}\bar F_m\Big].
\end{align*}
Let $(b_j)$ be a $\Z$-basis of $\Lambda$ and write $\lambda=\sum_j\zeta_jb_j$ with $\zeta_j\in\CC$. Then $\bar F_\lambda=\sum_j\zeta_j\bar F_{b_j}$, and in $H^2(\cM_{\theta,\lambda};\CC)$ we get
\begin{align*}
[\Omega_\lambda]=-\sum_j\zeta_j[\bar F_{b_j}]=-2\pi i\sum_j\zeta_j\,c_1(\mathcal L_{b_j}).
\end{align*}
Pairing with $\sigma$ gives $\int_\sigma\Omega_\lambda=-2\pi i\sum_j\zeta_j\Phi(\sigma)(b_j)=-2\pi i\,\Phi(\sigma)(\lambda)$.
\end{proof}

We now place central families in the setting of \S\ref{YAMsCr0a}. Let $T_\Lambda=\Hom(\Lambda,\CC^\times)$. Since a $\Z$-basis of $\Lambda$ is a $\CC$-basis of $\fL_v$, the map $\varphi\mapsto(m\mapsto e^{\varphi(m)})$ identifies $T_\Lambda$ with $\Hom_\CC(\fL_v,\CC)/2\pi i\,\Lambda^*$. Regarded as a real Lie group, $T_\Lambda$ has Lie algebra $\mathfrak t=\Hom_\CC(\fL_v,\CC)$ and lattice $\Lambda_{\mathfrak t}=2\pi i\,\Lambda^*$. Let
\begin{align*}
\chi\colon PG_v\too T_\Lambda,\qquad\chi(g)(m)=\chi_m(g).
\end{align*}
Since $d\chi_m=\langle m,\cdot\rangle$, we have $d\chi(\xi)=\langle\cdot,\xi\rangle$. This differential is onto: every $\varphi\in\Hom_\CC(\fL_v,\CC)$ is of the form $\varphi(\lambda)=\sum_ic_i\lambda_i$ for some $c\in\CC^{Q_0}$, and since $v_i>0$ for every $i$, we have $\varphi=\langle\cdot,\xi\rangle$ for the class $\xi$ of $(c_iv_i^{-1}\id_{v_i})_i$. Hence the image of $\chi$ is an open subgroup of the connected group $T_\Lambda$, and $\chi$ is onto. Its kernel is connected. Indeed, the kernel of $g\mapsto(\det g_i)_i$ from $G_v$ to $(\CC^\times)^{Q_0}$ is the connected group $\prod_i\SL_{v_i}$. The kernel of the restriction map $(\CC^\times)^{Q_0}=\Hom(\Z^{Q_0},\CC^\times)\to\Hom(\Lambda,\CC^\times)$ is $\Hom(\Z^{Q_0}/\Lambda,\CC^\times)$, which is connected because $m\mapsto m\cdot v$ embeds $\Z^{Q_0}/\Lambda$ into $\Z$. Hence the kernel of $G_v\to T_\Lambda$ is connected, and so is its image, the kernel of $\chi$. We identify $\mathfrak t^*$ with $\fL_v$ by the pairing $\langle\lambda,\varphi\rangle=\operatorname{Re}\varphi(\lambda)$. Then $\langle\lambda,d\chi(\xi)\rangle=\operatorname{Re}\langle\lambda,\xi\rangle$.

\begin{lemma}\label{YAMlCf2e}
The data $Z=Z_L$, $\omega_Z=\operatorname{Re}\Omega|_{Z_L}$, $H=PG_v$, $\chi$ and $\Psi=\mu|_{Z_L}\colon Z_L\to L$ satisfy \eqref{YAMeCr1a}, and $4\operatorname{Re}\Pi$ is an adapted Poisson structure on $\cM_\theta(L)$. The form $\operatorname{Re}\vartheta|_{Z_L}$ satisfies the exactness assumption of Lemma \ref{YAMlDh2j}. For every leaf $S$ and every $\sigma\in\pi_2(S)$, we have $c_S(\sigma)=2\pi i\,\Phi(\sigma)$ in $\Hom_\CC(\fL_v,\CC)$.
\end{lemma}

\begin{proof}
The map $\Psi\colon Z_L\to L$ is a submersion by \S\ref{YAMsCf1b}. By \S\ref{YAMsRh8e}, $\iota_{\xi_X}\operatorname{Re}\Omega=d\operatorname{Re}\langle\mu,\xi\rangle=d\langle\Psi,d\chi(\xi)\rangle$ along $Z_L$, which is the first condition in \eqref{YAMeCr1a}. By \eqref{YAMeOr8q}, the $\operatorname{Re}\Omega$-orthogonal of $T_zZ_L$ is contained in $\mathfrak{pg}_v\cdot z$, so the kernel of $\omega_Z$ at $z$ is contained in $\mathfrak{pg}_v\cdot z$, which is the second condition. The leaves of $4\operatorname{Re}\Pi$ are the connected components of the fibres $\cM_{\theta,\lambda}=Z_\lambda/PG_v$, with the leafwise forms $\operatorname{Re}\Omega_\lambda$, and \eqref{YAMeLf2c} shows that these are the forms of Lemma \ref{YAMlCr1b}. The form $\operatorname{Re}\vartheta$ is invariant, $d\operatorname{Re}\vartheta=\operatorname{Re}\Omega$, and $\operatorname{Re}\vartheta(\xi_X)=-\operatorname{Re}\langle\mu,\xi\rangle=-\langle\Psi,d\chi(\xi)\rangle$ by the proof of Proposition \ref{YAMpPd3d}.

Let $\Theta$ be the connection of the proof of Proposition \ref{YAMpPd3d}. The bundle $Z_L/\ker\chi\to\cM_\theta(L)$ is $Z_L\times_{PG_v}T_\Lambda$, and $d\chi\circ\Theta$ induces a connection on it whose curvature $F$ satisfies $q^*F=d(d\chi\circ\Theta)$. For $m\in\Lambda$, the evaluation of $d(d\chi\circ\Theta)$ at $m$ is $d\langle m,\Theta\rangle$, so the evaluation of $F$ at $m$ is the form $\bar F_m$ of that proof, and $c_1(\mathcal L_m)=[\bar F_m/2\pi i]$. It follows that $c_S(\sigma)(m)=\int_\sigma\bar F_m=2\pi i\,\Phi(\sigma)(m)$ for every $m\in\Lambda$, and both sides are $\CC$-linear in $m$.
\end{proof}

\subsection{Monodromy of central families}\label{YAMsMn3d}

The monodromy groups of central families now follow from Theorem \ref{YAMtCm4d}.

\begin{proposition}\label{YAMpMn5f}
Let $x\in\cM_\theta(L)$ and $\lambda=\bar\mu(x)$. The differential $d\bar\mu_x$ identifies $\nu_x^*$ with $\Hom_\R(T_\lambda L,\R)$, and the monodromy group of $(\cM_\theta(L),4\operatorname{Re}\Pi)$ at $x$ is
\begin{align*}
\mathcal N_x=\big\{\operatorname{Re}\big(2\pi i\,\Phi(\sigma)|_{T_\lambda L}\big):\sigma\in H_x\big\}.
\end{align*}
\end{proposition}

\begin{proof}
By Lemma \ref{YAMlCf2e}, Theorem \ref{YAMtCm4d} applies, with $N=L$. Under the pairing $\langle\lambda,\varphi\rangle=\operatorname{Re}\varphi(\lambda)$, the linear form $\langle\cdot,c_S(\sigma)\rangle$ restricted to $T_\lambda L$ is $u\mapsto\operatorname{Re}(2\pi i\,\Phi(\sigma)(u))$. The map $\Phi$ factors through the Hurewicz map, whose image is $H_x$.
\end{proof}

For a complex submanifold $L$, consider the $\R$-linear map
\begin{align*}
\varrho\colon\Hom_\CC(T_\lambda L,\CC)\too\Hom_\R(T_\lambda L,\R),\qquad\varrho(\varphi)=\operatorname{Re}(2\pi i\varphi).
\end{align*}
If $\varrho(\varphi)=0$, then $\varphi(u)$ and $\varphi(iu)=i\varphi(u)$ are real for every $u$, so $\varphi=0$. Both spaces have real dimension $2\dim_\CC L$, so $\varrho$ is an isomorphism. By Proposition \ref{YAMpMn5f},
\begin{align*}
\mathcal N_x=\varrho\big(\Phi(H_x)|_{T_\lambda L}\big),
\end{align*}
so $\mathcal N_x$ is discrete if and only if $\Phi(H_x)|_{T_\lambda L}$ is discrete in $\Hom_\CC(T_\lambda L,\CC)$.

Proposition \ref{YAMpMn5f} holds for every connected embedded complex submanifold $L\subset \fL_v$. From now on, unless stated otherwise, the submanifold $L$ is a connected open subset of a complex affine subspace of $\fL_v$, as in Theorem \ref{YAMtEq5v}. The proof of this theorem uses a finiteness property of the groups $\Phi(H_x)$.

For a complex affine subspace $A\subset \fL_v$, we write $\cM_\theta(A)$ for the central family with $L=A$. The subvariety $\mu^{-1}(A)$ of $\Rep(\bar Q,v)$ is closed and $G_v$-stable, so the GIT quotient $\mu^{-1}(A)/\!\!/_{\chi_\theta}G_v$ is projective over the affine quotient $\mu^{-1}(A)/\!\!/G_v$ \cite{King1994}. Its $\theta$-stable locus is $\cM_\theta(A)$. Hence $\cM_\theta(A)$ is a smooth quasi-projective variety, with the analytic structure of \S\ref{YAMsKs3j}, and $\bar\mu\colon\cM_\theta(A)\to A$ is a regular map.

\begin{lemma}\label{YAMlSc3k}
Let $A$ be a complex affine subspace of $\fL_v$ such that $\cM_\theta(A)$ is nonempty.
\begin{enumerate}
\item Every $x\in\cM_\theta(A)$ has a neighbourhood $W$ such that $\Phi(H_x)\subset\Phi(H_y)$ for every $y\in W$.
\item The set $\{\Phi(H_x):x\in\cM_\theta(A)\}$ of subgroups of $\Lambda^*$ is finite.
\end{enumerate}
\end{lemma}

\begin{proof}
For (1), let $\lambda=\bar\mu(x)$. The group $\Phi(H_x)$ is a subgroup of the finitely generated free abelian group $\Lambda^*$, so it is generated by the images under $\Phi$ of finitely many spheres $\sigma_1,\dots,\sigma_k\colon S^2\to S_x$ based at $x$. Choose a compact connected subset $C\subset S_x$ containing their images.

Since $\bar\mu$ is a submersion, there are neighbourhoods $W_0$ of $x$ and $V_0$ of $\lambda$ in $A$ such that $\bar\mu|_{W_0}\colon W_0\to V_0$ is a trivial fibration with connected fibres. By Lemma \ref{YAMlTr3c} applied to $\bar\mu$ and $C$, there are maps $f_{\lambda'}$, defined near $C$ for $\lambda'$ near $\lambda$ and homotopic to the inclusion, that send $C$ into $\cM_{\theta,\lambda'}$. Let $V\subset V_0$ be a neighbourhood of $\lambda$ consisting of such $\lambda'$ with $f_{\lambda'}(x)\in W_0$, and let $W=W_0\cap\bar\mu^{-1}(V)$.

Let $y\in W$, $\lambda'=\bar\mu(y)$ and $x'=f_{\lambda'}(x)$. The points $y$ and $x'$ lie in the connected fibre of $W_0\to V_0$ over $\lambda'$, hence in the same leaf $S_y$. The set $f_{\lambda'}(C)$ is connected and contains $x'$, so the spheres $f_{\lambda'}\circ\sigma_j$ lie in $S_y$. They are homotopic to the $\sigma_j$ in $\cM_\theta(A)$, so they have the same images under $\Phi$. Since $H_y$ depends only on the leaf of $y$, we get $\Phi(H_x)\subset\Phi(H_y)$.

For (2), recall that $\cM_\theta(A)$ is quasi-projective and that $\bar\mu$ is a regular map. Identifying $\mathbb P^N(\CC)$ with the real algebraic set of rank-one Hermitian projections of $\CC^{N+1}$, we regard $\cM_\theta(A)$ as a semialgebraic set and $\bar\mu$ as a continuous semialgebraic map, since its graph is constructible. By Hardt's theorem \cite[\S4]{Hardt1980}, which does not require properness, applied inductively on the dimension of the base, there is a finite partition of $A$ into semialgebraic subsets over each of which $\bar\mu$ is trivial. Since a semialgebraic set has finitely many connected components, which are semialgebraic and path connected, we may assume that these subsets $C_1,\dots,C_k$ are connected, with homeomorphisms $\bar\mu^{-1}(C_i)\cong C_i\times F_i$ over $C_i$.

For $\lambda\in C_i$, the trivialization gives a homeomorphism $j_\lambda$ from $F_i$ onto the fibre over $\lambda$, and the maps $j_\lambda,j_{\lambda'}\colon F_i\to\cM_\theta(A)$ are homotopic for $\lambda,\lambda'\in C_i$, since $C_i$ is path connected. The homeomorphism $j_{\lambda'}\circ j_\lambda^{-1}$ between the fibres therefore preserves connected components and spherical classes, as well as the pairings of these classes with the classes $c_1(\mathcal L_m)$, which are defined on $\cM_\theta(A)$. The leaves over $\lambda$ are the connected components of the fibre, and $\Phi(H_y)$ only depends on the leaf of $y$. Hence the set of groups $\Phi(H_y)$ with $\bar\mu(y)\in C_i$ is the set of groups $\Phi(H_y)$ with $\bar\mu(y)=\lambda$, for any $\lambda\in C_i$ in the image of $\bar\mu$. This set is finite, since the fibres are algebraic varieties and so have finitely many connected components in the classical topology. As the partition is finite, (2) follows.
\end{proof}

\subsection{Symplectic groupoids}\label{YAMsIq5f}

We keep the notation of \S\ref{YAMsCf1b} and construct the symplectic groupoids of Theorem \ref{YAMtEq5v}. Let $L$ be a connected open subset of a complex affine subspace of $\fL_v$ with direction $\vec L$, and assume that $Z_L$ is nonempty.

Let $T_\Lambda$ and $\chi$ be as in \S\ref{YAMsCf1b}. We put
\begin{align*}
A_L=\Hom_\CC(\vec L,\CC)/2\pi i\,\Lambda^*|_{\vec L},
\end{align*}
and we let $\rho_L\colon PG_v\to A_L$ be the composition of $\chi$ with the map $T_\Lambda\to A_L$ induced by the restriction to $\vec L$. We write
\begin{align*}
K_L=\ker\rho_L,\qquad\mathfrak k_L=\{\xi\in\mathfrak{pg}_v:\langle\lambda,\xi\rangle=0\text{ for all }\lambda\in\vec L\},\qquad Y_L=Z_L/K_L,
\end{align*}
where $\langle\lambda,\xi\rangle=\sum_i\lambda_i\tr\xi_i$ is the trace pairing. Let $p_L\colon Z_L\to Y_L$ be the quotient map. Since $PG_v$ fixes the points of $L$, the map $\mu$ is invariant on $Z_L$ and induces a map $\bar\mu_L\colon Y_L\to L$. For $\xi\in\mathfrak{pg}_v$, we write $\xi_{Y_L}$ for the vector field induced on $Y_L$ by the fundamental vector field $\xi_Z$ of $Z_L$. When $\Lambda^*|_{\vec L}$ is discrete, $A_L$ is a complex Lie group and $K_L$ is closed.

\begin{proposition}\label{YAMpSg7c}
Assume that $\Lambda^*|_{\vec L}$ is discrete in $\Hom_\CC(\vec L,\CC)$.
\begin{enumerate}
\item The group $K_L$ is a closed connected normal complex subgroup of $PG_v$ with Lie algebra $\mathfrak k_L$, and $\rho_L$ induces an isomorphism of complex Lie groups $PG_v/K_L\cong A_L$.
\item The quotient $Y_L$ is a holomorphic symplectic manifold of dimension $2p(v)+2\dim L$, on which $A_L$ acts freely and properly by symplectomorphisms, with $\iota_{\xi_{Y_L}}\omega_{Y_L}=d\langle\bar\mu_L,\xi\rangle$ for $\xi\in\mathfrak{pg}_v$. We also have $Y_L/A_L=\cM_\theta(L)$, and the quotient map $q_L\colon Y_L\to\cM_\theta(L)$ is a Poisson map onto $(\cM_\theta(L),\Pi)$.
\item The groupoid
\begin{align*}
\G_L=(Y_L\times_LY_L)/A_L\tto\cM_\theta(L),
\end{align*}
where the fibre product is taken over $\bar\mu_L$ and $A_L$ acts diagonally, with the structure maps and the multiplication
\begin{align*}
\ttt[y_1,y_2]=q_L(y_1),\qquad\sss[y_1,y_2]=q_L(y_2),\qquad[y_1,y_2]\,[y_2,y_3]=[y_1,y_3],
\end{align*}
and with the $2$-form $\omega_{\G_L}$ induced by $\pr_1^*\omega_{Y_L}-\pr_2^*\omega_{Y_L}$, is a Hausdorff holomorphic symplectic groupoid integrating $(\cM_\theta(L),\Pi)$. Its isotropy groups are isomorphic to $A_L$.
\end{enumerate}
\end{proposition}

\begin{proof}
(1) The group $A_L$ is a connected complex abelian Lie group by discreteness of $\Lambda^*|_{\vec L}$. The differential of $\rho_L$ is $\xi\mapsto\langle\cdot,\xi\rangle|_{\vec L}$, which is surjective since $d\chi$ is surjective (\S\ref{YAMsCf1b}). Hence $\rho_L$ is onto with closed normal kernel $K_L$ of Lie algebra $\mathfrak k_L$. The kernel of $T_\Lambda\to A_L$ is $\exp(\vec L^\circ)$, where $\vec L^\circ$ denotes the annihilator of $\vec L$. Since $\ker\chi$ is connected, so is $K_L=\chi^{-1}(\exp\vec L^\circ)$.

(2) Since $Z_L\to\cM_\theta(L)$ is a principal $PG_v$-bundle and $K_L$ is closed and normal, $Y_L=Z_L/K_L$ is a complex manifold and $q_L$ is a principal $A_L$-bundle, obtained by extension of structure group. Its dimension is $\dim X-2\dim PG_v+2\dim L=2p(v)+2\dim L$. By \eqref{YAMeOr8q} and complex linearity,
\begin{align*}
(T_zZ_L)^\Omega=\mathfrak k_L\cdot z\subset T_zZ_L.
\end{align*}
Thus $\Omega|_{Z_L}$ is basic and descends to a holomorphic symplectic form $\omega_{Y_L}$. The map $\bar\mu_L$ is a submersion, and its moment map identity follows by pullback to $Z_L$ from the corresponding identity for $\mu$. If $f$ is a local holomorphic function on $Y_L$ and $\tilde f$ extends $p_L^*f$, then $d\mu(X_{\tilde f})\in\mathfrak k_L^\circ=\vec L$ by $K_L$-invariance. Hence $X_{\tilde f}$ is tangent to $Z_L$ and projects to $X_f$ by $p_L^*\omega_{Y_L}=\Omega|_{Z_L}$. For functions pulled back from $\cM_\theta(L)$ the bracket is therefore \eqref{YAMeBr1k}, proving that $q_L$ is Poisson.

(3) The fibre product $Y_L\times_L Y_L$ is a closed complex submanifold with submersive projections. Its free proper diagonal quotient is Hausdorff. The principal bundle $q_L$ gives the stated groupoid operations: local sections allow the middle entries of composable pairs to be matched holomorphically and uniquely, up to simultaneous translation. The source and target are submersions and the isotropy at $q_L(y)$ is $\{[hy,y]:h\in A_L\}\cong A_L$.

On $Y_L\times\bar Y_L$, the diagonal $A_L$-action has moment map $\bar\mu_L\circ\pr_1-\bar\mu_L\circ\pr_2$ (viewed in the dual of $\operatorname{Lie}(A_L)$). Its zero fibre is $Y_L\times_L Y_L$. The restricted form is basic with kernel the diagonal orbit distribution, so its reduction is holomorphic symplectic. The map from triples with equal $\bar\mu_L$-values to composable pairs, $(y_1,y_2,y_3)\mapsto([y_1,y_2],[y_2,y_3])$, is a surjective submersion by local principal-bundle sections. On triples, multiplicativity is the identity
\begin{align*}
\omega_1-\omega_3=(\omega_1-\omega_2)+(\omega_2-\omega_3),
\end{align*}
where $\omega_j$ is the pullback of $\omega_{Y_L}$ from factor $j$. For $\hat f=q_L^*f$, invariance gives $d\bar\mu_L(X_{\hat f})=0$, so $(X_{\hat f},0)$ descends to the Hamiltonian vector field of $\ttt^*f$. The target is Poisson by (2), and the source is anti-Poisson. Thus $\G_L$ integrates $\Pi$, and $(\G_L,\operatorname{Re}\omega_{\G_L})$ integrates $4\operatorname{Re}\Pi$. Its source-connected component is an open Hausdorff integration.
\end{proof}

The symplectic manifold $Y_L$ is the reduction of $\Rep(\bar Q,v)^{\theta\text{-s}}$ along $L$ of Crooks and Mayrand \cite[Theorem B(iv),(v)]{CrooksMayrand2022}, for the stabilizer subgroupoid $K_L\times L$ of $L$ in $T^*PG_v$ \cite[Theorem D(ii)--(iv)]{CrooksMayrand2022}. For related scheme-theoretic reductions, see \cite{CrooksMayrand2026}. The groupoid $\G_L$ is the reduction by $A_L$ of the pair groupoid $Y_L\times\bar Y_L$ as in \cite[Proposition 4.6]{FernandesOrtegaRatiu2009} (compare \cite[Proposition 5.6]{CrainicFernandesMartinezTorres2019a}). In particular, the integrability of $(\cM_\theta(L),4\operatorname{Re}\Pi)$ also follows from \cite[Corollary 4.7]{FernandesOrtegaRatiu2009} applied to the free and proper action of $A_L$ on the symplectic manifold $(Y_L,\operatorname{Re}\omega_{Y_L})$.

The Lie algebra $\mathfrak k_L$ is also the annihilator of $\vec L$ for the real pairing $\operatorname{Re}\langle\cdot,\cdot\rangle$, because $\vec L$ is a complex subspace. Therefore \eqref{YAMeOr8q}, applied to $\operatorname{Re}\Omega$, shows that $Z_L$ is coisotropic and that its characteristic leaves are the orbits of the connected subgroup $\chi^{-1}(\exp\vec L^\circ)$ of $PG_v$ with Lie algebra $\mathfrak k_L$. This subgroup is closed if and only if $\Lambda^*|_{\vec L}$ is discrete, and it is then $K_L$ by the proof of Proposition \ref{YAMpSg7c}(1). In that case, $Y_L$ is the reduction of $Z_L$ by its characteristic foliation.

The topology of the source fibres of $\G_L$ is controlled by the groups $\Phi(H_x)$.

\begin{proposition}\label{YAMpSf2h}
Assume that $\Lambda^*|_{\vec L}$ is discrete. Let $y\in Y_L$, $x=q_L(y)$ and $\lambda=\bar\mu_L(y)$.
\begin{enumerate}
\item The map $y_1\mapsto[y_1,y]$ is a biholomorphism from $\bar\mu_L^{-1}(\lambda)$ onto $\sss^{-1}(x)$, under which $\ttt$ becomes the principal $A_L$-bundle $q_L\colon\bar\mu_L^{-1}(\lambda)\to\cM_{\theta,\lambda}$.
\item The boundary map $\pi_2(S_x,x)\to\pi_1(A_L)=2\pi i\,\Lambda^*|_{\vec L}$ of the restriction of this bundle to $S_x$ is $\sigma\mapsto s_0\,2\pi i\,\Phi(\sigma)|_{\vec L}$ for a sign $s_0\in\{\pm1\}$ that does not depend on $\sigma$.
\item The groupoid $\G_L$ has connected source fibres if and only if $\cM_{\theta,\lambda'}$ is connected for every $\lambda'\in\bar\mu(\cM_\theta(L))$. It is source-simply connected if and only if, moreover, $S_{x'}$ is simply connected and $\Phi(H_{x'})|_{\vec L}=\Lambda^*|_{\vec L}$ for every $x'\in\cM_\theta(L)$.
\end{enumerate}
\end{proposition}

\begin{proof}
For (1), every element of $\sss^{-1}(x)$ is a class $[y_1,y_2]$ with $q_L(y_2)=x$, and since $A_L$ acts freely and transitively on $q_L^{-1}(x)$, it has a unique representative with $y_2=y$. Such a representative satisfies $\bar\mu_L(y_1)=\lambda$. Hence $y_1\mapsto[y_1,y]$ is a bijection from $\bar\mu_L^{-1}(\lambda)$ onto $\sss^{-1}(x)$. It is holomorphic and injective between complex manifolds of the same dimension $2p(v)+\dim L$, hence a biholomorphism. It also satisfies $\ttt[y_1,y]=q_L(y_1)$.

For (2), the bundle $\bar\mu_L^{-1}(\lambda)\to\cM_{\theta,\lambda}$ is $Z_\lambda\times_{PG_v}A_L$ by the proof of Proposition \ref{YAMpSg7c}, so it is obtained from the principal $T_\Lambda$-bundle $Z_\lambda\times_{PG_v}T_\Lambda$ by extension of the structure group along $T_\Lambda\to A_L$, whose differential is the restriction to $\vec L$. By Lemma \ref{YAMlCh1i}, the boundary map of the latter bundle on $\pi_2(S_x)$ is $s_0\,c_{S_x}$ for a universal sign $s_0$, and $c_{S_x}=2\pi i\,\Phi$ by Lemma \ref{YAMlCf2e}. Naturality of boundary maps gives (2).

For (3), the group $A_L$ is connected, so $\bar\mu_L^{-1}(\lambda)$ is connected if and only if $\cM_{\theta,\lambda}$ is connected. Since $\bar\mu_L(Y_L)=\bar\mu(\cM_\theta(L))$, the first assertion follows from (1). Assume that the source fibres are connected. Then $S_x=\cM_{\theta,\lambda}$, and the homotopy exact sequence of the bundle $\bar\mu_L^{-1}(\lambda)\to S_x$ reads
\begin{align*}
\pi_2(S_x)\xrightarrow{\ \partial\ }\pi_1(A_L)\too\pi_1(\sss^{-1}(x))\too\pi_1(S_x)\too\pi_0(A_L)=1.
\end{align*}
It follows that $\sss^{-1}(x)$ is simply connected if and only if $S_x$ is simply connected and $\partial$ is onto. The Hurewicz map is surjective onto $H_x$ and $\Phi$ factors through it, so by (2) the image of $\partial$ is $2\pi i\,\Phi(H_x)|_{\vec L}$. Thus $\partial$ is onto if and only if $\Phi(H_x)|_{\vec L}=\Lambda^*|_{\vec L}$, which proves (3).
\end{proof}

Recall that a Lie groupoid is proper if it is Hausdorff and $(\ttt,\sss)$ is proper, and that a Poisson manifold is of proper type if it admits a source-connected proper symplectic integration \cite[\S1]{CrainicFernandesMartinezTorres2019}.

\begin{proposition}\label{YAMpPt7e}
Assume that $\Lambda^*|_{\vec L}$ is a lattice of rank $2\dim_\CC\vec L$ in $\Hom_\CC(\vec L,\CC)$, i.e. that $A_L$ is compact. Then $\G_L$ is a proper holomorphic symplectic groupoid. If moreover the quiver varieties $\cM_{\theta,\lambda}$, for $\lambda\in\bar\mu(\cM_\theta(L))$, are connected, then $(\cM_\theta(L),4\operatorname{Re}\Pi)$ is a regular Poisson manifold of proper type, whose leaf space is the open subset $\bar\mu(\cM_\theta(L))$ of $L$.
\end{proposition}

\begin{proof}
The map $q_L$ is a locally trivial bundle with compact fibre $A_L$, hence proper. For compact sets $C_1,C_2\subset\cM_\theta(L)$, the preimage of $C_1\times C_2$ under $(\ttt,\sss)$ is the image of the compact set $(Y_L\times_LY_L)\cap\big(q_L^{-1}(C_1)\times q_L^{-1}(C_2)\big)$. Hence $(\ttt,\sss)$ is proper, and $\G_L$ is Hausdorff by Proposition \ref{YAMpSg7c}. If the quiver varieties $\cM_{\theta,\lambda}$ are connected, then $\G_L$ is source-connected by Proposition \ref{YAMpSf2h}(3), and $(\G_L,\operatorname{Re}\omega_{\G_L})$ is a source-connected proper integration of $(\cM_\theta(L),4\operatorname{Re}\Pi)$. The leaves are then the nonempty fibres of the submersion $\bar\mu\colon\cM_\theta(L)\to L$, so the leaf space is the open set $\bar\mu(\cM_\theta(L))$.
\end{proof}

\subsection{Integrability of central families}\label{YAMsIg4q}

We can now prove Theorem \ref{YAMtEq5v}.

\begin{proof}[\normalfont\bfseries Proof of Theorem \ref{YAMtEq5v}]
Let $L$ be a connected open subset of a complex affine subspace $A$ of $\fL_v$, with direction $\vec L$, such that $\cM_\theta(L)$ is nonempty. By \S\ref{YAMsCf1b}, $\cM_\theta(L)$ is a regular holomorphic Poisson manifold whose leaves are the connected components of the quiver varieties $\cM_{\theta,\lambda}$, $\lambda\in L$. Since $T_\lambda L=\vec L$ for all $\lambda\in L$, the formula for $\mathcal N_x$ is Proposition \ref{YAMpMn5f}.

Let $\mathcal P_1,\dots,\mathcal P_s$ be the groups $\Phi(H_x)$ with $x\in\cM_\theta(L)$. They are finitely many by Lemma \ref{YAMlSc3k}(2), since $\cM_\theta(L)$ is an open subset of $\cM_\theta(A)$ with the same leaves and the same bundles $\mathcal L_m$. In particular, $\Phi(H_x)|_{\vec L}$ is discrete for every $x\in\cM_\theta(L)$ if and only if the finitely many groups $\mathcal P_j|_{\vec L}$ are discrete.

Suppose that $\cM_\theta(L)$ is integrable. Then $(\cM_\theta(L),4\operatorname{Re}\Pi)$ is integrable \cite[Theorem 3.22 and Proposition 2.6]{LaurentGengouxStienonXu2009}, so every $\mathcal N_x$ is discrete \cite[Theorem 2]{CrainicFernandes2004}, and $\Phi(H_x)|_{\vec L}=\varrho^{-1}(\mathcal N_x)$ is discrete for every $x$.

Conversely, assume that $\Phi(H_x)|_{\vec L}$ is discrete for every $x\in\cM_\theta(L)$, so that every $\mathcal P_j|_{\vec L}$ is discrete. Choose a Euclidean norm on $\Hom_\R(\vec L,\R)$ and $r_0>0$ such that the ball of radius $r_0$ meets each discrete group $\varrho(\mathcal P_j|_{\vec L})$ only in $0$.

The transpose of $d\bar\mu$ is an isomorphism of vector bundles from $\cM_\theta(L)\times\Hom_\R(\vec L,\R)$ onto the conormal bundle of the foliation by leaves. Transport the norm by this isomorphism, and extend it to a metric on $T^*\cM_\theta(L)$ by choosing a complement and a metric on it. By Proposition \ref{YAMpMn5f} and Lemma \ref{YAMlSc3k},
\begin{align*}
\mathcal N_y\subset\varrho(\mathcal P_j|_{\vec L})\quad\text{for some }j,\qquad
r_{\mathcal N}(y)\ge r_0>0
\end{align*}
for every $y\in\cM_\theta(L)$. Hence $(\cM_\theta(L),4\operatorname{Re}\Pi)$ is integrable by \cite[Theorem 2 and Remark 5]{CrainicFernandes2004}. The holomorphic Poisson manifold $(\cM_\theta(L),\Pi)$ is then integrable by \cite[Theorem 3.22 and Proposition 2.6]{LaurentGengouxStienonXu2009}.

Since $\Phi(H_x)\subset\Lambda^*$, the condition holds if $\Lambda^*|_{\vec L}$ is discrete. If $\vec L=W\otimes_\Q\CC$ for a subspace $W\subset\Lambda\otimes\Q$, then a $\Z$-basis $b_1,\dots,b_k$ of $\Lambda\cap W$ is a $\CC$-basis of $\vec L$. The map $\varphi\mapsto(\varphi(b_1),\dots,\varphi(b_k))$ is a $\CC$-linear isomorphism $\Hom_\CC(\vec L,\CC)\to\CC^k$ mapping $\Lambda^*|_{\vec L}$ into $\Z^k$. Hence $\Lambda^*|_{\vec L}$ is discrete.

When $\Lambda^*|_{\vec L}$ is discrete, $\cM_\theta(L)$ is integrated by the Hausdorff holomorphic symplectic groupoid $\G_L\tto\cM_\theta(L)$ of Proposition \ref{YAMpSg7c}. This groupoid is the reduction of the pair groupoid of the holomorphic symplectic manifold $Y_L$ by the free and proper action of the abelian complex Lie group $A_L$.
\end{proof}

Discreteness of the monodromy groups at every point does not suffice for integrability in general, even for regular Poisson manifolds with compact leaves. Let $\omega_0$ be an area form of total area $1$ on $S^2$, and let $M=S^2\times(-1,1)$ be the regular Poisson manifold whose leaves $S^2\times\{t\}$ carry the forms $(1+t^2)\omega_0$. By \cite[Proposition 5]{CrainicFernandes2004}, the monodromy group at a point of $S^2\times\{t\}$ is $\Z\,2t\,dt$. It is discrete for every $t$, but for $t\neq0$ its nonzero elements have length at least $2|t|$, with equality for the generators. Hence $r_{\mathcal N}(t)\to0$ as $t\to0$, the monodromy groups are not locally uniformly discrete at $t=0$, and $M$ is not integrable \cite[Theorem 2 and Remark 5]{CrainicFernandes2004}. The algebraic geometry of affine families of levels excludes this behaviour in Theorem \ref{YAMtEq5v}.

We now relate the groups $\Phi(H_x)$ to the Kirwan map, which gives a necessary condition for integrability. For a leaf $S$, let $\Lambda_S^{\mathrm{tor}}\subset\Lambda$ be the subgroup of the $m$ such that $\kappa_S(m)$ is a torsion class. Since $\Phi\colon H_2(S;\Z)\to\Lambda^*$ is the transpose of $\kappa_S$, its image is contained in the annihilator $(\Lambda_S^{\mathrm{tor}})^\perp\subset\Lambda^*$ of $\Lambda_S^{\mathrm{tor}}$. The leaf $S$ is a connected component of a smooth quasi-projective variety, so $H_2(S;\Q)$ is finite-dimensional, and the image of the transpose of $\kappa_S\otimes\Q$ is the annihilator of $\Lambda_S^{\mathrm{tor}}\otimes\Q$. Hence $\Phi(H_2(S;\Z))$ has finite index in $(\Lambda_S^{\mathrm{tor}})^\perp$.

If $\pi_1(S)$ is finite, then the Hurewicz map of the universal cover $\varphi\colon\widetilde S\to S$ is surjective in degree two, and $\varphi_*\colon H_2(\widetilde S;\Q)\to H_2(S;\Q)$ is surjective by the transfer. The spherical classes therefore span $H_2(S;\Q)$, and $\Phi(H_x)$ has finite index in $(\Lambda_S^{\mathrm{tor}})^\perp$ for $x\in S$. In particular, $\Phi(H_x)$ has finite index in $\Lambda^*$ if and only if $\kappa_S\otimes\Q$ is injective.

\begin{proposition}\label{YAMpKb4n}
Assume that $\cM_{\theta,0}$ has a connected component $C$ with finite fundamental group. Let $L$ be a connected open subset of a complex affine subspace of $\fL_v$ with direction $\vec L$ such that $\cM_\theta(L)$ is nonempty. If $\cM_\theta(L)$ is integrable, then $(\Lambda_C^{\mathrm{tor}})^\perp|_{\vec L}$ is discrete. In particular, if $\kappa_C\otimes\Q$ is injective, then $\cM_\theta(L)$ is integrable if and only if $\Lambda^*|_{\vec L}$ is discrete.
\end{proposition}

\begin{proof}
Let $x\in C$ and $\lambda\in L$. By Lemma \ref{YAMlSc3k} applied to $A=\fL_v$, there is a neighbourhood $W$ of $x$ in $\cM_\theta(\fL_v)$ such that $\Phi(H_x)\subset\Phi(H_y)$ for every $y\in W$. Since $\bar\mu(W)$ is a neighbourhood of $0$, there are $s\in\CC^\times$ and $y\in W$ with $\bar\mu(y)=s^2\lambda$. The dilation $\phi_{s^{-1}}$ of \eqref{YAMeDl3k} commutes with $G_v$, preserves $\theta$-stability and maps $Z_{s^2\lambda}$ onto $Z_\lambda$. It therefore induces a diffeomorphism from the leaf of $y$ onto a leaf of $\cM_{\theta,\lambda}$, covered by isomorphisms of the bundles $\mathcal L_m$. The image $y'\in\cM_\theta(L)$ of $y$ therefore satisfies $\Phi(H_{y'})=\Phi(H_y)\supset\Phi(H_x)$.

If $\cM_\theta(L)$ is integrable, then $\Phi(H_{y'})|_{\vec L}$ is discrete by Theorem \ref{YAMtEq5v}, and so is its subgroup $\Phi(H_x)|_{\vec L}$. By the paragraph above, $\Phi(H_x)$ has finite index $d$ in $(\Lambda_C^{\mathrm{tor}})^\perp$, so $d(\Lambda_C^{\mathrm{tor}})^\perp|_{\vec L}\subset\Phi(H_x)|_{\vec L}$ is discrete, and so is $(\Lambda_C^{\mathrm{tor}})^\perp|_{\vec L}$. If $\kappa_C\otimes\Q$ is injective, then $\Lambda_C^{\mathrm{tor}}=0$ and $(\Lambda_C^{\mathrm{tor}})^\perp=\Lambda^*$, and the converse is Theorem \ref{YAMtEq5v}.
\end{proof}

The Kirwan map is rationally injective for framed quivers whose dimension vector admits a simple representation at level zero, when $\theta$ is generic. The set $\Sigma_0$ of Crawley-Boevey is defined in \S\ref{YAMsTt6c}.

\begin{corollary}\label{YAMcHy5m}
Assume that $Q$ has a vertex $\infty$ without loops with $v_\infty=1$, that $v\in\Sigma_0$, and that $\theta$ is generic for $v$. Then $\cM_{\theta,0}$ is connected and $\kappa_{\cM_{\theta,0}}\otimes\Q$ is injective. If moreover $\pi_1(\cM_{\theta,0})$ is finite, then for every connected open subset $L$ of a complex affine subspace of $\fL_v$ with direction $\vec L$ such that $\cM_\theta(L)$ is nonempty, $\cM_\theta(L)$ is integrable if and only if $\Lambda^*|_{\vec L}$ is discrete.
\end{corollary}

\begin{proof}
Since $v\in\Sigma_0$, the variety $\mu^{-1}(0)$ is irreducible and contains a simple representation \cite[Theorem 1.2]{CrawleyBoevey2001}, which is $\theta$-stable for every $\theta$. Therefore $\mu^{-1}(0)^{\theta\text{-s}}$ is a nonempty open subset of an irreducible variety, and $M_0=\cM_{\theta,0}$ is irreducible, hence connected. Let $Y_0=\mu^{-1}(0)/\!\!/G_v$, so that $M_0$ is projective over $Y_0$ by \S\ref{YAMsNq7v}. As in \S\ref{YAMsFr2u}, the vertex $\infty$ plays the role of a framing, and $M_0$ is a smooth framed Nakajima quiver variety in the sense of \cite{BellamyCrawSchedler2026}. If $Q_0=\{\infty\}$, then $\fL_v=0$ and there is nothing to prove. Otherwise the framing is nonzero, because $v$ is a root and therefore has connected support. Recall that $v_i>0$ for every $i$ (\S\ref{YAMsCf1b}).

Let $m\in\Lambda$ be such that $c_1(\mathcal L_m)$ is a torsion class. The degree of $\mathcal L_m$ on a complete curve is the pairing of $c_1(\mathcal L_m)$ with its fundamental class, hence zero. This applies in particular to the curves contracted by the morphism $M_0\to Y_0$, so the class of $\mathcal L_m$ in the relative N\'eron--Severi space $N^1(M_0/Y_0)$ vanishes. Since $v\in\Sigma_0$, the chamber of $\theta$ satisfies \cite[Condition 3.3]{BellamyCrawSchedler2026} by \cite[Theorem 4.6]{BellamyCrawSchedler2026}, and \cite[Lemma 3.9(iv)]{BellamyCrawSchedler2026} applies. It shows that the class of $\mathcal L_m$ in $\operatorname{Pic}(M_0/Y_0)\otimes\Q$ vanishes.

Under the identification $\Lambda\cong\Z^{Q_0\setminus\{\infty\}}$ obtained by setting $g_\infty=1$, the map $m\mapsto\mathcal L_m$ is the linearization map of \cite[Definition 2.3]{BellamyCrawSchedler2026}, up to the sign convention for associated bundles, which does not affect its kernel. By \cite[Condition 3.3(1)]{BellamyCrawSchedler2026}, this map induces an isomorphism $\Lambda\otimes\Q\to\operatorname{Pic}(M_0/Y_0)\otimes\Q$. Hence $m\otimes1=0$, and $m=0$ because $\Lambda$ is free. It follows that $\kappa_{M_0}\otimes\Q$ is injective, and the last assertion follows from Proposition \ref{YAMpKb4n} with $C=M_0$.
\end{proof}

A finitely generated subgroup of a real vector space is discrete if and only if its rank equals the dimension of its real span, so the conditions of Theorem \ref{YAMtEq5v} can be checked on generators. If $\Phi(H_x)$ has finite index $d$ in $\Lambda^*$ for some $x\in\cM_\theta(L)$, then $\cM_\theta(L)$ is integrable if and only if $\Lambda^*|_{\vec L}$ is discrete. Since $d\Lambda^*\subset\Phi(H_x)$, the group $\Phi(H_x)|_{\vec L}$ is discrete if and only if $\Lambda^*|_{\vec L}$ is, and Theorem \ref{YAMtEq5v} applies in both directions.

For a curved submanifold $L\subset \fL_v$, Proposition \ref{YAMpMn5f} still computes the monodromy groups, and $\cM_\theta(L)$ is integrable if and only if these groups are locally uniformly discrete.

\begin{corollary}\label{YAMcOd6g}
If $|Q_0|=2$, then $\cM_\theta(L)$ is integrable for every connected embedded complex submanifold $L\subset \fL_v$ such that $\cM_\theta(L)$ is nonempty.
\end{corollary}

\begin{proof}
The space $\fL_v$ has dimension $1$. If $\dim L=1$, then $L$ is open in $\fL_v$, which is defined over $\Q$, and $\cM_\theta(L)$ is integrable by Theorem \ref{YAMtEq5v}. If $\dim L=0$, then $\cM_\theta(L)=\cM_{\theta,\lambda}$ is holomorphic symplectic. A holomorphic symplectic manifold is integrated by the disjoint union, over its connected components $S_c$, of the fundamental groupoids $(\widetilde S_c\times\widetilde S_c)/\pi_1(S_c)$. Its multiplicative holomorphic symplectic form is induced by $\pr_1^*\Omega_\lambda-\pr_2^*\Omega_\lambda$.
\end{proof}

Corollary \ref{YAMcOd6g} applies to the family of Proposition \ref{YAMpAd5h}, which joins $\Hilb^n(\CC^2)$ to the Calogero--Moser spaces, and to the family $\cM_\theta(\h)$ of Proposition \ref{YAMtCq3z} for $\Gamma=\Z/2$. Non-integrable central families therefore require $|Q_0|\geq3$.

\subsection{Integrability of semisimple decorations}\label{YAMsSs7d}

By the unfolding of \S\ref{YAMsUf1c}, the results above extend to decorations in which some vertices are semisimple.

\begin{lemma}\label{YAMlCv8p}
Let $\varphi\colon M'\to M$ be a surjective local Poisson diffeomorphism between regular Poisson manifolds, such that the restriction of $\varphi$ to every symplectic leaf of $M'$ is a covering map onto a symplectic leaf of $M$. Assume that the symplectic leaves of $M'$ are the connected components of the fibres of a submersion from $M'$ to a manifold. Then $M'$ is integrable if and only if $M$ is integrable.
\end{lemma}

\begin{proof}
Let $x'\in M'$, $x=\varphi(x')$, and let $S'$ and $S$ be the leaves of $x'$ and $x$. Since $\varphi$ is a local Poisson diffeomorphism, $d\varphi_{x'}$ maps $T_{x'}S'$ onto $T_xS$, so it induces isomorphisms $\nu_{x'}\cong\nu_x$ and $(d\varphi_{x'})^*\colon\nu_x^*\to\nu_{x'}^*$. The map $\varphi$ also pulls the leafwise symplectic form of $M$ back to that of $M'$. Since $\varphi|_{S'}\colon S'\to S$ is a covering map, $\varphi_*\colon\pi_2(S',x')\to\pi_2(S,x)$ is an isomorphism.

Let $\sigma'$ represent an element of $\pi_2(S',x')$, let $\sigma=\varphi\circ\sigma'$, and let $\sigma'_t$ be a deformation of $\sigma'$ through spheres in leaves of $M'$. Then $\varphi\circ\sigma'_t$ is a deformation of $\sigma$ through spheres in leaves of $M$, with transversal variation $d\varphi_{x'}(\operatorname{var}_\nu(\sigma'_t))$ and with the same areas. Hence $\langle\operatorname{area}'(\sigma'),u'\rangle=\langle\operatorname{area}'(\sigma),d\varphi_{x'}(u')\rangle$ for every transversal variation $u'$ of a deformation of $\sigma'$. Since the leaves of $M'$ are the components of the fibres of a submersion, every $u'\in\nu_{x'}$ is such a variation, by Lemma \ref{YAMlTr3c}. This gives $\operatorname{area}'(\sigma')=(d\varphi_{x'})^*\operatorname{area}'(\sigma)$, and \cite[Proposition 5]{CrainicFernandes2004} gives
\begin{align*}
\mathcal N_{x'}=(d\varphi_{x'})^*\mathcal N_{\varphi(x')}.
\end{align*}
Fix a metric on $T^*M$ and give $T^*M'$ the pulled back metric. Then $r_{\mathcal N}(x')=r_{\mathcal N}(\varphi(x'))$ for every $x'\in M'$. If $M$ is integrable, then $r_{\mathcal N}$ is positive and locally bounded below on $M$, so the same holds on $M'$ by continuity of $\varphi$. Hence $M'$ is integrable by \cite[Theorem 2 and Remark 5]{CrainicFernandes2004}. Conversely, assume that $M'$ is integrable and let $x\in M$. Choose $x'\in\varphi^{-1}(x)$ and an open neighbourhood $U'$ of $x'$ that $\varphi$ maps diffeomorphically onto an open neighbourhood $U$ of $x$. On $U$, we have $r_{\mathcal N}=r_{\mathcal N}\circ(\varphi|_{U'})^{-1}$, which is positive and bounded below near $x$. The same theorem then shows that $M$ is integrable.
\end{proof}

Let $Q_0=Q_0^{\mathrm{sc}}\sqcup Q_0^{\mathrm{ss}}$ be a partition of the vertices into scalar and semisimple vertices, with $Q_0^{\mathrm{ss}}$ nonempty. For $j\in Q_0^{\mathrm{ss}}$, let $\mathbf m^{(j)}=(m^{(j)}_1,\dots,m^{(j)}_{s_j})$ be a composition of $v_j$ with $s_j\ge2$ parts. Let
\begin{align*}
E=\Big\{(\lambda,\xi)\in\CC^{Q_0^{\mathrm{sc}}}\times\prod_{j\in Q_0^{\mathrm{ss}}}\CC^{s_j}:\sum_{i\in Q_0^{\mathrm{sc}}}v_i\lambda_i+\sum_{j\in Q_0^{\mathrm{ss}}}\sum_{k=1}^{s_j}m^{(j)}_k\xi_{j,k}=0\Big\},
\end{align*}
and let $E^\circ\subset E$ be the open subset where the numbers $\xi_{j,1},\dots,\xi_{j,s_j}$ are pairwise distinct for every $j\in Q_0^{\mathrm{ss}}$. For $(\lambda,\xi)\in E^\circ$, let $\cO_{\lambda,\xi}\subset\g_v^0$ be the $G_v$-orbit of the elements whose component at $i\in Q_0^{\mathrm{sc}}$ is $\lambda_i\id_{v_i}$ and whose component at $j\in Q_0^{\mathrm{ss}}$ is diagonalizable with eigenvalues $\xi_{j,1},\dots,\xi_{j,s_j}$ of multiplicities $m^{(j)}_1,\dots,m^{(j)}_{s_j}$. The union of these orbits is
\begin{align*}
\widehat D=\Big(\prod_{i\in Q_0^{\mathrm{sc}}}\CC\id_{v_i}\times\prod_{j\in Q_0^{\mathrm{ss}}}D_{\mathbf m^{(j)}}\Big)\cap\g_v^0.
\end{align*}
By \S\ref{YAMsDc2y}, $\widehat D$ is a decoration given vertex by vertex, since the classes $D_{\mathbf m^{(j)}}$ are stable under the addition of scalars. Let $S_{\mathbf m}=\prod_{j\in Q_0^{\mathrm{ss}}}S_{\mathbf m^{(j)}}$, which acts freely on $E^\circ$ by permuting the labels. By the charts of \S\ref{YAMsDc2y}, the eigenvalue functions form a holomorphic submersion $\widehat D\to E^\circ/S_{\mathbf m}$, which we call the spectral map. For a subset $L\subset E^\circ$, we write
\begin{align*}
N(L)=\bigcup_{(\lambda,\xi)\in L}\cO_{\lambda,\xi}\subset\widehat D.
\end{align*}
Whenever the image of $L$ in $E^\circ/S_{\mathbf m}$ is an embedded submanifold, for instance when $L$ is open in $E^\circ$, the set $N(L)$ is its preimage under the spectral map, hence an embedded submanifold of $\widehat D$ and a decoration. If moreover $L$ maps injectively to $E^\circ/S_{\mathbf m}$, then distinct points of $L$ give distinct orbits $\cO_{\lambda,\xi}$.

Let $Q'$ be the quiver obtained from $Q$ by attaching at every $j\in Q_0^{\mathrm{ss}}$ a leg of type $A$ with $s_j-1$ vertices, as in \S\ref{YAMsUf1c}. For the enlarged quiver $Q'$, use the vector $v'$ and the stability parameter $\theta'=(\theta,0)$ from Proposition \ref{YAMpUf3w}. The vertices of $Q'$ are the vertices of $Q$ and the vertices $[j,k]$ for $j\in Q_0^{\mathrm{ss}}$ and $1\le k\le s_j-1$. Consider the linear map $E\to\CC^{Q'_0}$, $(\lambda,\xi)\mapsto\lambda'$, given by
\begin{align*}
\lambda'_i=\lambda_i\quad(i\in Q_0^{\mathrm{sc}}),\qquad\lambda'_j=\xi_{j,1}\quad(j\in Q_0^{\mathrm{ss}}),\qquad\lambda'_{[j,k]}=\xi_{j,k+1}-\xi_{j,k}\quad(1\le k\le s_j-1).
\end{align*}
It is injective, with inverse given by \eqref{YAMeUf4x}, and its image is $\fL_{v'}$. The dimension at $[j,k]$ is $r^{(j)}_k=m^{(j)}_{k+1}+\dots+m^{(j)}_{s_j}$, so the coefficient of $\xi_{j,l}$ in $\lambda'\cdot v'$ is $v_j-r^{(j)}_1=m^{(j)}_1$ for $l=1$ and $r^{(j)}_{l-1}-r^{(j)}_l=m^{(j)}_l$ for $l\ge2$. Thus $\lambda'\cdot v'$ is the left-hand side of the equation defining $E$, and both spaces have dimension $|Q'_0|-1$.

We identify $E$ with $\fL_{v'}$ by this map, and we write $L'$ for the image of a subset $L\subset E$. By \S\ref{YAMsCf1b}, $\Lambda'^*$ is generated by the restrictions of the coordinates $\lambda'_i$. Under the identification, these restrictions generate the same subgroup of $\Hom_\CC(E,\CC)$ as the coordinates $\lambda_i$, $i\in Q_0^{\mathrm{sc}}$, and $\xi_{j,k}$.

\begin{corollary}\label{YAMcSs4q}
Let $L$ be a connected open subset of a complex affine subspace of $E$ with direction $\vec L$, contained in $E^\circ$, such that $N(L)$ is an embedded submanifold of $\g_v^0$ and $\cM_\theta(v,N(L))$ is nonempty. Then $\cM_\theta(v,N(L))$ is a regular holomorphic Poisson manifold whose symplectic leaves are the connected components of the quiver varieties $\mu^{-1}(\cO_{\lambda,\xi})^{\theta\text{-s}}/PG_v$, for $(\lambda,\xi)\in L$. It is integrable if and only if $\Phi'(H_{x'})|_{\vec L}$ is discrete for every $x'\in\cM_{\theta'}(L')$, where $\Phi'$ is the map $\Phi$ for $(Q',v')$. In particular, it is integrable if the subgroup of $\Hom_\CC(\vec L,\CC)$ generated by the restrictions of the coordinates $\lambda_i$, $i\in Q_0^{\mathrm{sc}}$, and $\xi_{j,k}$, $j\in Q_0^{\mathrm{ss}}$, is discrete, for instance when $\vec L$ is defined over $\Q$ in these coordinates.
\end{corollary}

\begin{proof}
The first assertion is Theorem \ref{YAMtBq2y}, since the orbits $\cO_{\lambda,\xi}$ have constant dimension. Apply Proposition \ref{YAMpUf3w} at the vertices of $Q_0^{\mathrm{ss}}$ one after the other. At each step, use the scalar decorations $\CC\id$ at the vertices of the legs already attached, and restrict to the open conditions on the levels of the legs that define the sets $N'^0_U$. These conditions define invariant open subsets, so each step restricts the covering of Proposition \ref{YAMpUf3w} to the preimage of an invariant open subset, which is again a principal covering with the same description of orbit reductions and leaves. Let $L''$ be the image of $E^\circ$ in $\fL_{v'}$. The map $[(x,w)]\mapsto[x]$ is then a holomorphic Poisson finite covering map from the central family $\cM_{\theta'}(L'')$ of $(Q',v')$ onto $\cM_\theta(v,\widehat D)$. For $\lambda'\in L''$ corresponding to $(\lambda,\xi)$, it restricts to a biholomorphism from the quiver variety $\cM_{\theta',\lambda'}$ onto $\mu^{-1}(\cO_{\lambda,\xi})^{\theta\text{-s}}/PG_v$. The preimage of the Poisson submanifold $\cM_\theta(v,N(L))$ of $\cM_\theta(v,\widehat D)$ is an embedded submanifold of $\cM_{\theta'}(L'')$. It contains $\cM_{\theta'}(L')$, an embedded submanifold of the same dimension, which is therefore open in this preimage. As a consequence, the restriction
\begin{align*}
\varphi\colon\cM_{\theta'}(L')\too\cM_\theta(v,N(L))
\end{align*}
is a local Poisson diffeomorphism. It is surjective, because for $(\lambda,\xi)\in L$ the fibre of $\cM_{\theta'}(L')$ over the corresponding level is mapped onto $\mu^{-1}(\cO_{\lambda,\xi})^{\theta\text{-s}}/PG_v$. It maps every leaf of $\cM_{\theta'}(L')$ biholomorphically onto a leaf of $\cM_\theta(v,N(L))$. The leaves of $\cM_{\theta'}(L')$ are the connected components of the fibres of the level map, which is a submersion. The map $\varphi$ is also a local Poisson diffeomorphism for the real Poisson structures $4\operatorname{Re}\Pi$, which have the same leaves (\S\ref{YAMsRh8e}). By Lemma \ref{YAMlCv8p} applied to these real Poisson structures, and by \cite[Theorem 3.22 and Proposition 2.6]{LaurentGengouxStienonXu2009}, $\cM_\theta(v,N(L))$ is integrable if and only if $\cM_{\theta'}(L')$ is integrable. Theorem \ref{YAMtEq5v} for $(Q',v',\theta')$ then gives the criterion. The last assertion follows from $\Phi'(H_{x'})\subset\Lambda'^*$ and the description of $\Lambda'^*$ above.
\end{proof}

Take for instance the Jordan quiver with $v=n\ge2$ and one semisimple vertex with $\mathbf m=(n-1,1)$, as in Example \ref{YAMxKs3m}. Then $E$ is a line defined over $\Q$, $E^\circ$ is $E$ minus the origin, and $N(E^\circ)$ is the decoration $D$ of Proposition \ref{YAMpKk6r}. By Corollary \ref{YAMcSs4q}, the Kazhdan--Kostant--Sternberg family is integrable.

\section{Kleinian families}\label{YAMsKl4e}

In this section, we prove Theorem \ref{YAMtFq6w}. The main step is that $\Phi$ maps the spherical classes of every leaf onto the root lattice. We then treat curved families of levels and describe the symplectic groupoids of the families $X_a$. We end with a noncentral decoration of the quiver of type $D_4$, whose monodromy groups are computed by Theorem \ref{YAMtGm7w}.

\subsection{Spherical classes and the root lattice}\label{YAMsKf8d}

Fix a McKay quiver as in \S\ref{YAMsMc6t} and generic $\theta$. Let $\cM_\theta$ and $\bar\mu\colon\cM_\theta\to\h$ be as in \S\ref{YAMsMk1e}. By Proposition \ref{YAMtCq3z}, its leaves are the connected fibres $\cM_{\theta,\lambda}$.

We first identify the lattice $\Lambda=\h\cap\Z^{Q_0}$ and its dual. Since $\delta_0=1$, every $m\in\Lambda$ satisfies $m=\sum_{i\ge1}m_im^{(i)}$, where
\begin{align*}
m^{(i)}=e_i-\delta_ie_0,\qquad i=1,\dots,r.
\end{align*}
Hence the vectors $m^{(1)},\dots,m^{(r)}$ form a $\Z$-basis of $\Lambda$. For $i,j\ge1$ we have $e_j\cdot m^{(i)}=1$ if $i=j$ and $0$ otherwise. The map $\alpha\mapsto(m\mapsto\alpha\cdot m)$ therefore induces an isomorphism $\Z^{Q_0}/\Z\delta\cong\Lambda^*$ that sends $e_1,\dots,e_r$ to the dual basis of $(m^{(i)})$. Since $e_i$ restricts to the coordinate $\lambda\mapsto\lambda_i$ on $\h$, the lattice $\Lambda^*$ is the root lattice $Q_{\mathrm{fin}}=\Z e_1\oplus\dots\oplus\Z e_r$ of the finite root system, and $e_0$ restricts to minus the highest root.

\begin{proposition}\label{YAMpMk7h}
For every $x\in\cM_\theta$, we have $\Phi(H_x)=Q_{\mathrm{fin}}$.
\end{proposition}

\begin{proof}
By \S\ref{YAMsMc6t}, the leaf $\cM_{\theta,0}$ is simply connected and $H_2(\cM_{\theta,0};\Z)\cong\Z^r$ is spanned by the classes of the exceptional curves, which are spheres. It follows that $H_x=H_2(\cM_{\theta,0};\Z)$ for every $x\in\cM_{\theta,0}$.

Since $\cM_{\theta,0}$ is simply connected, $H^2(\cM_{\theta,0};\Z)=\Hom(H_2(\cM_{\theta,0};\Z),\Z)$, and the Kirwan map $\kappa\colon\Lambda\to H^2(\cM_{\theta,0};\Z)$ is an isomorphism by \S\ref{YAMsRh8e}. By definition, $\Phi(\sigma)(m)=\langle\kappa(m),\sigma\rangle$, so $\Phi\colon H_2(\cM_{\theta,0};\Z)\to\Lambda^*$ is the transpose of $\kappa$ under this identification. Hence $\Phi$ is an isomorphism, and $\Phi(H_x)=\Lambda^*=Q_{\mathrm{fin}}$ for every $x\in\cM_{\theta,0}$.

Let $x\in\cM_{\theta,0}$. By Lemma \ref{YAMlSc3k}(1), applied to $A=\h$, there is a neighbourhood $W$ of $x$ in $\cM_\theta$ with $Q_{\mathrm{fin}}=\Phi(H_x)\subset\Phi(H_y)\subset\Lambda^*=Q_{\mathrm{fin}}$ for every $y\in W$. The group $\Phi(H_y)$ only depends on the leaf of $y$, and the leaves are the fibres of $\bar\mu$. Thus $\Phi(H_y)=Q_{\mathrm{fin}}$ on the fibres over the neighbourhood $V=\bar\mu(W)$ of $0$.

Finally, let $\lambda\in\h$ and choose $s\in\CC^\times$ with $s^{-2}\lambda\in V$. As in the proof of Proposition \ref{YAMpKb4n}, the dilation $\phi_s$ of \eqref{YAMeDl3k} induces a diffeomorphism $\cM_{\theta,s^{-2}\lambda}\to\cM_{\theta,\lambda}$ covered by isomorphisms of the bundles $\mathcal L_m$. Therefore $\Phi(H_y)=Q_{\mathrm{fin}}$ for every $y\in\cM_{\theta,\lambda}$.
\end{proof}

For $\Gamma=\Z/(r+1)$, the family is given by explicit equations, and the spherical classes are represented by explicit spheres. We use the notation of Proposition \ref{YAMpCy6k}, so that $s_k(\lambda)=\lambda_1+\dots+\lambda_k$, with $s_0=0$, and $P_\lambda(z)=\prod_{k=0}^r(z-s_k(\lambda))$. Since $x$ now denotes a coordinate, we write $p$ for the points of the central families in the rest of this section. Let
\begin{align*}
\h^\circ&=\{\lambda\in\h:s_j(\lambda)\neq s_k(\lambda)\text{ for }j\neq k\},\\
X^\circ&=\big\{(x,y,z,\lambda)\in\CC^3\times\h^\circ:xy=P_\lambda(z)\big\},
\end{align*}
and for $\lambda\in\h^\circ$ let $S_\lambda\subset\CC^3$ be the surface $xy=P_\lambda(z)$. Since $s_k-s_j=\lambda_{j+1}+\dots+\lambda_k$ for $j<k$, the open set $\h^\circ$ is the complement of the hyperplanes $\lambda\cdot\alpha=0$ for the positive roots $\alpha$ of type $A_r$.

\begin{proposition}\label{YAMpCy8j}
Let $\Gamma=\Z/(r+1)$ and let $\theta\in\Z^{Q_0}$ with $\theta\cdot\delta=0$.
\begin{enumerate}
\item The functions $(x,y,z,\lambda)$ induce an isomorphism of holomorphic Poisson manifolds $\cM_\theta(\h^\circ)\cong X^\circ$, where $X^\circ$ carries the brackets \eqref{YAMeCy7m}. It maps $\cM_{\theta,\lambda}$ onto $S_\lambda$, and each $S_\lambda$ is connected.
\item The holomorphic symplectic form of $S_\lambda$ is
\begin{align}\label{YAMeSf9k}
\Omega_\lambda=\frac{dx\wedge dz}{x}=-\frac{dy\wedge dz}{y}=\frac{dx\wedge dy}{\frac{\partial P_\lambda}{\partial z}(z)},
\end{align}
where each expression is valid on the open set where its denominator does not vanish.
\end{enumerate}
\end{proposition}

\begin{proof}
For (1), let $(a_k,a_k^*)_k$ be a representation with level $\lambda\in\h^\circ$, and let $u_k=a_ka_k^*$. By \eqref{YAMeMq1y}, $\lambda_k=u_{k-1}-u_k$, so $u_k=z-s_k(\lambda)$ with $z=u_0$, and at most one $u_k$ vanishes. The arrows $a_k,a_k^*$ with $u_k\neq0$ are nonzero and connect all the vertices of the cycle in both directions, which makes the representation simple, hence $\theta$-stable for every $\theta$.

The group $PG_\delta$ is identified with the torus $\{h\in(\CC^\times)^{r+1}:\prod_kh_k=1\}$ through $h_k=g_{k+1}g_k^{-1}$, acting by $a_k\mapsto h_ka_k$ and $a_k^*\mapsto h_k^{-1}a_k^*$. Fix $(x,y,z,\lambda)\in X^\circ$. Its fibre $F$ consists of representations satisfying $a_ka_k^*=z-s_k(\lambda)$ for every $k$, $\prod_ka_k=x$ and $\prod_ka_k^*=y$. If $x\neq0$, then all $a_k$ are nonzero and $a_k^*=(z-s_k(\lambda))/a_k$. Hence $F$ is parametrized by the tuples $(a_k)\in(\CC^\times)^{r+1}$ with $\prod_ka_k=x$, because the condition $\prod_ka_k^*=y$ is equivalent to $xy=P_\lambda(z)$. The case $y\neq0$ is symmetric. If $x=y=0$, then $P_\lambda(z)=0$, so $z=s_l(\lambda)$ for a unique $l$, and the relations force $a_l=a_l^*=0$ and $a_k\neq0\neq a_k^*$ for $k\neq l$. Then $F$ is parametrized by $(a_k)_{k\neq l}\in(\CC^\times)^r$. In each case $F$ is nonempty and $PG_\delta$ acts on it simply transitively.

It follows that the map $\cM_\theta(\h^\circ)\to X^\circ$ induced by $(x,y,z,\lambda)$ is a holomorphic bijection. The partial derivatives $y$, $x$, $-\frac{\partial P_\lambda}{\partial z}(z)$ of $xy-P_\lambda(z)$ do not vanish simultaneously on $X^\circ$, because $P_\lambda$ has simple roots. Hence $X^\circ$ is a complex manifold of dimension $r+2=\dim\cM_\theta(\h^\circ)$, and the bijection is a biholomorphism. By the proof of Theorem \ref{YAMtBq2y}, the brackets of the invariant functions $x$, $y$, $z$ and $\lambda_k$ in $\cM_\theta(\h^\circ)$ are their brackets in $\Rep(\bar Q,\delta)$, which are \eqref{YAMeCy7m} by the proof of Proposition \ref{YAMpCy6k}. These differentials span the cotangent spaces of $X^\circ$, so this biholomorphism is Poisson. Finally, $z\colon S_\lambda\to\CC$ is an open surjection whose fibres are the connected conics $xy=c$, so $S_\lambda$ is connected. This proves (1).

For (2), on the open set $\{x\neq0\}$ of $S_\lambda$, the functions $(z,x)$ are coordinates, and a form $f\,dz\wedge dx$ gives $\{z,x\}=1/f$ with the conventions of \S\ref{YAMsRh8e}. Since $\{z,x\}=-x$, we get $\Omega_\lambda=dx\wedge dz/x$. In the same way, $\{z,y\}=y$ and $\{x,y\}=\frac{\partial P_\lambda}{\partial z}(z)$ give the other two expressions. They agree on the overlaps because $x\,dy+y\,dx=\frac{\partial P_\lambda}{\partial z}(z)\,dz$ on $S_\lambda$, and the three open sets cover $S_\lambda$ because $P_\lambda$ has simple roots.
\end{proof}

\begin{remark}\label{YAMrSp5e}
The spherical classes of the leaves $S_\lambda$, $\lambda\in\h^\circ$, can be represented by explicit spheres, on which Proposition \ref{YAMpPd3d} can be checked independently of the Kirwan map. Let $j\neq k$ be such that no $s_l$ with $l\notin\{j,k\}$ lies on the segment $[s_j,s_k]\subset\CC$, put $P_{jk}(\tau)=P_\lambda(s_j+\tau(s_k-s_j))/\tau$, and let $\rho$ be a continuous square root of $\tau P_{jk}(\tau)$ on $[0,1]$, smooth on $(0,1)$. Let $\Sigma_{jk}\subset S_\lambda$ be the image of
\begin{align*}
[0,1]\times\R/2\pi\Z\too S_\lambda,\qquad(\tau,\varphi)\longmapsto\big(\rho(\tau)e^{i\varphi},\ \rho(\tau)e^{-i\varphi},\ s_j+\tau(s_k-s_j)\big),
\end{align*}
oriented by $d\tau\wedge d\varphi$, i.e. the set of points of $S_\lambda$ with $z\in[s_j,s_k]$ and $|x|=|y|$. Near the pole $(0,0,s_j)$, the functions $(x,y)$ are coordinates on $S_\lambda$, and $\Sigma_{jk}$ is the graph $y=\bar x\,P_{jk}(\tau)/|P_{jk}(\tau)|$, where $\tau$ is the smooth function of $|x|^2$ defined by $|x|^2=\tau|P_{jk}(\tau)|$, since $P_{jk}(0)\neq0$. The same holds near the other pole, and on $\tau\in(0,1)$ the parametrization is an injective immersion. Hence $\Sigma_{jk}$ is a smoothly embedded sphere. On $\tau\in(0,1)$, \eqref{YAMeSf9k} gives $\frac{dx}{x}\wedge dz=-i(s_k-s_j)\,d\tau\wedge d\varphi$, so
\begin{align*}
\int_{\Sigma_{jk}}\Omega_\lambda=-2\pi i\,\big(s_k(\lambda)-s_j(\lambda)\big).
\end{align*}
The condition on the segment is open in $\lambda$, so Proposition \ref{YAMpPd3d} gives $\Phi(\Sigma_{jk})=\varepsilon_k-\varepsilon_j$, where $\varepsilon_k\in\Lambda^*$ is the form $\lambda\mapsto s_k(\lambda)$. Ordering $s_0(\lambda),\dots,s_r(\lambda)$ lexicographically by real and imaginary parts, consecutive numbers are joined by such segments, and the corresponding classes generate $Q_{\mathrm{fin}}$. This recovers $\Phi(H_p)=Q_{\mathrm{fin}}$ on $\h^\circ$ without the Kirwan map. The spheres $\Sigma_{jk}$ are the vanishing cycles of the Milnor fibre $S_\lambda$ of the singularity $xy=z^{r+1}$.
\end{remark}

\subsection{Affine families of levels}\label{YAMsLf3w}

We now deduce Theorem \ref{YAMtFq6w} from Proposition \ref{YAMpMk7h} and Theorem \ref{YAMtEq5v}.

\begin{proof}[\normalfont\bfseries Proof of Theorem \ref{YAMtFq6w}]
The leaves of $\cM_\theta(L)$ are leaves of $\cM_\theta$, and the bundles $\mathcal L_m$ on $\cM_\theta(L)$ are restrictions of those on $\cM_\theta$. Proposition \ref{YAMpMk7h} thus gives $\Phi(H_p)=Q_{\mathrm{fin}}$ for every $p\in\cM_\theta(L)$. By Theorem \ref{YAMtEq5v}, $\cM_\theta(L)$ is integrable if and only if $Q_{\mathrm{fin}}|_{\vec L}$ is discrete in $\Hom_\CC(\vec L,\CC)$.

Let $\Gamma=\Z/3$, let $a\in\CC\setminus\{0,-1\}$, and let $L=\{(-(1+a)t,t,at):t\in\CC^\times\}$, which is open in the line $\vec L=\CC(-(1+a),1,a)$. For $\lambda=(-(1+a)t,t,at)$ we get $s_0=0$, $s_1=t$ and $s_2=(1+a)t$. They are pairwise distinct, because $t\neq0$ and $a\notin\{0,-1\}$, so $L\subset\h^\circ$. Since $t=\lambda_1$ and $P_\lambda(z)=z(z-t)(z-(1+a)t)$, Proposition \ref{YAMpCy8j}(1) identifies $\cM_\theta(L)$ with the Poisson manifold
\begin{align}\label{YAMeXa5q}
X_a=\big\{(x,y,z,t)\in\CC^3\times\CC^\times:xy=z(z-t)(z-(1+a)t)\big\}
\end{align}
of Theorem \ref{YAMtFq6w}, with the Casimir function $t$ and the brackets \eqref{YAMeCy7m}. In the coordinate $t$ of $\vec L$, the simple roots $e_1$ and $e_2$ restrict to $t\mapsto t$ and $t\mapsto at$. The group $Q_{\mathrm{fin}}|_{\vec L}$ is therefore identified with the subgroup $\Z+a\Z$ of $\CC$. If $a=k/l\in\Q$ with $l>0$ and $k,l$ coprime, this group equals $l^{-1}\Z$. If $a$ is real and irrational, the pigeonhole principle applied to the fractional parts of $0,a,\dots,Na$ gives nonzero elements $na-k$ with $|na-k|\le 1/N$, for each positive integer $N$. The group is then not discrete. If $a$ is not real, the real-linear map $(u,v)\mapsto u+va$ from $\R^2$ to $\CC$ is an isomorphism, and the group is the image of the lattice $\Z^2$. This proves the criterion $a\notin\R\setminus\Q$.
\end{proof}

\begin{corollary}\label{YAMvFourConstruct}
The hypersurfaces $X_a$ form a smooth algebraic family of holomorphic Poisson manifolds over $\CC\setminus\{0,-1\}$. The set of parameters for which $X_a$ is integrable is not constructible.
\end{corollary}

\begin{proof}
Take equation \eqref{YAMeXa5q} with $a$ variable and $t\ne0$. The partial derivatives with respect to $x,y,z$ do not vanish simultaneously on this family, since $P_t(z)=z(z-t)(z-(1+a)t)$ has simple roots.

The brackets of Theorem \ref{YAMtFq6w}, with $a$ and $t$ central, define a Poisson bracket on $\CC[x,y,z,t,a]$, since the Jacobi identity for $x,y,z$ reads $\{x,-y\}+\{y,-x\}+\{z,\frac{\partial P_t}{\partial z}(z)\}=0$. The polynomial $xy-P_t(z)$ is a Casimir function, so this bracket descends to the coordinate ring of the family.

By Theorem \ref{YAMtFq6w}, the integrable parameters and their complement are both infinite. Since constructible subsets of a complex irreducible algebraic curve are finite or cofinite, the integrable locus is not constructible in this base.
\end{proof}

For $L=\h$, Theorem \ref{YAMtFq6w} shows that the universal Poisson deformation $\cM_\theta\to\h$ of the minimal resolution (\S\ref{YAMsMk1e}) is integrable. In coordinates, the criterion reads as follows.

\begin{corollary}\label{YAMcLn6t}
Let $\Gamma$, $Q$, $\h$ and $\theta$ be as in Theorem \ref{YAMtFq6w}, let $u^{(1)},\dots,u^{(d)}$ be a basis of a complex subspace $\vec L\subset\h$, and let $L$ be a connected open subset of an affine subspace with direction $\vec L$. Then $\cM_\theta(L)$ is integrable if and only if the vectors
\begin{align*}
\big(u_i^{(1)},\dots,u_i^{(d)}\big)\in\CC^d,\qquad i\in Q_0,
\end{align*}
generate a discrete subgroup of $\CC^d$. In particular, if $d=1$ and $u=u^{(1)}$, then $\cM_\theta(L)$ is integrable if and only if $\Z u_0+\dots+\Z u_r$ is a discrete subgroup of $\CC$, i.e. if and only if its rank equals the real dimension of $\R u_0+\dots+\R u_r$.
\end{corollary}

\begin{proof}
The map $\Hom_\CC(\vec L,\CC)\to\CC^d$, $\varphi\mapsto(\varphi(u^{(1)}),\dots,\varphi(u^{(d)}))$, is a linear isomorphism, and it sends the restriction of the simple root $e_i$ to $(u_i^{(1)},\dots,u_i^{(d)})$ for $i\ge1$. The vector of the vertex $0$ is minus the sum of the vectors of the vertices $i\ge1$ weighted by $\delta_i$, because $u^{(l)}\cdot\delta=0$. Thus the image of $Q_{\mathrm{fin}}|_{\vec L}$ is the subgroup generated by the vectors of all the vertices, and the first assertion follows from Theorem \ref{YAMtFq6w}. The last assertion is the rank criterion for discreteness of \S\ref{YAMsIg4q}.
\end{proof}

We return to the family $X_a$ of \eqref{YAMeXa5q}. By Proposition \ref{YAMpMk7h}, each leaf $S_\lambda$ contains spherical classes with images $e_1$ and $e_2$ under $\Phi$, and with periods $-2\pi i\,t$ and $-2\pi i\,at$ by Proposition \ref{YAMpPd3d}. For $a\notin\R$, these classes are represented by the spheres $\Sigma_{01}$ and $\Sigma_{12}$ of Remark \ref{YAMrSp5e}, whose segments $[0,t]$ and $[t,(1+a)t]$ in the $z$-plane are not collinear. By Proposition \ref{YAMpMn5f}, the monodromy group at every point $p$ is, in the coordinate $t$ of $\vec L$,
\begin{align*}
\mathcal N_p=\big\{t\mapsto\operatorname{Re}\big(2\pi i(k+la)\,t\big):k,l\in\Z\big\}.
\end{align*}
For $a\in\R\setminus\Q$, the two periods have an irrational real ratio, and each monodromy group is dense in a real line of the conormal space.

\begin{center}
\begin{tikzpicture}
\begin{scope}
\node[qd=mtone] (b0) at (90:1.25) {};
\node[qd=mtone] (b1) at (-30:1.25) {};
\node[qd=mtone] (b2) at (210:1.25) {};
\node[qn=mtone,above=3pt] at (b0) {$1$};
\node[qlab,right=3pt] at (b0) {$0$};
\node[qn=mtone,below=3pt] at (b1) {$1$};
\node[qlab,right=3pt] at (b1) {$1$};
\node[qn=mtone,below=3pt] at (b2) {$1$};
\node[qlab,left=3pt] at (b2) {$2$};
\foreach \u/\w in {b0/b1,b1/b2,b2/b0}{
  \draw[mid] (\u) to[bend left=20] (\w);
  \draw[mid] (\w) to[bend left=20] (\u);
}
\node[qlab] at (0,-1.6) {$\lambda=(-(1+a)t,\,t,\,at)$};
\end{scope}
\begin{scope}[xshift=4.4cm,yshift=-0.35cm]
\draw[black!35,line width=0.4pt] (-0.9,-0.9) rectangle (3.7,1.75);
\node[qlab,anchor=south east] at (3.65,-0.85) {$z$};
\coordinate (s0) at (0,0);
\coordinate (s1) at (1.25,0.95);
\coordinate (s2) at (2.9,0.25);
\draw[black!60,line width=0.9pt] (s0) -- node[font=\scriptsize,above left=-1pt]{$\Sigma_{01}$} (s1);
\draw[black!60,line width=0.9pt] (s1) -- node[font=\scriptsize,above right=-1pt]{$\Sigma_{12}$} (s2);
\node[qd] at (s0) {};
\node[qd] at (s1) {};
\node[qd] at (s2) {};
\node[qlab,anchor=north] at ($(s0)+(0,-0.08)$) {$0$};
\node[qlab,anchor=south] at ($(s1)+(0,0.08)$) {$t$};
\node[qlab,anchor=north] at ($(s2)+(0,-0.08)$) {$(1+a)t$};
\end{scope}
\end{tikzpicture}
\end{center}

\begin{lemma}\label{YAMvFourProduct}
Let $a\in\CC\setminus\{0,-1\}$ and let $S_1=\{(x',y',z')\in\CC^3:x'y'=z'(z'-1)(z'-1-a)\}$ be the fibre of $X_a$ over $t=1$, with symplectic form $\Omega_1$ and Poisson bivector $\Pi_1$. The map
\begin{align*}
S_1\times\CC^\times\too X_a,\qquad(x',y',z',t)\longmapsto(tx',t^2y',tz',t),
\end{align*}
is a biholomorphism over $\CC^\times$. It pulls the leafwise symplectic form of $X_a$ back to $t\,\Omega_1$, and the Poisson bivector of $X_a$ back to $t^{-1}\Pi_1$.
\end{lemma}

\begin{proof}
Both sides of the equation of $X_a$ are multiplied by $t^3$, so the map is a biholomorphism with inverse $(x,y,z,t)\mapsto(x/t,y/t^2,z/t,t)$. At fixed $t$, it pulls $\Omega_t=dx\wedge dz/x$ back to $t\,dx'\wedge dz'/x'=t\,\Omega_1$. Hence the Poisson bivector of $X_a$ is $t^{-1}\Pi_1$.
\end{proof}

In the coordinate $s=t^{-1}$, the Poisson bivector of $X_a\cong S_1\times\CC^\times$ is $s\,\Pi_1$. This is the holomorphic analogue, over $s\neq0$, of the Heisenberg--Poisson manifold of $(S_1,\Omega_1)$, which in the real case is integrable if and only if the group of spherical periods of the symplectic form is a multiple of $\Z$ \cite[Corollary 6]{CrainicFernandes2004}. By Proposition \ref{YAMpPd3d}, the spherical periods of $\Omega_1$ form the group $-2\pi i(\Z+a\Z)$, and Theorem \ref{YAMtFq6w} says that $X_a$ is integrable exactly when this group is discrete in $\CC$.

\begin{remark}\label{YAMrNm4k}
The non-integrability of $X_a$ is a property of the Poisson structure obtained by reduction, and not of the underlying family of complex surfaces. Since $t$ is a Casimir function, $t\,\Pi$ is a holomorphic Poisson structure on $X_a$ with the same leaves. Under the isomorphism $X_a\cong S_1\times\CC^\times$, it is the product of the Poisson structure $\Pi_1$ of $S_1$ with the zero Poisson structure of $\CC^\times$. This product is integrable for every $a$.
\end{remark}

In the next example, $\Phi(H_p)$ is strictly smaller than $\Lambda^*$ although the monodromy groups are nonzero, and $\cM_\theta(L)$ is integrable although $\Lambda^*|_{\vec L}$ is not discrete.

\begin{example}\label{YAMxPd2v}
Let $Q$ be the quiver with vertices $0,1,2,3$, arrows $a_0\colon0\to1$, $a_1\colon1\to2$, $a_2\colon2\to0$ and $b\colon2\to3$, and let $v=(1,1,1,1)$. Then $q(v)=0$ and $p(v)=1$. Let $\beta\in\R\setminus\Q$, $\vec L=\CC(-2,1,1-\beta,\beta)\subset \fL_v$ and $L=\vec L\setminus\{0\}$. For $\lambda=t(-2,1,1-\beta,\beta)$ with $t\neq0$, the sums $\lambda\cdot\alpha$ over the vectors $\alpha\in\{0,1\}^{Q_0}$ with $0\neq\alpha\neq v$ are, up to sign, $t$ times one of the nonzero numbers
\begin{align*}
-2,\quad1,\quad\beta,\quad1-\beta,\quad1+\beta,\quad2-\beta.
\end{align*}
It follows that every representation in $\mu^{-1}(\lambda)$ is simple, hence $\theta$-stable for every $\theta$.

The component $\mu_3=bb^*=\beta t$ forces $b\neq0$. Hence the slice $\{b=1\}\cap\mu^{-1}(L)$ meets every $G_v$-orbit in $\mu^{-1}(L)$. The stabilizer inside $G_v$ consists of the elements satisfying $g_3=g_2$, which we identify with the group $G_\delta$ of the cyclic quiver $\widetilde A_2$ on the vertices $0,1,2$. On the slice, $db=0$, so the restriction of $\Omega$ is the symplectic form of $\Rep(\widetilde A_2,\delta)$. The moment map of $\widetilde A_2$ at the vertex $2$ is $\mu_2+\mu_3$, because $\mu_2=a_1a_1^*-a_2^*a_2-b^*b$ and $\mu_3=bb^*$ with $b=1$. Thus the inclusion of the slice induces a holomorphic bijection from the family of $\widetilde A_2$ quiver varieties at the levels
\begin{align*}
(\lambda_0,\lambda_1,\lambda_2+\lambda_3)=(-2t,t,t),\qquad t\in\CC^\times,
\end{align*}
onto $\cM_\theta(L)$. This bijection is biholomorphic, because both sides are complex manifolds of dimension $3$. The functions $x=a_0a_1a_2$, $y=a_0^*a_1^*a_2^*$, $z=a_0a_0^*$ and $t=\lambda_1$ are $G_v$-invariant functions on $\Rep(\bar Q,v)$ that do not involve $b$ and $b^*$. Their brackets in $\cM_\theta(L)$, computed by \eqref{YAMeBr1k}, are therefore given by \eqref{YAMeCy7m} with $P_\lambda(z)=z(z-t)(z-2t)$. By Proposition \ref{YAMpCy8j}(1), $(x,y,z,t)$ is a Poisson isomorphism from $\cM_\theta(L)$ onto the Poisson manifold $X_1$ of \eqref{YAMeXa5q}. This manifold is integrable by Theorem \ref{YAMtFq6w}, and its monodromy groups $\mathcal N_p$, computed above, are nonzero.

On the other hand, $\Lambda^*|_{\vec L}$ contains the restrictions of the coordinates $\lambda_1$ and $\lambda_3$, which are the forms $t\mapsto t$ and $t\mapsto\beta t$, so it is not discrete. Since $b\mapsto g_3bg_2^{-1}$, the arrow $b$ is a nowhere vanishing section of $\mathcal L_{e_3-e_2}$. In particular, $e_3-e_2\in\Lambda_S^{\mathrm{tor}}$ for every leaf $S$. Hence $\Phi(H_p)$ annihilates $e_3-e_2$, and $\Phi(H_p)\neq\Lambda^*$ for every $p\in\cM_\theta(L)$.
\end{example}

Corollary \ref{YAMcLn6t} applies to every McKay quiver. We illustrate it with the quaternion group of order eight.

\begin{example}\label{YAMxDf9a}
For the quaternion group of order eight, the McKay quiver has type $\widetilde D_4$, with $\delta_\star=2$, $\delta_0=\dots=\delta_3=1$ and arrows $a_k\colon k\to\star$. The equations are $\sum_k a_ka_k^*=\lambda_\star\id_2$, $a_k^*a_k=-\lambda_k$. Off the root hyperplanes, simplicity and rank-one factorization identify $\cM_{\theta,\lambda}$ with the moduli of irreducible rank-two Fuchsian residues $M_0=a_0a_0^*-\lambda_\star\id_2$, $M_k=a_ka_k^*$ ($k=1,2,3$), satisfying $\sum M_k=0$ \cite[\S3]{CrawleyBoevey2003}. Their spectra are $\{-\lambda_\star,-\lambda_\star-\lambda_0\}$ and $\{0,-\lambda_k\}$, respectively.

Take $L=\CC u$ with $u_\star=1$, $(u_1,u_2,u_3)=(b,2,3)$ and $u_0=-7-b$, where $b\notin\{0,-1,-3,-4,-6,-7\}$. The positive roots take the values $1,b,2,3,1+b,3,4,3+b,4+b,6,6+b,7+b$, so $tu$ avoids the root hyperplanes for $t\ne0$. Since $\sum_i\Z u_i=\Z+b\Z$, Corollary \ref{YAMcLn6t} gives integrability exactly when $b\notin\R\setminus\Q$. In particular, for real irrational $b$ we obtain a non-integrable family of Fuchsian moduli spaces degenerating to the minimal resolution of the $D_4$ singularity.
\end{example}

\subsection{Curved families}\label{YAMsKi3t}

Theorem \ref{YAMtFq6w} concerns affine subspaces of levels. For curves of levels in type $A_2$, integrability holds if and only if the slope is at no point real and irrational. Let $\Gamma=\Z/3$, so that $r=2$, let $L\subset\h$ be a connected embedded complex curve, write $T_\lambda L=\CC(u_1,u_2)$ in the coordinates $(\lambda_1,\lambda_2)$, and let $\varpi(\lambda)=u_2/u_1\in\mathbb P^1$ be the slope of $L$ at $\lambda$.

\begin{proposition}\label{YAMvFourCurved}
In the above setting, for $\theta$ generic for $\delta$, the family $\cM_\theta(L)$ is integrable if and only if $\varpi(L)\cap(\R\setminus\Q)=\varnothing$. Equivalently, every monodromy group is discrete.
\end{proposition}

\begin{proof}
Let $p\in\cM_\theta(L)$ and $\lambda=\bar\mu(p)$. By Proposition \ref{YAMpMk7h}, $\Phi(H_p)=Q_{\mathrm{fin}}$, also when $\lambda$ lies on a root hyperplane, where the leaf is a resolution of the singular surface $xy=P_\lambda(z)$. By Proposition \ref{YAMpMn5f}, $\mathcal N_p$ is the image under $\varrho$ of $\Z u_1+\Z u_2\subset\CC$, where we identify $\Hom_\CC(T_\lambda L,\CC)$ with $\CC$ by evaluation at $(u_1,u_2)$. Then $\mathcal N_p$ is discrete precisely when $\varpi(\lambda)\notin\R\setminus\Q$.

If $\varpi$ is constant, then $L$ is open in an affine line, and Corollary \ref{YAMcLn6t} applies.

Otherwise $\varpi$ is an open map. If $\varpi(L)$ meets $\R\cup\{\infty\}$, it contains real irrational numbers, and $\cM_\theta(L)$ is not integrable by \cite[Theorem 2]{CrainicFernandes2004} and \cite[Theorem 3.22 and Proposition 2.6]{LaurentGengouxStienonXu2009}.

If $\varpi(L)$ does not meet $\R\cup\{\infty\}$, it lies in an open half-plane, where the length $\ell(\varpi)$ of a shortest nonzero vector of $\Z+\varpi\Z$ is locally bounded below by a positive constant. Indeed, if $m+n\varpi\ne0$ with $m,n\in\Z$, its modulus is at least $1$ when $n=0$, and at least $|\operatorname{Im}\varpi|$ otherwise.

For a local nonvanishing section $(u_1,u_2)$ of $TL$, the shortest nonzero vector of $\Z u_1+\Z u_2$ has length $|u_1|\,\ell(\varpi)$, which is bounded below by a positive constant on compact sets. Since $\varrho$ and the transpose of $d\bar\mu$ are continuous isomorphisms of vector bundles, the function $r_{\mathcal N}$ of \S\ref{YAMsCr0a} is then locally bounded below by a positive constant. It follows that $\cM_\theta(L)$ is integrable by \cite[Theorem 2 and Remark 5]{CrainicFernandes2004} and \cite[Theorem 3.22 and Proposition 2.6]{LaurentGengouxStienonXu2009}. Altogether, $\cM_\theta(L)$ is integrable if and only if $\varpi$ takes no real irrational value, i.e. if and only if every monodromy group is discrete.
\end{proof}

For instance, for the curve $L$ given by $\lambda_2=\lambda_1^2$ near $\lambda_1=1$, the slope $\varpi=2\lambda_1$ takes real irrational values, and $\cM_\theta(L)$ is not integrable.

\subsection{Symplectic groupoids of the families \texorpdfstring{$X_a$}{Xa}}\label{YAMsXg6m}

We now describe the symplectic groupoids of the families $X_a$.

\begin{example}\label{YAMxEc4r}
Let $\Gamma=\Z/3$, let $\theta$ be generic, let $a\in\CC\setminus\{0,-1\}$, and let $L=\{(-(1+a)t,t,at):t\in\CC^\times\}$, so that $\cM_\theta(L)=X_a$ by \eqref{YAMeXa5q}. As in the proof of Theorem \ref{YAMtFq6w}, the group $\Lambda^*|_{\vec L}=Q_{\mathrm{fin}}|_{\vec L}$ is identified with $\Z+a\Z\subset\CC$ in the coordinate $t$ of $\vec L$, and
\begin{align*}
A_L=\CC/2\pi i(\Z+a\Z).
\end{align*}
If $a\notin\R$, then $A_L$ is an elliptic curve. If $a\in\Q$, then $\Z+a\Z$ is cyclic and $A_L\cong\CC^\times$. If $a\in\R\setminus\Q$, then $A_L$ is not a Lie group, and $K_L=\ker\rho_L$ is only a subgroup of $PG_\delta$. The map $\chi$ identifies $PG_\delta$ with the torus $T_\Lambda$. For every $a$, the kernel of $T_\Lambda\to A_L$ is $\exp(\vec L^\circ)$, as in the proof of Proposition \ref{YAMpSg7c}. Under this identification, $K_L$ is thus the connected one-parameter subgroup $\{m\mapsto e^{c\,\varphi_a(m)}:c\in\CC\}$, where $\varphi_a=e_2-ae_1$ spans $\vec L^\circ$. It is closed if and only if $\vec L^\circ+2\pi i\,\Lambda^*$ is closed in $\Hom_\CC(\fL_v,\CC)$, i.e. if and only if the image $2\pi i\,\Lambda^*|_{\vec L}$ of $2\pi i\,\Lambda^*$ in $\Hom_\CC(\fL_v,\CC)/\vec L^\circ\cong\Hom_\CC(\vec L,\CC)$ is closed. A finitely generated subgroup of a real vector space is closed if and only if it is discrete, so $K_L$ is closed if and only if $a\notin\R\setminus\Q$. For such $a$, Proposition \ref{YAMpSg7c} gives a holomorphic symplectic groupoid $\G_L\tto X_a$ of dimension $6$, whose isotropy groups are all isomorphic to $A_L$.

The leaves of $X_a$ are quiver varieties $\cM_{\theta,\lambda}$ with $\lambda\in\h$, which are connected and diffeomorphic to the simply connected surface $\cM_{\theta,0}$ (\S\ref{YAMsMc6t}). By Proposition \ref{YAMpMk7h}, $\Phi(H_p)=Q_{\mathrm{fin}}=\Lambda^*$ for every $p\in X_a$. The groupoid $\G_L$ is therefore source-simply connected by Proposition \ref{YAMpSf2h}(3). Hence, for $a\notin\R$, the source-simply connected symplectic groupoid of $X_a$ is Hausdorff, and its isotropy groups are elliptic curves. It is proper by Proposition \ref{YAMpPt7e}, so $(X_a,4\operatorname{Re}\Pi)$ is a regular Poisson manifold of proper type, with non-compact leaves and nonzero monodromy groups.

The same argument applies to the whole line $L=\vec L$, whose leaf over $0$ is the minimal resolution of $\CC^2/(\Z/3)$. For $a\notin\R$, the groupoid $\G_{\vec L}$ is then also source-simply connected and proper, by Propositions \ref{YAMpSf2h}(3) and \ref{YAMpPt7e}.
\end{example}

\subsection{A determinantal decoration}\label{YAMsDt1a}

We end this section with a noncentral decoration whose generic symplectic leaves are quiver varieties of the McKay quiver of type $\widetilde D_4$. Its monodromy groups are computed by Theorem \ref{YAMtGm7w}, and it is not integrable.

Let $Q$ be the quiver with vertices $\star,1,2,3$ and arrows $a_k\colon k\to\star$ for $k=1,2,3$, and let $v_\star=2$ and $v_1=v_2=v_3=1$. Then $q(v)=1$ and $p(v)=0$. We write the elements of $\g_v$ as $\zeta=(A,\lambda)$ with $A\in\gl_2$ and $\lambda=(\lambda_1,\lambda_2,\lambda_3)\in\CC^3$, so that $\g_v^0$ is defined by $\tr A+\lambda_1+\lambda_2+\lambda_3=0$. By \eqref{YAMeMq1y},
\begin{align*}
\mu_\star=a_1a_1^*+a_2a_2^*+a_3a_3^*,\qquad\mu_k=-a_k^*a_k\quad(k=1,2,3).
\end{align*}
For $c\in\CC^\times$, let $N(c)$ be the decoration
\begin{align*}
N(c)^0=\{(A,\lambda)\in\g_v^0:\det A=c\}.
\end{align*}
It is given by the hypersurface $\{\det A=c\}$ of $\gl_2$ at the vertex $\star$, which is smooth because $c\neq0$, and by the free decoration at the other vertices. It is therefore an embedded submanifold of dimension five, by case (1) of \S\ref{YAMsDc2y}. The $G_v$-orbit of $(A,\lambda)$ has dimension two, unless $A$ is one of the two scalar matrices of determinant $c$, in which case it is a point.

We say that $\zeta=(A,\lambda)\in N(c)^0$ is \defn{generic} if $A$ has distinct eigenvalues $\xi_1,\xi_2$, if $\lambda_k\neq0$ for $k=1,2,3$, and if
\begin{align}\label{YAMeDt3c}
\xi_1+\sum_{k\in I}\lambda_k\neq0\qquad\text{for every }I\subset\{1,2,3\}.
\end{align}
Since $\xi_1+\xi_2+\lambda_1+\lambda_2+\lambda_3=0$, the left-hand side for $I$ is the opposite of $\xi_2+\sum_{k\notin I}\lambda_k$, so this condition does not depend on the order of the eigenvalues.

\begin{proposition}\label{YAMpDt2b}
Let $c\in\CC^\times$ and let $\theta\in\Z^{Q_0}$ with $\theta\cdot v=0$.
\begin{enumerate}
\item The decorated quiver variety $\cM_\theta(v,N(c))$ is a holomorphic Poisson manifold of dimension five. Its symplectic leaves have dimension two or zero, and both dimensions occur.
\item Let $z\in Z^\circ$ with image $x$, and assume that $\mu_\star(z)$ has distinct eigenvalues $\xi_1,\xi_2$. Then $\nu_x^*$ is abelian, and there is an isomorphism of real vector spaces $\nu_x^*\cong\CC^3$ that maps $\mathcal N_x$ into the group
\begin{align*}
2\pi i\,\big(\Z\oplus\Z\oplus(\Z\xi_1+\Z\xi_2)\big).
\end{align*}
If $\mu(z)$ is generic, then it maps $\mathcal N_x$ onto this group.
\item Let $z\in Z^\circ$ with image $x$, and assume that $\mu_\star(z)$ is scalar. Then $\nu_x^*$ is isomorphic to $\fsl_2\oplus\CC^2$, regarded as a real Lie algebra, and $\mathcal N_x=0$.
\item The holomorphic Poisson manifold $\cM_\theta(v,N(c))$ is not integrable.
\end{enumerate}
\end{proposition}

\begin{proof}
Let $\zeta=(A,\lambda)\in N(c)^0$. The differential of the determinant at $A$ is $B\mapsto\tr(\operatorname{adj}(A)B)$, where $\operatorname{adj}(A)=\tr(A)\id_2-A$, and $\operatorname{adj}(A)\neq0$ because $A\neq0$. Hence $T_\zeta N(c)^0$ consists of the elements $(B,\dot\lambda)$ of $\g_v^0$ with $\tr(\operatorname{adj}(A)B)=0$. Its annihilator in $\g_v$ is spanned by $(\id_2,1,1,1)$ and $(\operatorname{adj}(A),0,0,0)$, so $\mathfrak k_\zeta\subset\mathfrak{pg}_v$ is the line spanned by the class of $(\operatorname{adj}(A),0,0,0)$. By Theorem \ref{YAMtBq2y} and its proof, if $Z^\circ$ is nonempty, then $\cM_\theta(v,N(c))$ is a holomorphic Poisson manifold of dimension $2p(v)+\dim N(c)^0=5$, and the symplectic leaf through the image of $z\in Z^\circ$ has the dimension of the orbit of $\mu(z)$.

Assume that $A$ has distinct eigenvalues $\xi_1,\xi_2$, with eigenlines $\ell_1,\ell_2$. These eigenvalues are nonzero, since $\xi_1\xi_2=c$. The stabilizer of $\zeta$ in $G_v$ consists of the elements $(g,s_1,s_2,s_3)$ such that $g$ acts on $\ell_1$ and $\ell_2$ by scalars $t_1$ and $t_2$, and $G_\zeta$ is its quotient by $\Delta$. Thus $G_\zeta$ is a torus and $\g_\zeta=\CC^5/\CC(1,1,1,1,1)$, where the coordinates $(x_1,x_2,y_1,y_2,y_3)$ of $\CC^5$ correspond to $(t_1,t_2,s_1,s_2,s_3)$. The exponential map $\g_\zeta\to G_\zeta$ is the universal covering, and $\pi_1(G_\zeta)$ is the image of $2\pi i\,\Z^5$ in $\g_\zeta$. Since $\operatorname{adj}(A)$ acts on $\ell_1$ by $\xi_2$ and on $\ell_2$ by $\xi_1$, the line $\mathfrak k_\zeta$ is spanned by the class of $(\xi_2,\xi_1,0,0,0)$. The linear map
\begin{align*}
\psi\colon\CC^5\too\CC^3,\qquad\psi(x,y)=\big(y_1-y_2,\ y_2-y_3,\ \xi_1(x_1-y_3)-\xi_2(x_2-y_3)\big),
\end{align*}
is surjective, and it vanishes on $(1,1,1,1,1)$ and on $(\xi_2,\xi_1,0,0,0)$. It therefore induces an isomorphism $\g_\zeta/\mathfrak k_\zeta\cong\CC^3$. For $n=(k_1,k_2,n_1,n_2,n_3)\in\Z^5$, the integers $n_1-n_2$, $n_2-n_3$, $k_1-n_3$ and $k_2-n_3$ take all values in $\Z^4$. Hence
\begin{align*}
\psi\big(2\pi i\,\Z^5\big)=2\pi i\,\big(\Z\oplus\Z\oplus(\Z\xi_1+\Z\xi_2)\big).
\end{align*}
Let $z\in Z^\circ$ with $\mu(z)=\zeta$ and image $x$. By Theorem \ref{YAMtGm7w}(1), $\vartheta_z$ induces an isomorphism from $\g_\zeta/\mathfrak k_\zeta$ onto $\nu_x^*$, which is therefore abelian. Thus $\mathcal G(\nu_x^*)=\nu_x^*$ and $\mathcal N_x=\widetilde{\mathcal N}_x$. Moreover $\widetilde G_\zeta=\g_\zeta$ and $\Theta_z=\vartheta_z$, so Theorem \ref{YAMtGm7w}(2) gives
\begin{align*}
\mathcal N_x=\vartheta_z\big(\partial_z\,\pi_2(S_x,x)\big)\subset\vartheta_z\big(\pi_1(G_\zeta)\big).
\end{align*}
The isomorphism $\nu_x^*\cong\CC^3$ induced by $\vartheta_z$ and $\psi$ maps $\vartheta_z(\pi_1(G_\zeta))$ onto the group of (2). This proves the first assertion of (2), and the second one holds as soon as $\partial_z$ is surjective.

Assume now that $\zeta$ is generic. Let $Q'$ be the quiver obtained from $Q$ by adding a vertex $[1]$ and an arrow $b\colon[1]\to\star$, as in \S\ref{YAMsUf1c} for $j=\star$ and $\mathbf m=(1,1)$, and let $v'=(v,1)$. Up to the names of the vertices, $Q'$ is the quiver of type $\widetilde D_4$ of Example \ref{YAMxDf9a}, and $v'=\delta$. Its moment map $\mu'$ is given by $\mu'_\star=\mu_\star+bb^*$, $\mu'_{[1]}=-b^*b$ and $\mu'_k=\mu_k$. Let $\lambda'\in\h=\fL_\delta$ be the level with
\begin{align*}
\lambda'_\star=\xi_1,\qquad\lambda'_{[1]}=\xi_2-\xi_1,\qquad\lambda'_k=\lambda_k\quad(k=1,2,3).
\end{align*}
The real roots $\gamma$ of $Q'$ with $0<\gamma<\delta$ are the vectors $0<\gamma<\delta$ with $q(\gamma)=1$. They are the coordinate vectors $e_o$ of the four outer vertices, the vectors $\delta-e_o$, and the vectors $e_\star+\sum_{o\in J}e_o$ for the sets $J$ of outer vertices. On these vectors, $\lambda'$ takes, up to sign, the values $\lambda_k$, $\xi_2-\xi_1$, $\xi_1+\sum_{k\in I}\lambda_k$ and $\xi_2+\sum_{k\in I}\lambda_k$ for $I\subset\{1,2,3\}$, which are nonzero because $\zeta$ is generic. Since every real root is congruent to some $\pm\gamma$ modulo $\Z\delta$ and $\lambda'\cdot\delta=0$, we get $\lambda'\cdot\alpha\neq0$ for every real root $\alpha$ (\S\ref{YAMsMc6t}).

Let $Z'=\mu'^{-1}(\lambda')$, and let $\theta''$ be generic for $\delta$. By \S\ref{YAMsMc6t}, every point of $Z'$ is simple, and $S'=Z'/PG_\delta=\cM_{\theta'',\lambda'}$ is a connected and simply connected surface. Let $\partial'\colon\pi_2(S')\to\pi_1(PG_\delta)$ be the boundary map of the principal bundle $Z'\to S'$, let $\Lambda'=\{m\in\Z^{Q'_0}:m\cdot\delta=0\}$, and let $\chi\colon PG_\delta\to T_{\Lambda'}$ be the homomorphism of \S\ref{YAMsCf1b} for $(Q',\delta)$. By the naturality of boundary maps, $\chi_*\circ\partial'$ is the boundary map of the principal $T_{\Lambda'}$-bundle $Z'/\ker\chi\to S'$. By Lemmas \ref{YAMlCh1i} and \ref{YAMlCf2e}, applied to the central family of $(Q',\delta)$ over $\h$ with the stability parameter $\theta''$, it is equal to $2\pi i\,\Phi$ up to sign. By Proposition \ref{YAMpMk7h}, $\Phi$ maps $\pi_2(S')$ onto $\Lambda'^*$. Hence $\chi_*\circ\partial'$ maps $\pi_2(S')$ onto $\pi_1(T_{\Lambda'})=2\pi i\,\Lambda'^*$. Under the isomorphism $\pi_1(PG_\delta)\cong\Z^{Q'_0}/\Z\delta$ of \S\ref{YAMsTb4n}, the map $\chi_*$ sends the class of $n$ to the linear form $m\mapsto2\pi i\,m\cdot n$ on $\Lambda'$. It is injective. Indeed, if $m\cdot n=0$ for every $m\in\Lambda'$, then $n\in\Q\delta$, and $\Q\delta\cap\Z^{Q'_0}=\Z\delta$ because $\delta$ has a coordinate equal to one. Therefore $\partial'$ is surjective. Since $S'$ is connected and simply connected and $PG_\delta$ is connected, the exact sequence of homotopy groups of $Z'\to S'$ shows that $Z'$ is connected and simply connected.

Let $(x,b,b^*)\in Z'$. Then $\mu_k(x)=\lambda_k$, $b^*b=\xi_1-\xi_2\neq0$ and $\mu_\star(x)=\xi_1\id_2-bb^*$. The matrix $bb^*$ has rank one and trace $\xi_1-\xi_2$, so $\mu_\star(x)$ is diagonalizable with eigenvalues $\xi_1$ and $\xi_2$, and $\mu(x)$ lies in the $G_v$-orbit $\cO$ of $\zeta$. The map $f\colon Z'\to\cO$, $(x,b,b^*)\mapsto\mu(x)$, is $G_v$-equivariant, hence a locally trivial fibration, with fibre $Z''=f^{-1}(\zeta)$. The orbit $\cO$ is isomorphic to $\GL_2/T$, where $T\cong(\CC^\times)^2$ is the centralizer of $A$. Since $\pi_1(T)\to\pi_1(\GL_2)$ is surjective and $\pi_2(\GL_2)=0$, the exact sequence of $\GL_2\to\cO$ shows that $\cO$ is simply connected and that $\pi_2(\cO)$ is isomorphic to the kernel of $\pi_1(T)\to\pi_1(\GL_2)$, which is infinite cyclic. The exact sequence of $f$ then shows that $Z''$ is connected and that $\pi_1(Z'')$ is a quotient of $\pi_2(\cO)$, hence a cyclic group.

A point $(x,b,b^*)$ with $\mu(x)=\zeta$ lies in $Z'$ if and only if $bb^*=\xi_1\id_2-A$, since this equation implies $b^*b=\xi_1-\xi_2$. The matrix $\xi_1\id_2-A$ has kernel $\ell_1$ and image $\ell_2$. Hence $b$ is a nonzero vector of $\ell_2$, and $b^*$ is determined by $b$. This gives a homeomorphism
\begin{align*}
Z''\cong\mu^{-1}(\zeta)\times(\ell_2\setminus\{0\}).
\end{align*}
In particular, $\mu^{-1}(\zeta)$ is nonempty and connected. Every $x\in\mu^{-1}(\zeta)$ is simple. Indeed, choose $(x,b,b^*)\in Z''$, and let $x_1$ be a subrepresentation of $x$, with space $V\subset\CC^2$ at $\star$. Then $V$ is stable under $\mu_\star(x)=A$, hence under $bb^*$. Thus $x_1$ and the subspace $b^*(V)$ at $[1]$ form a subrepresentation of the simple representation $(x,b,b^*)$, so $x_1$ is $0$ or $x$. It follows that $\mu^{-1}(\zeta)^{\theta\text{-s}}=\mu^{-1}(\zeta)$.

By the homeomorphism above, $\pi_1(\mu^{-1}(\zeta))\times\Z$ is a cyclic group. A cyclic group with a surjection onto $\Z$ is infinite cyclic, and two nontrivial subgroups of an infinite cyclic group intersect nontrivially. Since the subgroups $\pi_1(\mu^{-1}(\zeta))\times\{0\}$ and $\{1\}\times\Z$ intersect trivially, $\mu^{-1}(\zeta)$ is simply connected. Its quotient by $G_\zeta$ is connected, so it is the leaf $S_x$, and the exact sequence
\begin{align*}
\pi_2(S_x,x)\xrightarrow{\ \partial_z\ }\pi_1(G_\zeta)\too\pi_1\big(\mu^{-1}(\zeta),z\big)
\end{align*}
shows that $\partial_z$ is surjective. This proves (2).

For (4), let $\rho\in\R\setminus\Q$, let $\xi_2\in\CC$ with $\rho\,\xi_2^2=c$, and let $\xi_1=\rho\,\xi_2$ and $A=\operatorname{diag}(\xi_1,\xi_2)$. On the plane of $\CC^3$ defined by $\lambda_1+\lambda_2+\lambda_3=-\xi_1-\xi_2$, each of the conditions $\lambda_k\neq0$ and \eqref{YAMeDt3c} either holds identically or fails only on a line. Hence there is $\lambda$ such that $\zeta=(A,\lambda)$ is generic. By the above, $\mu^{-1}(\zeta)$ is nonempty and contained in $Z^\circ$, and at the image $x$ of one of its points, the isomorphism of (2) maps $\mathcal N_x$ onto $2\pi i\,\big(\Z\oplus\Z\oplus\xi_2(\Z\rho+\Z)\big)$. This group is not discrete, because $\Z\rho+\Z$ is dense in $\R$. By Corollary \ref{YAMcGm3d}(2), the underlying real Poisson manifold of $\cM_\theta(v,N(c))$ is not integrable, and (4) follows from \cite[Theorem 3.22 and Proposition 2.6]{LaurentGengouxStienonXu2009}.

For (3), let $a\in\CC$ with $a^2=c$, and let $\lambda\in\CC^3$ with $\lambda_1+\lambda_2+\lambda_3=-2a$. The representation
\begin{align*}
&a_1=\begin{pmatrix}1\\0\end{pmatrix},\qquad a_2=\begin{pmatrix}0\\1\end{pmatrix},\qquad a_3=\begin{pmatrix}1\\-a-\lambda_2\end{pmatrix},\\
&a_1^*=\begin{pmatrix}-\lambda_1&1\end{pmatrix},\qquad a_2^*=\begin{pmatrix}(a+\lambda_1)(a+\lambda_2)&-\lambda_2\end{pmatrix},\qquad a_3^*=\begin{pmatrix}a+\lambda_1&-1\end{pmatrix}
\end{align*}
satisfies $\mu_\star=a\,\id_2$ and $\mu_k=\lambda_k$ for $k=1,2,3$. For $\lambda$ outside finitely many lines of this plane, the numbers $\beta_\star a+\sum_k\beta_k\lambda_k$ are nonzero for all $\beta\in\N^{Q_0}$ with $0<\beta<v$. Taking traces in \eqref{YAMeMq1y} shows that the dimension vector $\beta$ of a subrepresentation of a point of $\mu^{-1}(a\,\id_2,\lambda)$ satisfies $\beta_\star a+\sum_k\beta_k\lambda_k=0$. For such $\lambda$, every point of this fibre is therefore simple, hence $\theta$-stable. Thus $Z^\circ$ contains points at which $\mu_\star$ is scalar.

Now let $z\in Z^\circ$ be any point at which $\mu_\star(z)$ is scalar, with image $x$ and $\zeta=\mu(z)$. The orbit of $\zeta$ is a point, so the leaf $S_x$ is a point and $\widetilde{\mathcal N}_x$ is trivial by Theorem \ref{YAMtGm7w}(2). Moreover $G_\zeta=PG_v$, and $\mathfrak k_\zeta$ is spanned by the class of $(\id_2,0,0,0)$. By Theorem \ref{YAMtGm7w}(1),
\begin{align*}
\nu_x^*\cong\mathfrak{pg}_v/\mathfrak k_\zeta\cong\fsl_2\oplus\CC^3/\CC(1,1,1).
\end{align*}
The simply connected Lie group with this Lie algebra is $\SL_2(\CC)\times\CC^2$, and its exponential map is injective on the centre $\CC^2$ of the Lie algebra. Hence $\mathcal N_x=0$, which proves (3). Finally, by the first paragraph and the points constructed in the proofs of (3) and (4), the set $Z^\circ$ is nonempty and leaves of dimension zero and two occur, which proves (1).
\end{proof}

The function $\det\mu_\star$ is a Casimir function of the Poisson quotient $X^{\theta\text{-s}}/PG_v$ (\S\ref{YAMsDc2y}), which is integrable by \cite[Corollary 4.7]{FernandesOrtegaRatiu2009} and \cite[Theorem 3.22 and Proposition 2.6]{LaurentGengouxStienonXu2009}, and $\cM_\theta(v,N(c))$ is its level set at $c$. By Proposition \ref{YAMpDt2b}, no nonzero level set of this Casimir function is integrable. Non-integrable level sets of Casimir functions are known for duals of Lie algebras \cite[Example 6.8]{BCWZ2004}. On the open subset where $\mu_\star$ has distinct eigenvalues, Proposition \ref{YAMpUf3w} presents $\cM_\theta(v,N(c))$ as the quotient by a free involution of the central family of $(Q',\delta)$, for the stability parameter $(\theta,0)$, over the hypersurface of $\h$ defined by $\lambda'_\star(\lambda'_\star+\lambda'_{[1]})=c$ and $\lambda'_{[1]}\neq0$. This hypersurface is not an open subset of an affine subspace of $\h$. Theorem \ref{YAMtGm7w} also covers the scalar points, where the Poisson structure vanishes.

\section{Irrational levels and leaf closures}\label{YAMsIr6k}

In this section, we study the central families over affine spaces of levels for which the discreteness condition of Theorem \ref{YAMtEq5v} fails. We show that the characteristic leaves of $Z_L$ are then not closed. The same phenomenon occurs for products of spheres and for the torus actions defined by Gelfand--Cetlin data, so we work with a general Hamiltonian action and a homomorphism onto an abelian group.

Throughout this section, $(X,\omega_X,\mu)$ is a Hamiltonian $G$-space, with the conventions of \S\ref{YAMsCv1e}, for a connected Lie group $G$ acting freely and properly on $X$. Let $\chi\colon G\to\mathbb T$ be a surjective homomorphism onto a connected abelian Lie group, with connected kernel $K_0=\ker\chi$. Let $\mathfrak t$ be the Lie algebra of $\mathbb T$, let $\Lambda_{\mathfrak t}\subset\mathfrak t$ be the kernel of the exponential map, which is a discrete subgroup, and let
\begin{align*}
\Lambda_{\mathfrak t}^\vee=\{\alpha\in\mathfrak t^*:\langle\alpha,\Lambda_{\mathfrak t}\rangle\subset\Z\}.
\end{align*}
Since $\mathbb T$ is abelian, $d\chi\circ\Ad_g=d\chi$ for $g\in G$, so the transpose $(d\chi)^*$ maps $\mathfrak t^*$ into the fixed points of the coadjoint action. It is injective, because $\chi$ is onto. Let $\mathcal A\subset\mathfrak t^*$ be an affine subspace with direction $\vec{\mathcal A}$, and put
\begin{align*}
Z=\mu^{-1}\big((d\chi)^*\mathcal A\big),\qquad\mathfrak v=\vec{\mathcal A}^\circ\subset\mathfrak t.
\end{align*}
We assume that $Z$ is nonempty. The action is free, so $\mu$ is a submersion by \eqref{YAMeMm1c}. Hence $Z$ is a closed $G$-invariant submanifold, and $\mu|_Z=(d\chi)^*\circ\mu_{\mathcal A}$ for a $G$-invariant submersion $\mu_{\mathcal A}\colon Z\to\mathcal A$ onto an open subset. By Proposition \ref{YAMtAq1x}(3), the reduced space $Z/G$ is a Poisson manifold, which we call the \defn{reduced family}. As explained at the end of \S\ref{YAMsIv2m}, its symplectic leaves are the connected components of the fibres of the submersion $\bar\mu_{\mathcal A}\colon Z/G\to\mathcal A$ induced by $\mu_{\mathcal A}$, i.e. of the reduced spaces $X_\alpha=\mu^{-1}((d\chi)^*\alpha)/G$ with $\alpha\in\mathcal A$. Everything in this section holds, with the same proofs, when $Z$ is replaced by a $G$-invariant open subset of $Z$. This is the generality needed for quivers.

For a subspace $\mathfrak u\subset\mathfrak t$, we put
\begin{align*}
G_{\mathfrak u}=\chi^{-1}(\exp\mathfrak u),\qquad\g_{\mathfrak u}=(d\chi)^{-1}(\mathfrak u).
\end{align*}
The connected Lie subgroup of $G$ with Lie algebra $\g_{\mathfrak u}$ contains the connected group $\ker\chi$, since its Lie algebra contains $\ker d\chi$, and its image under $\chi$ is the connected subgroup of $\mathbb T$ with Lie algebra $d\chi(\g_{\mathfrak u})=\mathfrak u$, i.e. $\exp\mathfrak u$. Hence it is $G_{\mathfrak u}$. It is normal, and possibly not closed. Since $\chi$ is an open surjection, $G_{\mathfrak u}$ is closed if and only if $\exp\mathfrak u$ is closed in $\mathbb T$. We write $K=G_{\mathfrak v}$ and $\mathfrak k=\g_{\mathfrak v}$. We call
\begin{align*}
\vec{\mathcal A}_{\mathrm{rat}}=\operatorname{span}_\R\big(\vec{\mathcal A}\cap\Lambda_{\mathfrak t}^\vee\big)\subset\vec{\mathcal A}
\end{align*}
the \defn{rational part} of $\vec{\mathcal A}$, we say that $\mathcal A$ is \defn{rational} if $\vec{\mathcal A}_{\mathrm{rat}}=\vec{\mathcal A}$, and we call $\operatorname{irr}(\mathcal A)=\dim\vec{\mathcal A}-\dim\vec{\mathcal A}_{\mathrm{rat}}$ the \defn{irrationality} of $\mathcal A$.

\subsection{Rational parts and leaf closures}\label{YAMsRh2a}

Let $q\colon\mathfrak t\to\mathfrak t/\mathfrak v$ be the quotient map, and let $\bar{\mathfrak v}$ be the identity component of the closure of $\mathfrak v+\Lambda_{\mathfrak t}$ in $\mathfrak t$.

\begin{lemma}\label{YAMlRh3b}
\begin{enumerate}
\item The closure of $\mathfrak v+\Lambda_{\mathfrak t}$ is $\bar{\mathfrak v}+\Lambda_{\mathfrak t}$, and $\exp\bar{\mathfrak v}$ is the closure of $\exp\mathfrak v$ in $\mathbb T$.
\item We have $\bar{\mathfrak v}^\circ=\vec{\mathcal A}_{\mathrm{rat}}$. In particular, $\dim\bar{\mathfrak v}-\dim\mathfrak v=\operatorname{irr}(\mathcal A)$.
\item The group $q(\Lambda_{\mathfrak t}\cap\bar{\mathfrak v})$ is dense in $\bar{\mathfrak v}/\mathfrak v$, and the identity component of the closure of $q(\Lambda_{\mathfrak t})$ is $\bar{\mathfrak v}/\mathfrak v$.
\item The following are equivalent: $\mathcal A$ is rational, $\bar{\mathfrak v}=\mathfrak v$, $q(\Lambda_{\mathfrak t})$ is discrete, $K$ is closed in $G$.
\end{enumerate}
\end{lemma}

\begin{proof}
We first record two facts on a closed subgroup $H$ of a finite-dimensional real vector space $E$, with identity component $H_0$. The group $H_0$ is a closed connected subgroup, hence a subspace. For a complement $C$ of $H_0$, every $h\in H$ is $h_0+c$ with $h_0\in H_0$ and $c\in H\cap C$, and $H\cap C$ is a closed subgroup of $C$ with trivial identity component, hence discrete. Hence $H=H_0\oplus D$, where $D$ is generated by linearly independent vectors $d_1,\dots,d_s$ of $C$. Completing them to a basis of $C$ shows that the group $H^\vee=\{\beta\in E^*:\langle\beta,H\rangle\subset\Z\}$ spans the annihilator of $H_0$. Moreover, $H_0$ is open in $H$. It follows that every dense subgroup $P$ of $H$ meets $H_0$ in a dense subgroup of $H_0$, and $H=H_0+P$, because the image of $P$ in the discrete group $H/H_0$ is dense.

For (1), apply this to $H=\overline{\mathfrak v+\Lambda_{\mathfrak t}}$ and $P=\mathfrak v+\Lambda_{\mathfrak t}$. Since $\mathfrak v$ is connected, $\mathfrak v\subset H_0=\bar{\mathfrak v}$, so $H=\bar{\mathfrak v}+\Lambda_{\mathfrak t}$. The image of $H$ in $\mathbb T=\mathfrak t/\Lambda_{\mathfrak t}$ is $\exp\bar{\mathfrak v}$. It is closed, because $H$ is closed and contains $\Lambda_{\mathfrak t}$, and it is the closure of $\exp\mathfrak v$, because $\exp$ is open and the preimage of $\exp\mathfrak v$ is $\mathfrak v+\Lambda_{\mathfrak t}$.

For (2), a linear form that takes integer values on the subspace $\mathfrak v$ vanishes on it. By continuity, $H^\vee=\mathfrak v^\circ\cap\Lambda_{\mathfrak t}^\vee=\vec{\mathcal A}\cap\Lambda_{\mathfrak t}^\vee$. By the first paragraph, $\bar{\mathfrak v}^\circ=\operatorname{span}_\R H^\vee=\vec{\mathcal A}_{\mathrm{rat}}$.

For (3), the map $q$ is open and $\mathfrak v+\Lambda_{\mathfrak t}=q^{-1}(q(\Lambda_{\mathfrak t}))$, so the closure of $q(\Lambda_{\mathfrak t})$ is $q(\bar{\mathfrak v}+\Lambda_{\mathfrak t})$. Its identity component is $\bar{\mathfrak v}/\mathfrak v$, because $(\bar{\mathfrak v}+\Lambda_{\mathfrak t})/\bar{\mathfrak v}$ is discrete. By the first paragraph, $q(\Lambda_{\mathfrak t})\cap(\bar{\mathfrak v}/\mathfrak v)=q(\Lambda_{\mathfrak t}\cap\bar{\mathfrak v})$ is dense in $\bar{\mathfrak v}/\mathfrak v$.

For (4), $\mathcal A$ is rational if and only if $\bar{\mathfrak v}^\circ=\mathfrak v^\circ$ by (2), i.e. $\bar{\mathfrak v}=\mathfrak v$. By (3), this holds if and only if $q(\Lambda_{\mathfrak t})$ is discrete. Since $\chi$ is an open surjection, $K$ is closed if and only if $\exp\mathfrak v$ is closed, i.e. $\exp\mathfrak v=\exp\bar{\mathfrak v}$ by (1). This means $\bar{\mathfrak v}\subset\mathfrak v+\Lambda_{\mathfrak t}$. Then $\bar{\mathfrak v}$ is covered by countably many translates of $\mathfrak v$, which are closed subsets of $\bar{\mathfrak v}$, so $\bar{\mathfrak v}=\mathfrak v$ by the Baire category theorem. The converse is clear.
\end{proof}

We write $\bar K=G_{\bar{\mathfrak v}}$. By Lemma \ref{YAMlRh3b}(1), and since $\chi$ is an open surjection, $\bar K$ is the closure of $K$ in $G$. Its Lie algebra is $\bar{\mathfrak k}=\g_{\bar{\mathfrak v}}$, and $\bar{\mathfrak k}/\mathfrak k\cong\bar{\mathfrak v}/\mathfrak v$ has dimension $\operatorname{irr}(\mathcal A)$.

We now describe the characteristic leaves of $Z$ and their closures.

\begin{proposition}\label{YAMpLc5d}
\begin{enumerate}
\item The submanifold $Z$ is coisotropic, its characteristic distribution at $z$ is $\mathfrak k\cdot z$, and its characteristic leaves are the $K$-orbits.
\item The closures of the characteristic leaves are the $\bar K$-orbits. The quotient $W=Z/\bar K$ is a manifold, the quotient map $p\colon Z\to W$ is a principal $\bar K$-bundle, and the functions on $Z$ that are constant on the characteristic leaves are the functions $f\circ p$ with $f\in C^\infty(W)$.
\end{enumerate}
\end{proposition}

\begin{proof}
The submanifold $N=(d\chi)^*\mathcal A$ of $\g^*$ is $G$-invariant and transverse to $\mu$, with tangent space $(d\chi)^*\vec{\mathcal A}$. By \eqref{YAMeOr8q}, $(T_zZ)^{\omega_X}$ consists of the vectors $x_X(z)$ with $x$ in the annihilator of $(d\chi)^*\vec{\mathcal A}$, i.e. with $d\chi(x)\in\mathfrak v$. Thus $(T_zZ)^{\omega_X}=\mathfrak k\cdot z$. Since $\mu(z)$ is fixed by the coadjoint action, \eqref{YAMeMm1c} gives $\g\cdot z\subset\ker d\mu_z\subset T_zZ$. Hence $Z$ is coisotropic, and its characteristic distribution is spanned by the fundamental vector fields of $\mathfrak k$. As $K$ is connected with Lie algebra $\mathfrak k$ and acts freely, its orbits are the characteristic leaves. This proves (1).

The action of $G$ is free and proper, so the orbit map $G\to G\cdot z$ is a homeomorphism onto the closed subset $G\cdot z$. It follows that the closure of $K\cdot z$ is $\bar K\cdot z$. The closed subgroup $\bar K$ acts freely and properly on $Z$, so $W$ is a manifold and $p$ is a principal $\bar K$-bundle. A continuous function that is constant on the characteristic leaves is constant on their closures, hence $\bar K$-invariant, and conversely. This proves (2).
\end{proof}

For compact $G$, Proposition \ref{YAMpLc5d}(1) is a special case of a result of Lin and Sjamaar \cite[Proposition 2.11.2]{LinSjamaar2017}, who also showed that the moment polytope of a connected clean presymplectic Hamiltonian space with proper moment map is rational exactly when its null subgroup is closed \cite[Theorem 2.2(iii)]{LinSjamaar2017}. Quotients by foliations with non-closed leaves also appear in the presymplectic toric manifolds of Ratiu and Zung \cite{RatiuZung2019}, and reductions by non-closed subgroups appear in the stacky reductions of Hoffman and Sjamaar \cite{HoffmanSjamaar2018} and in the quasifolds of Prato \cite{Prato2001,BattagliaPrato2019}. The integrability criteria of \'Alvarez concern coisotropic reductions that are smooth manifolds \cite[Proposition 3.13]{Alvarez2021}, whereas here the space of characteristic leaves is not Hausdorff. In the reduction along a submanifold of Crooks and Mayrand \cite[Lemma 4.3]{CrooksMayrand2022}, the reduced space of a free and proper action is a manifold when the stabilizer subgroupoid is closed. For $(d\chi)^*\mathcal A$, the source-connected stabilizer subgroupoid $K\times(d\chi)^*\mathcal A$ is not closed when $\mathcal A$ is irrational, and its closure $\bar K\times(d\chi)^*\mathcal A$ is not a stabilizer subgroupoid in their sense, since its Lie algebra $\bar{\mathfrak k}$ strictly contains $\mathfrak k$.

\begin{remark}\label{YAMrMo6e}
The leaf closures are the orbits of $\bar K/K_0\cong\exp\bar{\mathfrak v}$ on $Z/K_0$. When $\mathbb T$ is compact, $\exp\bar{\mathfrak v}$ is a torus acting freely on $Z/K_0$, which admits an invariant complete metric. The foliation of $Z/K_0$ by the orbits of its dense subgroup $\exp\mathfrak v$ is then a Killing foliation with structural Killing algebra $\bar{\mathfrak v}/\mathfrak v\cong\bar{\mathfrak k}/\mathfrak k$ \cite[Example 4.3]{GoertschesToben2018}. The characteristic foliation of $Z$ is its pullback by $Z\to Z/K_0$, and $W$ is the space of leaf closures in the sense of Molino \cite{Molino1988}. For an extension of Molino's theory to regular Riemannian groupoids, see \cite{Zhang2026}.
\end{remark}

\subsection{Poisson structures on the quotients}\label{YAMsPq7f}

The functions on a coisotropic submanifold that are constant on the characteristic leaves form a Poisson algebra, with the bracket $\{f,g\}=\{\tilde f,\tilde g\}|_Z$ for arbitrary extensions, because the Hamiltonian vector field of such an extension is tangent to $Z$. For $Z$ viewed as a $1$-shifted coisotropic, this Poisson algebra is the degree zero cohomology of the $\Pinf$-algebra of \cite{AitMohamedMayrand2026}, for a source-connected integration \cite[Proposition 4.18 and Example 3.17(1)]{AitMohamedMayrand2026}. We now show that it is the algebra of functions of a regular Poisson manifold, which is $W$, and we compare it with intermediate quotients.

Let $\mathfrak u\subset\mathfrak t$ be a subspace containing $\mathfrak v$ such that $\exp\mathfrak u$ is closed. Then $G_{\mathfrak u}$ is a closed connected normal subgroup of $G$ containing $K$. Since $\vec{\mathcal A}=\mathfrak v^\circ$, the restriction to $\mathfrak u$ of a linear form in $\vec{\mathcal A}$ vanishes on $\mathfrak v$, so it lies in $(\mathfrak u/\mathfrak v)^*$. Fix $\alpha_0\in\mathcal A$ and put
\begin{align*}
\Psi_{\mathfrak u}\colon Z\too(\mathfrak u/\mathfrak v)^*,\qquad\Psi_{\mathfrak u}(z)=\big(\mu_{\mathcal A}(z)-\alpha_0\big)\big|_{\mathfrak u}.
\end{align*}
For $\eta\in(\mathfrak u/\mathfrak v)^*$, the set $\mathcal A_{\mathfrak u,\eta}=\{\alpha\in\mathcal A:(\alpha-\alpha_0)|_{\mathfrak u}=\eta\}$ is an affine subspace of $\mathcal A$ with direction $\{\beta\in\vec{\mathcal A}:\beta|_{\mathfrak u}=0\}=\mathfrak u^\circ$, and $\Psi_{\mathfrak u}^{-1}(\eta)=\mu^{-1}((d\chi)^*\mathcal A_{\mathfrak u,\eta})$.

\begin{proposition}\label{YAMpPq8g}
Let $\mathfrak u$ be as above, and let $Z_{\mathfrak u}=Z/G_{\mathfrak u}$, with quotient map $p_{\mathfrak u}$.
\begin{enumerate}
\item The algebra $C^\infty(Z_{\mathfrak u})$, identified with the $G_{\mathfrak u}$-invariant functions on $Z$, is a Poisson subalgebra of the algebra of functions that are constant on the characteristic leaves. Hence $Z_{\mathfrak u}$ is a Poisson manifold.
\item The map $\Psi_{\mathfrak u}$ descends to a submersion $\bar\Psi_{\mathfrak u}\colon Z_{\mathfrak u}\to(\mathfrak u/\mathfrak v)^*$ onto an open subset, whose components are Casimir functions. For $x\in\g_{\mathfrak u}$,
\begin{align}\label{YAMeHm7a}
\iota_{x_Z}(\omega_X|_Z)=d\langle\Psi_{\mathfrak u},d\chi(x)\rangle.
\end{align}
\item The Poisson manifold $Z_{\mathfrak u}$ is regular of corank $\dim\mathfrak u-\dim\mathfrak v$. Its symplectic leaves are the connected components of the fibres $\bar\Psi_{\mathfrak u}^{-1}(\eta)=\mu^{-1}((d\chi)^*\mathcal A_{\mathfrak u,\eta})/G_{\mathfrak u}$, which are the coisotropic reductions of the coisotropic submanifolds $\mu^{-1}((d\chi)^*\mathcal A_{\mathfrak u,\eta})$, whose characteristic leaves are the $G_{\mathfrak u}$-orbits.
\item If $\mathfrak u\subset\mathfrak u'$ with $\exp\mathfrak u'$ closed, then the projection $Z_{\mathfrak u}\to Z_{\mathfrak u'}$ is a Poisson submersion.
\end{enumerate}
\end{proposition}

\begin{proof}
A $G_{\mathfrak u}$-invariant function is constant on the $K$-orbits, since $K\subset G_{\mathfrak u}$. The closed subgroup $G_{\mathfrak u}$ acts freely and properly on $X$, and $Z_{\mathfrak u}$ is an embedded submanifold of $X/G_{\mathfrak u}$, so every $G_{\mathfrak u}$-invariant function on $Z$ has, near each point, a $G_{\mathfrak u}$-invariant extension to a $G_{\mathfrak u}$-invariant open subset of $X$. The bracket of two such extensions is $G_{\mathfrak u}$-invariant, because $G_{\mathfrak u}$ acts by symplectomorphisms. Its restriction to $Z$ does not depend on the extensions. Indeed, let $F$ be an extension of a $G_{\mathfrak u}$-invariant function and let $z\in Z$. Since $K\subset G_{\mathfrak u}$ and $\mathfrak k\cdot z\subset T_zZ$, we have $dF(\mathfrak k\cdot z)=0$, so $X_F(z)$ is $\omega_X$-orthogonal to $\mathfrak k\cdot z=(T_zZ)^{\omega_X}$ (Proposition \ref{YAMpLc5d}(1)). Hence $X_F(z)\in((T_zZ)^{\omega_X})^{\omega_X}=T_zZ$, and $\{F_1,F_2\}_X(z)=dF_1(X_{F_2}(z))=-dF_2(X_{F_1}(z))$ only depends on the restrictions of $F_1$ and $F_2$ to $Z$. This proves (1).

For $x\in\g_{\mathfrak u}$, we have $\langle\mu,x\rangle=\langle\mu_{\mathcal A},d\chi(x)\rangle=\langle\Psi_{\mathfrak u},d\chi(x)\rangle+\langle\alpha_0,d\chi(x)\rangle$ on $Z$, because $d\chi(x)\in\mathfrak u$. This gives \eqref{YAMeHm7a}. The map $\Psi_{\mathfrak u}$ is $G$-invariant, and it is a submersion onto an open subset, because $\mu_{\mathcal A}$ is one onto an open subset of $\mathcal A$ and the restriction $\vec{\mathcal A}\to(\mathfrak u/\mathfrak v)^*$ is onto. Let $f$ be $G_{\mathfrak u}$-invariant, with an extension $\tilde f$. For $x\in\g_{\mathfrak u}$, the Hamiltonian vector field of $\langle\mu,x\rangle$ is $x_X$, which is tangent to $Z$, so $\{f,\langle\Psi_{\mathfrak u},d\chi(x)\rangle\}=\pm x_Z(f)=0$. Since $d\chi(\g_{\mathfrak u})=\mathfrak u$, the components of $\bar\Psi_{\mathfrak u}$ are Casimir functions. This proves (2).

Let $\eta$ be in the image of $\Psi_{\mathfrak u}$ and $Z_\eta=\Psi_{\mathfrak u}^{-1}(\eta)$. Proposition \ref{YAMpLc5d}(1), applied to the affine subspace $\mathcal A_{\mathfrak u,\eta}$, whose direction has annihilator $\mathfrak u$, shows that $Z_\eta$ is a coisotropic submanifold of $X$ whose characteristic leaves are the $G_{\mathfrak u}$-orbits. These orbits are closed and $G_{\mathfrak u}$ acts freely and properly, so $Z_\eta/G_{\mathfrak u}$ is a symplectic manifold whose form pulls back to $\omega_X|_{Z_\eta}$.

Let $f,g$ be $G_{\mathfrak u}$-invariant functions on $Z$, with extensions $\tilde f,\tilde g$. The vector field $X_{\tilde f}$ is tangent to $Z$, and it preserves $\Psi_{\mathfrak u}$ by (2), so it is tangent to $Z_\eta$. Hence $\{f,g\}|_{Z_\eta}=\omega_X(X_{\tilde f},X_{\tilde g})|_{Z_\eta}$ is the bracket of the restrictions in $Z_\eta/G_{\mathfrak u}$, and the inclusion of the fibre $Z_\eta/G_{\mathfrak u}$ into $Z_{\mathfrak u}$ is a Poisson map from a symplectic manifold.

Its image has codimension $\dim\mathfrak u-\dim\mathfrak v$. The Casimir functions $\bar\Psi_{\mathfrak u}$ have linearly independent differentials, so the rank of the Poisson structure is at most $\dim Z_{\mathfrak u}-\dim\mathfrak u+\dim\mathfrak v$, with equality along $Z_\eta/G_{\mathfrak u}$. Each fibre of $\bar\Psi_{\mathfrak u}$ is a union of leaves and an integral manifold of maximal dimension, so its connected components are leaves. This proves (3).

For (4), the $G_{\mathfrak u'}$-invariant functions form a Poisson subalgebra of the $G_{\mathfrak u}$-invariant ones.
\end{proof}

For $\mathfrak u=\mathfrak t$, we have $G_{\mathfrak t}=G$, and $Z_{\mathfrak t}$ is the reduced family $Z/G$, with Casimir map $\bar\mu_{\mathcal A}-\alpha_0$. For $\mathfrak u=\bar{\mathfrak v}$, we have $G_{\mathfrak u}=\bar K$ and $Z_{\mathfrak u}=W$. The subspace $\bar{\mathfrak v}$ is the smallest subspace $\mathfrak u\supset\mathfrak v$ such that $\exp\mathfrak u$ is closed. Indeed, $\exp\mathfrak u\supset\exp\bar{\mathfrak v}$ gives $\bar{\mathfrak v}\subset\mathfrak u+\Lambda_{\mathfrak t}$, hence $\bar{\mathfrak v}\subset\mathfrak u$ by the Baire argument of Lemma \ref{YAMlRh3b}(4). Hence $W$ is the finest of these quotients.

By \eqref{YAMeHm7a} with $\mathfrak u=\bar{\mathfrak v}$, the fundamental vector fields of $\bar{\mathfrak k}$ on $Z$ are Hamiltonian for $\omega_X|_Z$, with Hamiltonians the components of $\Psi_{\bar{\mathfrak v}}$, and those of $\mathfrak k$ have zero Hamiltonian. These Hamiltonians are constant on the leaf closures and descend to the Casimir functions of $W$. When $\mathbb T$ is compact, $\bar{\mathfrak k}/\mathfrak k\cong\bar{\mathfrak v}/\mathfrak v$ is the structural Killing algebra of Remark \ref{YAMrMo6e}.

The group $G/\bar K\cong\mathbb T/\exp\bar{\mathfrak v}$ is abelian, and it acts freely and properly on $W$, because $G$ acts freely and properly on $Z$. It acts by Poisson diffeomorphisms, because $G$ acts by symplectomorphisms preserving $Z$ and normalizing $\bar K$. The quotient is $Z/G$, and the quotient map $q_W\colon W\to Z/G$ is the Poisson submersion of Proposition \ref{YAMpPq8g}(4).

\subsection{Periods and monodromy}\label{YAMsPm9h}

The quotients $Z_{\mathfrak u}$ fit into the setting of \S\ref{YAMsCr0a}. Let $\mathfrak u$ be as in Proposition \ref{YAMpPq8g}. The closed connected group $G_{\mathfrak u}$ acts freely and properly on $Z$, and $\chi$ restricts to a surjective homomorphism $G_{\mathfrak u}\to\exp\mathfrak u$ with connected kernel $K_0$. The target has Lie algebra $\mathfrak u$, and the kernel of its exponential map is $\Lambda_{\mathfrak t}\cap\mathfrak u$. The map $\Psi_{\mathfrak u}$ is a $G_{\mathfrak u}$-invariant submersion onto an open subset of the subspace $(\mathfrak u/\mathfrak v)^*$ of $\mathfrak u^*$.

For $\omega_Z=\omega_X|_Z$, the first condition in \eqref{YAMeCr1a} is \eqref{YAMeHm7a}, and the kernel of $\omega_Z$ is $(T_zZ)^{\omega_X}=\mathfrak k\cdot z\subset\g_{\mathfrak u}\cdot z$ by Proposition \ref{YAMpLc5d}(1), which is the second condition. By Proposition \ref{YAMpPq8g}(3), the Poisson structure of $Z_{\mathfrak u}$ is adapted.

For a leaf $S$ of $Z_{\mathfrak u}$, the Chern homomorphism $c_S$ of \S\ref{YAMsCr0a} is that of the restriction to $S$ of the principal $\exp\mathfrak u$-bundle $Z/K_0\to Z_{\mathfrak u}$. For $\mathfrak u=\mathfrak t$ and a leaf $S$ contained in $X_\alpha$, this restriction is the principal $\mathbb T$-bundle $\mu^{-1}((d\chi)^*\alpha)/K_0\to X_\alpha$.

\begin{theorem}\label{YAMtMn3k}
Let $\mathfrak u$ be as in Proposition \ref{YAMpPq8g}, let $y\in Z_{\mathfrak u}$ and let $S$ be its leaf. The differential of $\bar\Psi_{\mathfrak u}$ identifies the conormal space $\nu_y^*$ with $\mathfrak u/\mathfrak v$, and
\begin{align*}
\mathcal N_y(Z_{\mathfrak u})=\big\{c_S(\sigma)+\mathfrak v:\sigma\in\pi_2(S,y)\big\}\subset\mathfrak u/\mathfrak v.
\end{align*}
\end{theorem}

\begin{proof}
By the preceding paragraph, Theorem \ref{YAMtCm4d} applies with $N$ an open subset of $(\mathfrak u/\mathfrak v)^*$. The dual of $(\mathfrak u/\mathfrak v)^*$ is $\mathfrak u/\mathfrak v$, and the restriction to $(\mathfrak u/\mathfrak v)^*$ of the linear form $\langle\cdot,c\rangle$ on $\mathfrak u^*$ is the class $c+\mathfrak v$.
\end{proof}

The monodromy groups of $W$ and of $Z/G$ are related as follows. Let $P=Z/K_0\to Z/G$, a principal $\mathbb T$-bundle. Lemma \ref{YAMlCh1i} defines $c_P(\tau)\in\Lambda_{\mathfrak t}$ for every sphere $\tau$ in $Z/G$, not only for spheres in leaves, and $c_S$ is the restriction of $c_P$ to the spheres in the leaf $S$.

\begin{proposition}\label{YAMpCm4l}
Let $y\in W$, $x=q_W(y)$ and $\eta=\bar\Psi_{\bar{\mathfrak v}}(y)$, and let $Z'_x$ be the connected component of $\Psi_{\bar{\mathfrak v}}^{-1}(\eta)/G$ containing $x$. Then, in $\mathfrak t/\mathfrak v$,
\begin{align*}
\mathcal N_y(W)=\big\{c_P(\tau)+\mathfrak v:\tau\in\pi_2(Z'_x,x),\ c_P(\tau)\in\bar{\mathfrak v}\big\}.
\end{align*}
In particular, $\mathcal N_x(Z/G)\cap(\bar{\mathfrak v}/\mathfrak v)\subset\mathcal N_y(W)$, with equality if the map $\pi_2(S_x,x)\to\pi_2(Z'_x,x)$ induced by the inclusion of the leaf $S_x$ of $x$ is onto.
\end{proposition}

\begin{proof}
Let $S'$ be the leaf of $y$ in $W$. By Proposition \ref{YAMpPq8g}(3), it is a connected component of $\Psi_{\bar{\mathfrak v}}^{-1}(\eta)/\bar K$. The connected group $G/\bar K$ acts freely and properly on $W$ and preserves $\Psi_{\bar{\mathfrak v}}^{-1}(\eta)/\bar K$, so it preserves $S'$, and $q_W$ restricts to a principal $G/\bar K$-bundle $S'\to q_W(S')=Z'_x$.

The group $G/\bar K\cong\mathfrak t/(\bar{\mathfrak v}+\Lambda_{\mathfrak t})$ has $\pi_2=0$ and $\pi_1\cong\Lambda_{\mathfrak t}/(\Lambda_{\mathfrak t}\cap\bar{\mathfrak v})$, so the homotopy exact sequence of this bundle identifies $\pi_2(S',y)$ with the kernel of the boundary map $\partial\colon\pi_2(Z'_x,x)\to\Lambda_{\mathfrak t}/(\Lambda_{\mathfrak t}\cap\bar{\mathfrak v})$.

The bundle $W\to Z/G$ is $P\times_{\mathbb T}(\mathbb T/\exp\bar{\mathfrak v})$, so Lemma \ref{YAMlCh1i} and naturality show that $\partial(\tau)$ is the class of $\pm c_P(\tau)$. It follows that $\pi_2(S',y)$ is identified with the set of $\tau\in\pi_2(Z'_x,x)$ such that $c_P(\tau)\in\bar{\mathfrak v}$.

It remains to compute $c_{S'}$. The principal $\exp\bar{\mathfrak v}$-bundle $P\to W$ has extension $P\times_{\exp\bar{\mathfrak v}}\mathbb T\cong q_W^*P$, through $[\tilde p,t]\mapsto(\tilde p\cdot\exp\bar{\mathfrak v},\tilde p\cdot t)$. By naturality, $c_{S'}(\sigma')=c_P(q_W\circ\sigma')$ for every $\sigma'\in\pi_2(S',y)$. Together with Theorem \ref{YAMtMn3k} for $\mathfrak u=\bar{\mathfrak v}$, this gives the formula. A sphere in $S_x$ is a sphere in $Z'_x$, with $c_P=c_{S_x}$, which gives the inclusion, and the equality under the surjectivity assumption.
\end{proof}

\subsection{Integrability of leaf closures}\label{YAMsIn5m}

\begin{theorem}\label{YAMtIn6n}
\begin{enumerate}
\item If $W$ is integrable, then so is $Z/G$.
\item If $\mathcal A$ is rational, then $W$ is symplectic and $Z/G$ is integrable.
\item Assume that $c_S(\pi_2(S))$ has finite index in $\Lambda_{\mathfrak t}$ for some leaf $S$ of $Z/G$. Then the following are equivalent: $Z/G$ is integrable, $W$ is integrable, the characteristic leaves of $Z$ are closed, and $\mathcal A$ is rational.
\item Assume that, for every $y\in W$, the map $\pi_2(S_x,x)\to\pi_2(Z'_x,x)$ of Proposition \ref{YAMpCm4l} is onto. This holds if $\bar\mu_{\mathcal A}\colon Z/G\to\mathcal A$ is a locally trivial fibration onto a convex open subset of $\mathcal A$. Then $W$ is integrable if and only if $Z/G$ is integrable.
\end{enumerate}
\end{theorem}

\begin{proof}
For (1), the group $G/\bar K$ acts freely and properly on $W$ by Poisson diffeomorphisms, with quotient $Z/G$ (\S\ref{YAMsPq7f}). By \cite[Corollary 4.7]{FernandesOrtegaRatiu2009}, the quotient of an integrable Poisson manifold by a free and proper Poisson action is integrable.

For (2), if $\mathcal A$ is rational, then $\operatorname{irr}(\mathcal A)=0$, so $W$ is a regular Poisson manifold of corank zero, i.e. a symplectic manifold. A symplectic manifold is integrable, since its monodromy groups vanish. By (1), $Z/G$ is integrable.

For (3), the characteristic leaves are closed if and only if $K$ is closed, by Proposition \ref{YAMpLc5d}, and this holds if and only if $\mathcal A$ is rational, by Lemma \ref{YAMlRh3b}(4). If $\mathcal A$ is rational, then $W$ and $Z/G$ are integrable by (2).

Conversely, assume that $Z/G$ is integrable, and let $x\in S$, where $S$ is a leaf such that $c_S(\pi_2(S))$ has index $d<\infty$ in $\Lambda_{\mathfrak t}$. By Theorem \ref{YAMtMn3k}, with $q\colon\mathfrak t\to\mathfrak t/\mathfrak v$ the quotient map,
\begin{align*}
d\,q(\Lambda_{\mathfrak t})\subset q(c_S(\pi_2(S,x)))=\mathcal N_x(Z/G).
\end{align*}
The last group is discrete \cite[Theorem 2]{CrainicFernandes2004}. If $\mathcal A$ were not rational, then $\bar{\mathfrak v}/\mathfrak v\neq0$, and $d\,q(\Lambda_{\mathfrak t}\cap\bar{\mathfrak v})$ would be dense in $\bar{\mathfrak v}/\mathfrak v$ by Lemma \ref{YAMlRh3b}(3), so $\mathcal N_x(Z/G)$ would not be discrete. Hence $\mathcal A$ is rational. Since $W$ integrable implies $Z/G$ integrable by (1), the four conditions are equivalent.

For (4), we first show that the fibration assumption implies the surjectivity assumption. Let $y\in W$, $x=q_W(y)$ and $\eta=\bar\Psi_{\bar{\mathfrak v}}(y)$. The restriction of $\bar\mu_{\mathcal A}$ to $\Psi_{\bar{\mathfrak v}}^{-1}(\eta)/G=\bar\mu_{\mathcal A}^{-1}(\mathcal A_{\bar{\mathfrak v},\eta})$ is a locally trivial fibration onto the intersection of a convex set with an affine subspace, which is convex. The connected component $Z'_x$ is therefore a locally trivial fibration over a convex set, with fibres unions of connected components of fibres of $\bar\mu_{\mathcal A}$. The homotopy exact sequence shows that $\pi_2(S_x,x)\to\pi_2(Z'_x,x)$ is onto.

By (1), it remains to show that $W$ is integrable when $Z/G$ is. Under the surjectivity assumption, Proposition \ref{YAMpCm4l} gives $\mathcal N_y(W)=\mathcal N_x(Z/G)\cap(\bar{\mathfrak v}/\mathfrak v)$ for every $y\in W$, with $x=q_W(y)$.

Choose a Euclidean norm on $\mathfrak t/\mathfrak v$. Transport it, and its restriction to $\bar{\mathfrak v}/\mathfrak v$, to the conormal bundles of $Z/G$ and $W$ by the identifications of Theorem \ref{YAMtMn3k}, and extend the results to metrics on the cotangent bundles. With the notation $r_{\mathcal N}$ of \S\ref{YAMsCr0a}, the equality above gives $r_{\mathcal N}(y)\ge r_{\mathcal N}(q_W(y))$. If $Z/G$ is integrable, then $r_{\mathcal N}$ is positive and locally bounded below on $Z/G$ \cite[Theorem 2 and Remark 5]{CrainicFernandes2004}. Since $q_W$ is continuous, the same holds on $W$, which is therefore integrable by the same theorem.
\end{proof}

\begin{proof}[\normalfont\bfseries Proof of Theorem \ref{YAMtLc6F}]
By Proposition \ref{YAMpLc5d}(2), the space $W$ is the quotient $Z/\bar K=Z_{\bar{\mathfrak v}}$. Proposition \ref{YAMpPq8g}(3) and Lemma \ref{YAMlRh3b}(2) show that it is a regular Poisson manifold of corank $\operatorname{irr}(\mathcal A)$, whose leaves are connected components of coisotropic reductions with closed characteristic leaves. Proposition \ref{YAMpPq8g}(4), with $\mathfrak u'=\mathfrak t$, shows that $W\to Z/G$ is a Poisson submersion. The integrability assertions are Theorem \ref{YAMtIn6n}(1), (3) and (4), since $\mathcal A$ is rational exactly when $\operatorname{irr}(\mathcal A)=0$.
\end{proof}

The assumption of Theorem \ref{YAMtIn6n}(4) cannot be removed, even for free actions of compact tori.

\begin{example}\label{YAMxCe1G}
Let $U=\R^3\setminus\{p_1,p_2\}$, let $\sigma_1,\sigma_2$ be spheres around $p_1$ and $p_2$, which form a basis of $\pi_2(U)\cong H_2(U;\Z)\cong\Z^2$, and let $D=U\times\R^2\subset\R^5$. Let $\mathbb T=(\R/2\pi\Z)^5$, so that $\Lambda_{\mathfrak t}=2\pi\Z^5$, and let $\varepsilon_1,\dots,\varepsilon_5$ be the standard basis of $\R^5$. Principal $\mathbb T$-bundles over $D$ are classified by $H^2(D;\Z^5)\cong\Hom(H_2(U;\Z),\Z^5)$, and by Lemma \ref{YAMlCh1i} the class of such a bundle is determined by $c_P$. Hence there is a principal $\mathbb T$-bundle $\pi\colon P\to D$ with $c_P(\sigma_1)=2\pi\varepsilon_4$ and $c_P(\sigma_2)=2\pi\varepsilon_5$.

Choose a connection $\Theta$, an $\R^5$-valued $1$-form, with curvature $F$, and let $\alpha\colon P\to\R^5$ be $\pi$ followed by the inclusion. The form
\begin{align*}
\omega=-d\langle\alpha,\Theta\rangle=-\sum_j d\alpha_j\wedge\Theta_j-\langle\alpha,\pi^*F\rangle
\end{align*}
is closed and invariant. It is nondegenerate, because the first term pairs the horizontal and vertical subbundles perfectly and the second only involves horizontal vectors. Since $\langle\alpha,\Theta\rangle$ is invariant, the Cartan formula gives $\iota_{x_P}\omega=d\langle\alpha,x\rangle$. Thus $(P,\omega,\alpha)$ is a Hamiltonian $\mathbb T$-space with a free and proper action, and we take $G=\mathbb T$ and $\chi=\id$.

Let $\mathcal A=\{\alpha\in\R^5:\alpha_5=\sqrt2\,\alpha_4\}$. Then $\vec{\mathcal A}\cap\Lambda_{\mathfrak t}^\vee=(2\pi)^{-1}(\Z^3\times0)$, so
\begin{align*}
\vec{\mathcal A}_{\mathrm{rat}}&=\R^3\times0, & \operatorname{irr}(\mathcal A)&=1,\\
\mathfrak v&=\R(\sqrt2\,\varepsilon_4-\varepsilon_5), & \bar{\mathfrak v}&=\R\varepsilon_4\oplus\R\varepsilon_5.
\end{align*}
The reduced spaces are points, so the reduced family $Z/\mathbb T$ is the open subset $D\cap\mathcal A\cong U\times\R$ of $\mathcal A$ with the zero Poisson structure, which is integrable.

On the other hand, let $y\in W$, $x=q_W(y)$ and $s=\alpha_4(x)$. The set $Z'_x$ of Proposition \ref{YAMpCm4l} is $U\times\{(s,\sqrt2\,s)\}\cong U$, and $c_P(\sigma_1),c_P(\sigma_2)$ lie in $\bar{\mathfrak v}$. Identify $\bar{\mathfrak v}/\mathfrak v$ with $\R$ by evaluation on the vector $(0,0,0,1,\sqrt2)$ of $\vec{\mathcal A}$. Proposition \ref{YAMpCm4l} gives
\begin{align*}
\mathcal N_y(W)=2\pi(\Z+\sqrt2\,\Z),
\end{align*}
which is dense, so $W$ is not integrable. Here $\bar\mu_{\mathcal A}$ is a diffeomorphism onto $U\times\R$, which is not convex, and $\pi_2(S_x,x)=0$ does not map onto $\pi_2(Z'_x,x)\cong\Z^2$. The leaves of $W$ are the copies of $U\times(\R/2\pi\Z)^3$ obtained by fixing $s$.
\end{example}

\begin{remark}\label{YAMrSc7o}
Theorem \ref{YAMtMn3k} also gives an integrability criterion. Assume that the Casimir map $\bar\Psi_{\mathfrak u}$ is a locally trivial fibration. Then the groups $c_S(\pi_2(S,y))$ are locally constant on $Z_{\mathfrak u}$, and the identification $\nu_y^*\cong\mathfrak u/\mathfrak v$ does not depend on $y$. It follows that the monodromy groups are locally uniformly discrete as soon as they are discrete, and $Z_{\mathfrak u}$ is integrable if and only if $c_S(\pi_2(S))+\mathfrak v$ is discrete in $\mathfrak u/\mathfrak v$ for every leaf $S$.
\end{remark}

\subsection{Examples from torus actions}\label{YAMsSp8p}

We give examples of reduced families with compact leaves, integrable or not, and of spaces of leaf closures. Let $S^2$ be the unit sphere with its area form, of total area $4\pi$, and let the circle $\R/2\pi\Z$ act by rotation about the vertical axis. This action is Hamiltonian, with moment map the height function $h$. On $S^2\times S^2$, the diagonal circle action has moment map $h_1+h_2$, and it is free on the level sets $h_1+h_2=s$ with $s\in(0,2)$. The reduced space at such a level is a sphere. Indeed, the pairs with $h_1=\rho\in[s-1,1]$ and $h_2=s-\rho$ form a torus for $s-1<\rho<1$, which collapses to a circle at each end, and the reduced form is $d\rho\wedge d\phi$, where $\phi$ is the difference of the angles. Hence the reduced sphere has area $2\pi(2-s)$.

\begin{example}\label{YAMxSp9q}
Let $\mathbb T=(\R/2\pi\Z)^2$ act on $(S^2)^4$, the first circle rotating the first two spheres diagonally and the second circle rotating the last two. The moment map is $\mu=(h_1+h_2,h_3+h_4)$. Let $X=\mu^{-1}((0,2)^2)$, on which $\mathbb T$ acts freely, and take $G=\mathbb T$ and $\chi=\id$. Then $\mathfrak t=\R^2$, $\Lambda_{\mathfrak t}=2\pi\Z^2$ and $\Lambda_{\mathfrak t}^\vee=\frac1{2\pi}\Z^2$. For $\alpha\in(0,2)^2$, the reduced space $X_\alpha$ is a product of two spheres of areas $2\pi(2-\alpha_1)$ and $2\pi(2-\alpha_2)$.

Let $\kappa>0$, let $\mathcal A=\{\alpha\in\R^2:\alpha_1+\kappa\alpha_2=s\}$ with $0<s<2+2\kappa$, and let $Z=\mu^{-1}(\mathcal A)$. Then $\vec{\mathcal A}=\R(\kappa,-1)$ and $\mathfrak v=\R(1,\kappa)$. Let $\sigma_1,\sigma_2$ be the spheres generating $\pi_2(X_\alpha)$, oriented by their symplectic forms. Applying Lemma \ref{YAMlDh2j} to the action of $\mathbb T$ on $X$, i.e. to $\mathcal A=\mathfrak t^*$, and differentiating the areas of $\sigma_1,\sigma_2$ with respect to $\alpha$, we get
\begin{align*}
c(\sigma_1)=(2\pi,0),\qquad c(\sigma_2)=(0,2\pi),
\end{align*}
so the Chern homomorphism of every leaf is onto $\Lambda_{\mathfrak t}$. By Theorem \ref{YAMtMn3k}, in the coordinate $t\mapsto\alpha+t(\kappa,-1)$ on $\mathcal A$,
\begin{align*}
\mathcal N_x(Z/\mathbb T)=2\pi(\kappa\Z+\Z).
\end{align*}

If $\kappa\in\Q$, the characteristic leaves of $Z$ are closed and $Z/\mathbb T$ is integrable, by Theorem \ref{YAMtIn6n}. If $\kappa\notin\Q$, the group $2\pi(\kappa\Z+\Z)$ is dense in $\R$, so $Z/\mathbb T$ is not integrable. In this case $\vec{\mathcal A}\cap\Lambda_{\mathfrak t}^\vee=0$, so $\vec{\mathcal A}_{\mathrm{rat}}=0$, $\operatorname{irr}(\mathcal A)=1$, $\bar{\mathfrak v}=\R^2$ and $W=Z/\mathbb T$. The characteristic foliation of $Z$ is a Kronecker foliation of the $\mathbb T$-orbits, and $Z/\mathbb T$ is a regular Poisson manifold of dimension five, whose leaves are the products $X_\alpha$ with $\alpha\in\mathcal A\cap(0,2)^2$, with Casimir function $\alpha_1$. The obstruction is the arithmetic obstruction of Crainic and Fernandes for the Lie algebroid $A_\omega$ of $S^2\times S^2$ with an irrational ratio of areas \cite[Example 3.1]{CrainicFernandes2011}, here realized by a regular Poisson manifold with leaves $S^2\times S^2$ obtained by reduction.
\end{example}

\begin{example}\label{YAMxEl1r}
Let $\mathbb T=(\R/2\pi\Z)^2$ act on $\CC^2$, with the symplectic form $\frac i2\sum_jdz_j\wedge d\bar z_j$, by $(t_1,t_2)\cdot(z_1,z_2)=(e^{-it_1}z_1,e^{-it_2}z_2)$. With our conventions, the moment map is $\mu=\frac12(|z_1|^2,|z_2|^2)$, and let $X=(\CC^\times)^2$, on which the action is free. Take $G=\mathbb T$, $\chi=\id$ and $\mathcal A=\{\alpha_1+\kappa\alpha_2=s\}$ with $\kappa>0$ and $s>0$. Then $Z=\mu^{-1}(\mathcal A)$ is the complement of the two coordinate circles in the ellipsoid $\{|z_1|^2+\kappa|z_2|^2=2s\}$, and its characteristic leaves are the orbits of $\exp\R(1,\kappa)$ on the tori $\{|z_1|=r_1,|z_2|=r_2\}$. The reduced spaces $X_\alpha$ are points, so $Z/\mathbb T$ is the open segment $\mathcal A\cap(0,\infty)^2$ with the zero Poisson structure, which is integrable for every $\kappa$. For $\kappa\notin\Q$, the characteristic leaves are dense in the tori, so they are not closed, $\operatorname{irr}(\mathcal A)=1$ and $W=Z/\mathbb T$. Here the Chern homomorphisms vanish, so the finiteness condition of Theorem \ref{YAMtIn6n}(3) fails.
\end{example}

\subsection{Central families of quivers}\label{YAMsQi3t}

We return to the setting of \S\ref{YAMsIt5a}. Let $Q$ be a quiver, $v\in\N^{Q_0}$ with $v_i>0$ for all $i$, and $\theta\in\Z^{Q_0}$ with $\theta\cdot v=0$. We regard $X=\Rep(\bar Q,v)^{\theta\text{-s}}$ as a real symplectic manifold with the form $\operatorname{Re}\Omega$, on which the real Lie group $PG_v$ acts freely and properly with moment map $\mu$ (\S\ref{YAMsRh8e}). Let $\mathbb T=T_\Lambda$ and $\chi\colon PG_v\to T_\Lambda$ be as in \S\ref{YAMsCf1b}, with the identifications of $\mathfrak t$, $\Lambda_{\mathfrak t}$ and $\mathfrak t^*$ made there. Then $(d\chi)^*(\lambda)$ is the linear form $\xi\mapsto\operatorname{Re}\langle\lambda,\xi\rangle$, which is the value of the real moment map at the points of $\mu^{-1}(\lambda)$.

In this setting, for a connected open subset $L$ of a complex affine subspace $\mathcal A$ of $\fL_v$ with direction $\vec L$, the submanifold $Z_L$ is a $PG_v$-invariant open subset of the submanifold $Z$ for $\mathcal A$. The annihilator $\mathfrak v$ of $\vec L$ is $\vec L^\circ$, and $K$ is the subgroup $\chi^{-1}(\exp\vec L^\circ)$ of \S\ref{YAMsIq5f}. The reduced family $Z_L/PG_v$ is the central family $\cM_\theta(L)$ with the real Poisson structure $4\operatorname{Re}\Pi$ (\S\ref{YAMsCf1b}). Under these identifications, $q(\Lambda_{\mathfrak t})=2\pi i\,\Lambda^*|_{\vec L}$, so Lemma \ref{YAMlRh3b}(4) shows that the characteristic leaves of $Z_L$ are closed if and only if $\Lambda^*|_{\vec L}$ is discrete. Let $W_L$ be the space of closures of the characteristic leaves of $Z_L$. We write $\operatorname{irr}(L)=\operatorname{irr}(\mathcal A)$, and we say that $L$ is rational if $\mathcal A$ is rational.

\begin{lemma}\label{YAMlQr4u}
The rational part of $\vec L$ is $\operatorname{span}_\R\{u\in\vec L:2\pi\operatorname{Im}u\in\Lambda\}$, and
\begin{align*}
\operatorname{irr}(L)=2\dim_\CC\vec L-\dim_\R\operatorname{span}_\R\{u\in\vec L:\operatorname{Im}u\in\Lambda\}.
\end{align*}
\end{lemma}

\begin{proof}
An element $u\in \fL_v$ lies in $\Lambda_{\mathfrak t}^\vee$ if and only if $\operatorname{Re}(2\pi i\,m(u))\in\Z$ for every $m\in\Lambda^*$, i.e. $2\pi\,m(\operatorname{Im}u)\in\Z$, since $m$ is real on the real form $\fL_v\cap\R^{Q_0}$. This means that $2\pi\operatorname{Im}u\in\Lambda$. Multiplication by $(2\pi)^{-1}$ maps $\{u\in\vec L:\operatorname{Im}u\in\Lambda\}$ onto $\{u\in\vec L:2\pi\operatorname{Im}u\in\Lambda\}$, so their real spans are equal. Since $\dim_\R\vec L=2\dim_\CC\vec L$, this gives the formula for $\operatorname{irr}(L)$.
\end{proof}

\begin{remark}\label{YAMrQx6w}
If $\vec L$ is defined over $\Q$, then it is spanned by elements of $\Lambda$, and multiplying them by $i$ shows that $L$ is rational. The converse fails. For $a\notin\R$ and $\vec L=\CC(-(1+a),1,a)$, as in Theorem \ref{YAMtFq6w}, the real-linear map $t\mapsto(\operatorname{Im}t,\operatorname{Im}(at))$ is an isomorphism $\CC\to\R^2$. Hence $\{t(-(1+a),1,a):\operatorname{Im}t,\operatorname{Im}(at)\in\Z\}$ spans $\vec L$ over $\R$, and $L$ is rational, although $\vec L$ is not defined over $\Q$. By Lemma \ref{YAMlRh3b}(4), rationality of $L$ is the discreteness of $\Lambda^*|_{\vec L}$.
\end{remark}

\begin{theorem}\label{YAMtQi5v}
Let $L$ be a connected open subset of a complex affine subspace of $\fL_v$ with direction $\vec L$, such that $\cM_\theta(L)$ is nonempty.
\begin{enumerate}
\item The space $W_L$ is a regular Poisson manifold of corank $\operatorname{irr}(L)$, and if $W_L$ is integrable, then so is $\cM_\theta(L)$.
\item Let $Q$, $\delta$, $\h$ and $\theta$ be as in Theorem \ref{YAMtFq6w}, and let $L\subset\h$. Then $\cM_\theta(L)$ is integrable if and only if $W_L$ is integrable, if and only if $\operatorname{irr}(L)=0$.
\item For $a\in\R\setminus\Q$ and $L$ as in Theorem \ref{YAMtFq6w}, so that $\cM_\theta(L)=X_a$, the space $W_L$ is a non-integrable regular Poisson manifold of dimension seven and corank one. It is a principal $\R$-bundle over $X_a$, $\operatorname{Im}t$ is a Casimir function, and in the coordinate $\operatorname{Im}t$ its monodromy groups are all equal to $2\pi(\Z+a\Z)$.
\end{enumerate}
\end{theorem}

\begin{proof}
For (1), Proposition \ref{YAMpPq8g} with $\mathfrak u=\bar{\mathfrak v}$ and Lemma \ref{YAMlQr4u} show that $W_L$ is a regular Poisson manifold of corank $\operatorname{irr}(L)$. If $W_L$ is integrable, then $(\cM_\theta(L),4\operatorname{Re}\Pi)$ is integrable by Theorem \ref{YAMtIn6n}(1), so $\cM_\theta(L)$ is integrable \cite[Theorem 3.22 and Proposition 2.6]{LaurentGengouxStienonXu2009}.

For (2), Lemma \ref{YAMlCf2e} gives $c_S(\pi_2(S))=2\pi i\,\Phi(H_x)$ for every leaf $S$ and $x\in S$, which is $2\pi i\,Q_{\mathrm{fin}}=\Lambda_{\mathfrak t}$ by Proposition \ref{YAMpMk7h}. Therefore Theorem \ref{YAMtIn6n}(3) applies to $4\operatorname{Re}\Pi$, and the integrability of $\cM_\theta(L)$ is that of $4\operatorname{Re}\Pi$ \cite[Theorem 3.22 and Proposition 2.6]{LaurentGengouxStienonXu2009}.

For (3), $X_a$ is the central family over $L=\{t(-(1+a),1,a):t\in\CC^\times\}$ (\S\ref{YAMsLf3w}), and $\Lambda=\{\lambda\in\Z^3:\lambda_0+\lambda_1+\lambda_2=0\}$. Let $u=t(-(1+a),1,a)$. Since $a$ is real, $\operatorname{Im}u=\operatorname{Im}t\,(-(1+a),1,a)$, which lies in $\Lambda$ if and only if $\operatorname{Im}t=0$, because $a\notin\Q$. Thus
\begin{align*}
\operatorname{span}_\R\{u\in\vec L:\operatorname{Im}u\in\Lambda\}=\R(-(1+a),1,a),\qquad \operatorname{irr}(L)=1.
\end{align*}

The dimension of $W_L$ is $\dim_\R X_a+\dim(PG_\delta/\bar K)$, with $PG_\delta/\bar K\cong\mathfrak t/(\bar{\mathfrak v}+\Lambda_{\mathfrak t})$. In the identification $\mathfrak t/\mathfrak v\cong\Hom_\CC(\vec L,\CC)\cong\CC$ given by evaluation at $(-(1+a),1,a)$, the image of $\Lambda_{\mathfrak t}$ is $2\pi i(\Z+a\Z)$, which is dense in $i\R$. Consequently
\begin{align*}
\bar{\mathfrak v}/\mathfrak v=i\R,\qquad \Lambda_{\mathfrak t}\subset\bar{\mathfrak v},\qquad PG_\delta/\bar K\cong\mathfrak t/\bar{\mathfrak v}\cong\R.
\end{align*}

In the coordinates $w_l=\chi_{m^{(l)}}$ of $PG_\delta=T_\Lambda\cong(\CC^\times)^2$, with the basis of \S\ref{YAMsKf8d}, the group $K$ is the image of $\CC(-a,1)$ under $(c_1,c_2)\mapsto(e^{c_1},e^{c_2})$, and its closure $\bar K$ is the real hypersurface $\{|w_1|=|w_2|^{-a}\}$. It follows that the closure of each characteristic leaf is a real hypersurface of a gauge orbit, in which the leaf is dense. Hence $W_L$ is a principal $\R$-bundle over $X_a$, of dimension seven.

With $\alpha_0=0$, the Casimir function $\Psi_{\bar{\mathfrak v}}$ for the generator $i$ of $\bar{\mathfrak v}/\mathfrak v$ is $u\mapsto\operatorname{Re}(it)=-\operatorname{Im}t$. The Casimir map of $X_a$ is the projection of $X_a\cong S_1\times\CC^\times$ to $\CC^\times$ (Lemma \ref{YAMvFourProduct}), and the subsets of $\CC^\times$ on which $\operatorname{Im}t$ is constant are lines or half-lines. Hence the surjectivity assumption of Proposition \ref{YAMpCm4l} holds and
\begin{align*}
\mathcal N_y(W_L)=\mathcal N_x(X_a)\cap(\bar{\mathfrak v}/\mathfrak v).
\end{align*}
By Propositions \ref{YAMpMn5f} and \ref{YAMpMk7h}, $\mathcal N_x(X_a)$ is the image of $2\pi i(\Z+a\Z)$, which lies in $\bar{\mathfrak v}/\mathfrak v=i\R$. In the coordinate $\operatorname{Im}t$, this is $2\pi(\Z+a\Z)$ up to sign. This group is dense, and $W_L$ is not integrable, as also follows from (2).
\end{proof}

\begin{remark}\label{YAMrQx7y}
In Example \ref{YAMxPd2v}, the group $\Lambda^*|_{\vec L}$ is not discrete, so the characteristic leaves are not closed, while the family is integrable, because it is isomorphic to $X_1$. There, the Chern homomorphisms of the leaves do not have finite index in $\Lambda_{\mathfrak t}$, since $\Phi(H_p)$ annihilates $e_3-e_2$. This shows that the finiteness condition in Theorem \ref{YAMtIn6n}(3) cannot be removed, and that the closedness of the characteristic leaves is not an invariant of the reduced Poisson manifold. Example \ref{YAMxEl1r} is the simplest instance of this phenomenon.
\end{remark}

\subsection{Gelfand--Cetlin data}\label{YAMsGc7x}

The torus actions defined by the generalized Gelfand--Cetlin data of Crooks and Pound \cite{CrooksPound2026} give reduced families whose monodromy only sees the directions of the invariant functions.

In this subsection only, $G$ is a compact connected Lie group, and the results above are applied to a torus in the role of the group of \S\ref{YAMsIr6k}. Let $\Sigma\subset\g^*$ be an orbit-type stratum, and let $(\lambda^\Sigma_{\mathrm{big}},\Sigma_{\mathrm{reg}})$ be a generalized Gelfand--Cetlin datum for $\Sigma$ \cite[Definition 4.3]{CrooksPound2026}. It involves the tori $\mathbb T^\Sigma_{\mathrm{small}}=\U(1)^{\ell^\Sigma}$, $\mathbb T^\Sigma_{\mathrm{int}}=\U(1)^{u^\Sigma}$ and $\mathbb T^\Sigma_{\mathrm{big}}=\mathbb T^\Sigma_{\mathrm{small}}\times\mathbb T^\Sigma_{\mathrm{int}}$, where $2u^\Sigma$ is the dimension of the coadjoint orbits in $\Sigma$. Let $(M,\omega,\mu)$ be a nonempty connected Hamiltonian $G$-space whose principal orbit-type stratum is $\Sigma$ \cite[Definition 3.5]{CrooksPound2026}. Then $M_{\mathrm{reg}}=\mu^{-1}(\Sigma_{\mathrm{reg}})$ carries a Hamiltonian action of $\mathbb T^\Sigma_{\mathrm{big}}$ with moment map $\lambda_M=\lambda^\Sigma_{\mathrm{big}}\circ\mu$ \cite[Definition 4.3(vi)]{CrooksPound2026}, and for $\xi\in\Sigma_{\mathrm{reg}}$ there is a canonical isomorphism of stratified symplectic spaces
\begin{align*}
M/\!\!/_\xi G\cong M_{\mathrm{reg}}/\!\!/_{\lambda^\Sigma_{\mathrm{big}}(\xi)}\mathbb T^\Sigma_{\mathrm{big}}
\end{align*}
\cite[Theorem 5.9]{CrooksPound2026}. The moment map conventions of \cite{CrooksPound2026} agree with ours. The Lie algebra of $\mathbb T^\Sigma_{\mathrm{big}}$ is identified with $\R^{b^\Sigma}=\R^{\ell^\Sigma}\times\R^{u^\Sigma}$, so that $\Lambda_{\mathfrak t}=2\pi\Z^{b^\Sigma}$. The integral lattice of \cite[\S2.2]{CrooksPound2026} is $(2\pi)^{-1}\Lambda_{\mathfrak t}$. Let $M^\circ\subset M_{\mathrm{reg}}$ be the open subset on which $\mathbb T^\Sigma_{\mathrm{big}}$ acts freely, and assume that it is nonempty. By \cite[Proposition 5.7 and its proof]{CrooksPound2026}, a point $p\in\mu^{-1}(\xi)$ with $\xi\in\Sigma_{\mathrm{reg}}$ lies in $M^\circ$ if and only if $G_p=[G_\xi,G_\xi]$. For instance, $M^\circ$ is empty for a coadjoint orbit in $\Sigma$ when $\ell^\Sigma>0$. We apply the previous results to the free and proper action of $\mathbb T^\Sigma_{\mathrm{big}}$ on $M^\circ$, with $\chi=\id$.

\begin{proposition}\label{YAMpGc8y}
Let $\mathcal A$ be an affine subspace of $\R^{b^\Sigma}$ and $Z=\lambda_M^{-1}(\mathcal A)\cap M^\circ$. Every symplectic leaf of the reduced family $Z/\mathbb T^\Sigma_{\mathrm{big}}$ is symplectomorphic to a connected component of a stratum of a reduced space $M/\!\!/_\xi G$ with $\xi\in\Sigma_{\mathrm{reg}}$ and $\lambda^\Sigma_{\mathrm{big}}(\xi)\in\mathcal A$.
\end{proposition}

\begin{proof}
Let $S$ be a leaf, contained in $(\lambda_M^{-1}(\alpha)\cap M^\circ)/\mathbb T^\Sigma_{\mathrm{big}}$ with $\alpha\in\mathcal A$, and let $p\in M^\circ$ with $\lambda_M(p)=\alpha$. Then $\xi=\mu(p)\in\Sigma_{\mathrm{reg}}$ and $\lambda^\Sigma_{\mathrm{big}}(\xi)=\alpha$. The set $(\lambda_M^{-1}(\alpha)\cap M^\circ)/\mathbb T^\Sigma_{\mathrm{big}}$ is the set of free orbits in $M_{\mathrm{reg}}/\!\!/_\alpha\mathbb T^\Sigma_{\mathrm{big}}$, which is a union of connected components of a stratum, and $S$ is one of these components. The isomorphism of \cite[Theorem 5.9]{CrooksPound2026} maps strata onto strata by symplectomorphisms.
\end{proof}

The Chern homomorphisms of these leaves have a special form, because the intermediate torus acts freely on $\Sigma_{\mathrm{reg}}$.

\begin{proposition}\label{YAMpGs9z}
In the setting of Proposition \ref{YAMpGc8y}, let $S$ be a leaf of $Z/\mathbb T^\Sigma_{\mathrm{big}}$ and $P_S\to S$ the restriction of the principal $\mathbb T^\Sigma_{\mathrm{big}}$-bundle $Z\to Z/\mathbb T^\Sigma_{\mathrm{big}}$. Then $P_S$ is isomorphic to the fibre product over $S$ of a principal $\mathbb T^\Sigma_{\mathrm{small}}$-bundle and the trivial principal $\mathbb T^\Sigma_{\mathrm{int}}$-bundle. In particular, $c_S(\pi_2(S))\subset2\pi\Z^{\ell^\Sigma}\times\{0\}$.
\end{proposition}

\begin{proof}
Fix a level $\alpha$ containing $S$. Its fibre in $\Sigma_{\mathrm{reg}}$ is a free transitive $\mathbb T^\Sigma_{\mathrm{int}}$-orbit \cite[Definition 4.3(v)]{CrooksPound2026}. Choosing an origin identifies it with $\mathbb T^\Sigma_{\mathrm{int}}$. Equivariance of $\mu$ \cite[Lemma 5.1]{CrooksPound2026} gives $f\colon P_S\to\mathbb T^\Sigma_{\mathrm{int}}$ with $f((s,t)p)=tf(p)$. Hence $P_S/\mathbb T^\Sigma_{\mathrm{small}}$ is trivial, with section $f^{-1}(e)/\mathbb T^\Sigma_{\mathrm{small}}$. The canonical isomorphism
\begin{align*}
P_S\cong (P_S/\mathbb T^\Sigma_{\mathrm{int}})\times_S(P_S/\mathbb T^\Sigma_{\mathrm{small}})
\end{align*}
of principal product-torus bundles proves the assertion by naturality of Chern homomorphisms.
\end{proof}

\begin{corollary}\label{YAMcGi1A}
In the setting of Proposition \ref{YAMpGc8y}, let $\operatorname{pr}\colon\R^{b^\Sigma}\to\R^{\ell^\Sigma}$ be the projection.
\begin{enumerate}
\item The monodromy group of $Z/\mathbb T^\Sigma_{\mathrm{big}}$ at a point of a leaf $S$ is the group of restrictions to $\vec{\mathcal A}$ of the linear forms $\langle\operatorname{pr}(\cdot),c\rangle$ with $c\in c_S(\pi_2(S))\subset2\pi\Z^{\ell^\Sigma}$.
\item If $c_S(\pi_2(S))$ has finite index in $\Lambda_{\mathfrak t}$ for some leaf $S$, then $u^\Sigma=0$.
\item If $\operatorname{pr}(\vec{\mathcal A})=0$, then all the monodromy groups of $Z/\mathbb T^\Sigma_{\mathrm{big}}$ vanish, and $Z/\mathbb T^\Sigma_{\mathrm{big}}$ is integrable, whether or not the characteristic leaves of $Z$ are closed.
\end{enumerate}
\end{corollary}

\begin{proof}
Part (1) is Theorem \ref{YAMtMn3k} for $\mathfrak u=\mathfrak t$ together with Proposition \ref{YAMpGs9z}. Part (2) follows, because $c_S(\pi_2(S))$ lies in a subgroup of $\Lambda_{\mathfrak t}=2\pi\Z^{b^\Sigma}$ of corank $u^\Sigma$. If $\operatorname{pr}(\vec{\mathcal A})=0$, the forms of (1) vanish on $\vec{\mathcal A}$. A Poisson manifold whose monodromy groups vanish is integrable \cite[Theorem 2]{CrainicFernandes2004}, which proves (3).
\end{proof}

In Corollary \ref{YAMcGi1A}(3), the invariant functions $\lambda_1,\dots,\lambda_{\ell^\Sigma}$ are constant on $Z$, so the leaves are reductions at points of a single coadjoint orbit. Indeed, these functions separate the coadjoint orbits in $\Sigma$. Let $\sigma$ be the open face of the closed positive Weyl chamber with $\Sigma=G\cdot\sigma$ \cite[\S4.2]{CrooksPound2026}. Every coadjoint orbit in $\Sigma$ meets $\sigma$ in exactly one point, and the stabilizer $G_\xi$, hence the lattice of \cite[Definition 4.3(ii)]{CrooksPound2026}, is the same for all $\xi\in\sigma$. Since $\lambda_1,\dots,\lambda_{\ell^\Sigma}$ are $G$-invariant and $\Sigma_{\mathrm{reg}}$ is open and dense in $\Sigma$ \cite[Definition 4.3(i),(iii)]{CrooksPound2026}, their differentials along $\sigma$ form a $\Z$-basis of this lattice on a dense subset of $\sigma$, hence on all of $\sigma$ by continuity, and they are constant because $\sigma$ is connected. Thus $(\lambda_1,\dots,\lambda_{\ell^\Sigma})|_\sigma$ is an injective affine map. The next example shows that integrability can also hold for irrational levels in the invariant directions, with nonzero monodromy.

\begin{example}\label{YAMxGp2B}
Let $n\ge3$, $G=\U(n)$, and let $\Sigma$ be the stratum on which the larger eigenvalue has multiplicity $n-1$. Let $M=(G\times\Sigma)/H_\Sigma$ be the Hamiltonian $G$-space of \cite[\S6.1]{CrooksPound2026}, with the generalized Gelfand--Cetlin datum of \cite[Example 6.4]{CrooksPound2026}, so that $\ell^\Sigma=2$, $u^\Sigma=n-1$, and the first two components of $\lambda^\Sigma_{\mathrm{big}}$ are the two eigenvalues. By \cite[Theorem 6.1, Proposition 6.2 and the paragraph after its proof]{CrooksPound2026}, $G$ acts on $M$ by left multiplication on the first factor, with moment map $[(g,\eta)]\mapsto\Ad^*_g\eta$, and the subgroup $H_\eta$ attached to $\eta\in\Sigma$ is $[G_\eta,G_\eta]$. For $\xi\in\Sigma$, the stabilizer of a point $[(g,\eta)]\in\mu^{-1}(\xi)$ is therefore $gH_\eta g^{-1}=[G_\xi,G_\xi]$, the fibre $\mu^{-1}(\xi)$ is identified with $[G_\xi,G_\xi]\backslash G$, on which $G_\xi$ acts by left multiplication, and $M/\!\!/_\xi G\cong G_\xi\backslash G\cong\CC\mathbb P^{n-1}$ \cite[\S6]{CrooksPound2026}. Thus $M^\circ=M_{\mathrm{reg}}$, and the leaves of every reduced family $Z/\mathbb T^\Sigma_{\mathrm{big}}$ are copies of $\CC\mathbb P^{n-1}$.

By the proof of Proposition \ref{YAMpGs9z}, the principal $\mathbb T^\Sigma_{\mathrm{small}}$-bundle over a leaf is $[G_\xi,G_\xi]\backslash G\to G_\xi\backslash G$, where $G_\xi/[G_\xi,G_\xi]\cong\U(1)^2$ by the determinants on the two eigenspaces \cite[Example 6.4]{CrooksPound2026}. The determinant on the simple eigenspace gives the tautological line bundle of $\CC\mathbb P^{n-1}$ or its dual, and the product of the two determinants is the restriction of the determinant of $G$, so the corresponding bundle is trivial. Hence, for every leaf $S$,
\begin{align*}
c_S(\pi_2(S))=2\pi\Z(\varepsilon_1-\varepsilon_2),
\end{align*}
where $\varepsilon_1,\varepsilon_2$ are the first two basis vectors of $\R^{b^\Sigma}$.

By Corollary \ref{YAMcGi1A}(1), for every affine subspace $\mathcal A\subset\R^{n+1}$, the monodromy groups of $Z/\mathbb T^\Sigma_{\mathrm{big}}$ are all equal to the cyclic group generated by the restriction of $2\pi(\varepsilon_1-\varepsilon_2)$ to $\vec{\mathcal A}$. With a metric transported from $\vec{\mathcal A}^*$ as in the proof of Theorem \ref{YAMtIn6n}(4), the function $r_{\mathcal N}$ is constant, so $Z/\mathbb T^\Sigma_{\mathrm{big}}$ is integrable \cite[Theorem 2 and Remark 5]{CrainicFernandes2004}.

For instance, for $\mathcal A=\{x_1+\sqrt2\,x_2=s\}$, the monodromy groups are nonzero, the characteristic leaves of $Z$ are not closed, and the reduced family is integrable. This contrasts with Example \ref{YAMxSp9q}, where the Chern homomorphisms have rank two.
\end{example}

An irrational linear reparametrization of the components of $\lambda^\Sigma_{\mathrm{big}}$ changes their Hamiltonian flows, but neither the full level sets of $\lambda_M$ in $M^\circ$ nor their characteristic leaves, which are the closed $\mathbb T^\Sigma_{\mathrm{big}}$-orbits. Non-closed characteristic leaves can therefore only occur for level sets of fewer functions, i.e. when $\mathcal A$ has positive dimension.

\section{Lie algebroid cohomology and quantization}\label{YAMsQn3g}

In this section, we prove Theorem \ref{YAMtDq4u}. The cohomological vanishing conditions for the quantization of \cite{AitMohamedMayrand2026} involve the groups $H^1$ and $H^2$ of a Lie algebroid. For decorated quiver varieties, it is the action Lie algebroid of a principal bundle, and its cohomology is determined by that of the structure group.

\subsection{The Lie algebroid and its cohomology}\label{YAMsLa2v}

Let $Z^\circ\ne\varnothing$ be as in Theorem \ref{YAMtBq2y}, and regard $PG_v$ as a real Lie group. The action groupoid $PG_v\ltimes Z^\circ$ carries $L_{Z^\circ}$ from Proposition \ref{YAMtAq1x}. For the morphism to the point,
\begin{align*}
B_\ccc=L_{Z^\circ}\cap TZ^\circ\cong\mathfrak{pg}_v\ltimes Z^\circ,
\end{align*}
by freeness. Since $B_\ccc$ has constant rank, the map $(Z^\circ,L_{Z^\circ})\to\mathrm{pt}$ is a regular infinitesimal $1$-shifted coisotropic. By \cite[Theorems C and D]{AitMohamedMayrand2026}, its Chevalley--Eilenberg algebra $\fa_\ccc=C^\infty(\wedge^\bullet B_\ccc^*)$ carries a flat $\Pinf$-structure (well defined up to $\Linf$-isomorphism) and a curved $A_\infty$-quantization. Since $PG_v$ is connected, $H^0(B_\ccc)=C^\infty(\cM_\theta(v,N))$, with the bracket of $4\operatorname{Re}\Pi$ by \cite[Proposition 4.18]{AitMohamedMayrand2026} and Theorem \ref{YAMtBq2y}.

To compute $H^k(B_\ccc)$, we consider a general free and proper action. Let $G$ be a connected real Lie group with Lie algebra $\g$, acting freely and properly on the left on a manifold $P$, and let $q\colon P\to M=P/G$ be the quotient map. The anchor of the action Lie algebroid $\g\ltimes P$ identifies it with the tangent bundle $\ker dq$ of the foliation by the orbits. Hence its Chevalley--Eilenberg complex is the leafwise de Rham complex $\Omega^\bullet_q(P)=C^\infty(\wedge^\bullet(\ker dq)^*)$ with the leafwise differential $d_q$. The differential $d_q$ is $C^\infty(M)$-linear for the module structure $f\cdot\alpha=(q^*f)\alpha$.

For $m\in M$ and $p\in P_m=q^{-1}(m)$, the orbit map $o_p\colon G\to P_m$, $o_p(g)=g\cdot p$, is a diffeomorphism. We have $o_{hp}=o_p\circ R_h$ for the right multiplication $R_h$, and $R_h$ is homotopic to the identity because $G$ is connected. Hence, for a $d_q$-closed $\alpha\in\Omega^k_q(P)$, the class
\begin{align*}
F(\alpha)(m)=o_p^*\big[\alpha|_{P_m}\big]\in H^k(G;\R),\qquad p\in P_m,
\end{align*}
does not depend on $p$, and $F$ vanishes on $d_q$-exact forms. We require in addition a compact subgroup $K\subset G$ and a diffeomorphism $\varphi\colon K\times V\to G$, where $V$ is a real vector space and $\varphi(k,0)=k$.

\begin{lemma}\label{YAMlFb7q}
In this setting, $H^k(G;\R)$ is finite-dimensional, and $F$ induces an isomorphism of $C^\infty(M)$-modules
\begin{align*}
H^k(\g\ltimes P)\cong C^\infty(M)\otimes H^k(G;\R)
\end{align*}
for every $k\ge0$.
\end{lemma}

\begin{proof}
Over a principal-bundle trivialization $U\times G$, the leafwise complex consists of smooth families of forms on $G$. The deformation retraction of $K\times V$ onto $K$, with its de Rham homotopy operator, reduces it to smooth families on $K$. On the compact manifold $K$, with a fixed Riemannian metric, Hodge decomposition gives, for closed forms,
\begin{align*}
\alpha_u=\mathbf H\alpha_u+d\,d^*\mathbf G\alpha_u,
\end{align*}
where $\mathbf H$ is harmonic projection and $\mathbf G$ the Green operator. These operators do not depend on $u$, and they preserve smooth families: $\mathbf H$ has finite rank, and $d^*\mathbf G$ is continuous $H^r\to H^{r+1}$ for all $r$, so parameter differentiation and Sobolev embedding give joint smoothness. Hence the local cohomology is $C^\infty(U)\otimes H^k(K;\R)\cong C^\infty(U)\otimes H^k(G;\R)$, via $F$. Since $F$ is independent of the trivialization and $d_q$ is $C^\infty(M)$-linear, a partition of unity on $M$ glues local representatives and local primitives. This gives the asserted global isomorphism.
\end{proof}

For a related statement on the foliated cohomology of fibrations whose fibres have finite-dimensional cohomology, see \cite[\S2.1.3]{MarcutZeiser2022}.

We now compute the low-degree cohomology of the projective gauge group.

\begin{lemma}\label{YAMvFourCohomology}
Let $s=\lvert\supp v\rvert$. The group $PG_v$ satisfies the assumptions on $G$ in Lemma \ref{YAMlFb7q}, and
\begin{align}\label{YAMeHp5n}
H^1(PG_v;\R)\cong\R^{s-1},\qquad H^2(PG_v;\R)\cong\wedge^2\R^{s-1}.
\end{align}
\end{lemma}

\begin{proof}
Let $\U_v=\prod_{i\in\supp v}\U(v_i)$ and $\mathfrak u_v=\bigoplus_{i\in\supp v}\mathfrak u(v_i)$. The vertices outside $\supp v$ contribute trivial factors. The polar decompositions give a diffeomorphism $\U_v\times\mathfrak u_v\to G_v$, $(k,X)\mapsto k\exp(iX)$. The subgroup $\Delta$ is the product of the central scalars $\U(1)\subset\U_v$ and of the elements $\exp(iX)$ with $X\in\R\,i\id$, so the diffeomorphism descends to a diffeomorphism
\begin{align*}
K'\times(\mathfrak u_v/\R\,i\id)\too PG_v,\qquad K'=\U_v/\U(1),
\end{align*}
which restricts to the inclusion on $K'$.

Therefore $PG_v$ satisfies the assumption of Lemma \ref{YAMlFb7q} with $K=K'$, and $H^\bullet(PG_v;\R)\cong H^\bullet(K';\R)$. Since $K'$ is compact and connected, its real cohomology is the cohomology of its Lie algebra
\begin{align*}
\mathfrak k'=\Big(\bigoplus_{i\in\supp v}\mathfrak{su}(v_i)\Big)\oplus\big(\R^s/\R(1,\dots,1)\big),
\end{align*}
by the theorem of Chevalley and Eilenberg. Semisimple Lie algebras have vanishing cohomology in degrees one and two by the lemmas of Whitehead, so the K\"unneth formula gives \eqref{YAMeHp5n}.
\end{proof}

\subsection{Quantization}\label{YAMsQz8m}

For the presentation by $PG_v\ltimes Z^\circ$, the groups \eqref{YAMeHp5n} decide whether \cite[Theorem D]{AitMohamedMayrand2026} applies. If $\lvert\supp v\rvert=2$, then $H^2(B_\ccc)=0$ but $H^1(B_\ccc)\cong C^\infty(\cM_\theta(v,N))$. The curvature can then still be removed, but \cite[Theorem D]{AitMohamedMayrand2026} does not identify the degree zero cohomology with $C^\infty(\cM_\theta(v,N))\llbracket\epsilon\rrbracket$. The group $H^1(PG_v;\R)$ is spanned by the classes of $\frac1{2\pi}d\arg\chi$ for the characters $\chi$ of $PG_v$, as in Remark \ref{YAMrCv9t}, and these characters are nontrivial on the centre of $PG_v$. This suggests reducing by the centre first.

\begin{proposition}\label{YAMrPq7z}
Let $T$ be the centre of $PG_v$, let $Z'=Z^\circ/T$, let $G'=PG_v/T$, and let $\pi=4\operatorname{Re}\Pi$ be the underlying real Poisson structure of $\cM_\theta(v,N)$. Then $T$ is closed and acts freely and properly on $Z^\circ$, and $G'\cong\prod_{i\in\supp v}\PGL_{v_i}(\CC)$ acts freely and properly on $Z'$, with quotient map $q'\colon Z'\to\cM_\theta(v,N)$. The Dirac structure $q'^*\Gamma_\pi$ is a regular $0$-shifted Poisson structure on $G'\ltimes Z'$ with reduced space $(\cM_\theta(v,N),\pi)$, its Lie algebroid $\mathfrak g'\ltimes Z'$ has vanishing $H^1$ and $H^2$, and \cite[Theorems C and D]{AitMohamedMayrand2026} give a star product on $C^\infty(\cM_\theta(v,N))\llbracket\epsilon\rrbracket$ quantizing $\pi$.
\end{proposition}

\begin{proof}
The preimage of $T$ in $G_v$ is the centre: if $[g]$ is central in $PG_v$, the map $h\mapsto ghg^{-1}h^{-1}$ takes values in the finite subgroup of $\Delta$ having determinant one at every vertex of $\supp v$. Connectedness implies that it is constant equal to $1$. Hence $T$ is closed and $G'\cong\prod_{i\in\supp v}\PGL_{v_i}(\CC)$.

Since $Z^\circ\to\cM_\theta(v,N)$ is a principal $PG_v$-bundle, its quotient $q'\colon Z^\circ/T\to\cM_\theta(v,N)$ is a principal $G'$-bundle (use the induced local trivializations). In particular both actions are free and proper. For $L=q'^*\Gamma_\pi$, we have $\sss^*L=\ttt^*L$ and $L\cap TZ'=\ker dq'=\mathfrak g'\cdot Z'$. It follows that $L$ is a regular $0$-shifted Poisson structure on the source-connected groupoid $G'\ltimes Z'$. Its invariant bracket is that of $\pi$ by the definition of backward image, and $q_T^*L=L_{Z^\circ}$ for the quotient $q_T\colon Z^\circ\to Z'$.

The maximal compact of $G'$ is $\prod_{i\in\supp v}(\U(v_i)/\U(1))$. Polar decomposition gives the hypotheses of Lemma \ref{YAMlFb7q}. By \eqref{YAMeHp5n} for a single vertex and K\"unneth, $H^1(G';\R)=H^2(G';\R)=0$. Lemma \ref{YAMlFb7q} and \cite[Theorems C and D, Corollary 5.30 and Remark 5.31]{AitMohamedMayrand2026} give the required star product.
\end{proof}

\begin{proof}[\normalfont\bfseries Proof of Theorem \ref{YAMtDq4u}]
By \S\ref{YAMsLa2v}, the Lie algebroid $B_\ccc$ is the action Lie algebroid of the free and proper action of the connected group $PG_v$ on $Z^\circ$, with quotient $\cM_\theta(v,N)$. Lemma \ref{YAMlFb7q} therefore gives
\begin{align*}
H^k(\mathfrak{pg}_v\ltimes Z^\circ)\cong C^\infty(\cM_\theta(v,N))\otimes H^k(PG_v;\R)
\end{align*}
for every $k$. Since $\cM_\theta(v,N)$ is nonempty, \eqref{YAMeHp5n} shows that $H^1(B_\ccc)=0$ if and only if $\lvert\supp v\rvert=1$, and that $H^2(B_\ccc)=0$ if and only if $\lvert\supp v\rvert\le2$. The remaining assertions are Proposition \ref{YAMrPq7z}.
\end{proof}

The star product of Proposition \ref{YAMrPq7z} quantizes the smooth real Poisson structure $4\operatorname{Re}\Pi$, not the holomorphic bracket, and we do not compare it with algebraic quantum Hamiltonian reduction.

For one vertex, $T$ is trivial, so the quantization applies directly to the original presentation, including the Calogero--Moser family of Proposition \ref{YAMpKk6r}. For the framed Jordan family of Proposition \ref{YAMpAd5h}, $H^2(B_\ccc)=0$ but $H^1(B_\ccc)\ne0$. For McKay quivers with $r\ge2$, both groups are nonzero.

\bibliographystyle{amsplain}
\bibliography{iopfqv}

\end{document}